\documentclass[12pt]{article}

\usepackage{algorithm}
\usepackage{algpseudocode}

\usepackage{a4wide,epsfig}
\usepackage{amsfonts,amsmath}
\usepackage{caption}
\usepackage[labelformat=simple]{subcaption}

\usepackage{enumerate}
\usepackage{pgfplotstable}
\usepackage{tikz}
\pgfplotsset{compat=1.18}
\usepackage{booktabs}
\usepackage{stmaryrd}%
\usepackage{adjustbox}

\newtheorem{remark}{Remark}[section]

\newcommand{\dd}[1]{\mathrm{d}#1}
\newcommand{\DD}[1]{\mathrm{D}#1}
\newcommand{\R}{\mathbb{R}}
\newcommand{\spf}[2]{{\left\langle{#1},{#2}\right\rangle}}
\newcommand{\Jrm}{\mathsf{J}}
\newcommand{\jrm}{\mathsf{j}}
\newcommand{\urm}{\mathsf{u}}
\newcommand{\restr}[2]{{\left.#1\right|_{#2}}}

\newcommand{\tq}{z}     %test function previously known as q

\DeclareMathOperator{\spann}{span}

\numberwithin{equation}{section} 

\title{Solving gradient flow equations by adaptive space-time finite elements and bilevel variable-metric optimization}
\author{Peter Gangl\footnotemark[2] \and Christian K\"othe\footnotemark[3]}
\begin{document}

\setcounter{page}{1}

\maketitle
\renewcommand{\thefootnote}{\fnsymbol{footnote}}

\footnotetext[2]{  Johann Radon Institute for Computational and Applied
  Mathematics, Altenberger Strasse 69, 4040 Linz, Austria, 
{\tt peter.gangl@ricam.oeaw.ac.at}}
\footnotetext[3]{  Johann Radon Institute for Computational and Applied
  Mathematics, Altenberger Strasse 69, 4040 Linz, Austria, 
{\tt christian.koethe@ricam.oeaw.ac.at}}

\begin{abstract}
The widely used gradient descent algorithm can be viewed as an explicit Euler discretization of a continuous gradient flow equation describing the evolution of an optimization variable in pseudotime. In this work, we formulate gradient flow equations for spatially distributed optimization problems in a continuous space-pseudotime setting and discretize them using space-time finite elements. This approach enables transferring the numerical advantages of space-time methods for time-dependent partial differential equations (PDEs) to optimization problems that are typically solved sequentially. In particular, we employ adaptive mesh refinement based on a dual-weighted residual (DWR) error estimator and combine it with the optimization of the gradient-defining metric in an outer optimization loop. We illustrate the core concepts on a model optimization problem before applying the methodology to density-based topology optimization, addressing both an academic benchmark in one and two space dimensions and the PDE-constrained compliance minimization of a cantilever.
\end{abstract}



\section{Introduction} \label{sec_introduction}

Many problems in science and engineering can be formulated as optimization problems of the form 
\begin{equation}\label{eq:abstract optimization problem}
    \min_{\urm \in U}\Jrm(\urm):= \int_{\Omega}\jrm(\urm)\,\dd{x},
\end{equation}
where $\Omega \subset \R^d$, $d=1,2,3$ is a bounded Lipschitz domain,
$U\subset H$ with $H$ being a Hilbert space and $\mathsf{j}:U\to H$.
For unconstrained optimization problems of this form, the classical gradient descent method, given by the iteration $\urm^{(k+1)} = \urm^{(k)} - \tau \nabla \Jrm(\urm^{(k)})$ and defined via the gradient with respect to a given inner product and a suitable step size, is arguably the most established and widely employed first-order algorithm. Taking the continuous-time limit $\tau \rightarrow 0$, yields the gradient flow equation
\begin{align} \label{eq_abstract_grad_flow_eqn}
    \partial_t \urm + \nabla \Jrm(\urm) = 0, \quad t \in (0,T),
\end{align}
with initial condition $\urm(0) = \urm_0$ which can be interpreted as an evolution problem in pseudotime $t$. Different time integration methods for \eqref{eq_abstract_grad_flow_eqn} give rise to different sequential optimization algorithms. For instance, an explicit Euler discretization yields standard gradient descent, an implicit Euler method recovers the proximal point method in the case of a convex cost function, and even momentum-based methods such as Polyak's heavy ball method or Nesterov's accelerated gradient method can be linked to the numerical integration of the gradient flow equation via multistep methods \cite{ScieurRouletBachAspremont2017}.

Viewing optimization problems through the continuous-time formulation \eqref{eq_abstract_grad_flow_eqn} allows carrying over well-established concepts from the numerical solution of differential equations to optimization. For example, structure-preserving discrete gradient methods from geometric numerical integration have been applied to \eqref{eq_abstract_grad_flow_eqn} to guarantee unconditional energy dissipation across arbitrary step sizes \cite{EhrhardtRiisRingholmSchoenlieb2025}. We also mention \cite{AraujoKrzysikDeSterck2026} where the established multigrid reduction-in-time (MGRIT) algorithm \cite{FalgoutFriedhoffKolevMaclachlan2014} is applied to \eqref{eq_abstract_grad_flow_eqn} to achieve parallelization in pseudotime, i.e., in the direction of optimization iterations,  thereby significantly reducing overall wall-clock time compared to the inherently sequential standard gradient descent method. Moreover, casting optimization as a time-dependent evolution problem via \eqref{eq_abstract_grad_flow_eqn} can enable effective procedures to combine adaptive mesh refinement with gradient-flow time-stepping \cite{HeidStammWihler2021}.

In this work, we exploit this continuous viewpoint in a similar spirit by applying space-time finite element methods to the gradient flow equation \eqref{eq_abstract_grad_flow_eqn} for spatially distributed optimization problems of the form \eqref{eq:abstract optimization problem}. In this setting, the pseudotime variable $t$ is treated like an additional spatial variable, leading to a simultaneous discretization in space and pseudotime. While this results in larger systems of algebraic equations to be solved, this variational framework opens the door not only to parallelization across optimization iterations, but also to fully coupled space-pseudotime parallelization as demonstrated for parabolic problems in \cite{GanderNeumueller2016}. Similarly, rather than coupling spatial refinement sequentially to discrete time-stepping, this framework allows for adaptive mesh refinement simultaneously in space and pseudotime to concentrate computational effort locally in both spatial regions and pseudotime intervals where the optimization dynamics vary most rapidly.

Solving evolutionary problems by space-time methods comes with another challenge compared to classical time-stepping schemes: While time-stepping methods are iterated until a stopping criterion is met, the corresponding time horizon $T$ in \eqref{eq_abstract_grad_flow_eqn} required for $\nabla \Jrm(\urm(T))$ to become sufficiently small is typically unknown in advance. Underestimating $T$ yields suboptimal results, whereas overestimation may come with a significant unnecessary computational overhead. 
If $T$ is underestimated, a straightforward remedy is to restart the solver on consecutive space-time cylinders -- taking the terminal state $\urm(T)$ as initial data for the next cylinder -- until convergence is achieved \cite{Dangal2026}. 
As an alternative, we introduce a variable-metric approach in which $\nabla \Jrm$ is defined with respect to a weighted $L^{2}$-inner product. By optimizing the space-time weight in an outer loop via gradient descent with line search, we aim to drive a terminal stationarity measure $\| \nabla \Jrm(\urm(T))\|^2$ below the desired tolerance at the fixed final time $T$.

In order to illustrate our ideas we will consider the minimization problem 
\begin{equation}\label{eq:model problem}
    \min_{\mathsf{u} \in L^2(\Omega)} \mathsf{J}(\mathsf{u}) = \int_{\Omega}\mathsf{fu}\, \dd{x}
    + \frac{\alpha}{2}\int_{\Omega}\mathsf{u}^2\,\dd{x},
\end{equation}
where $\Omega \subset \R^d$, $d=1,2,3$ is a bounded Lipschitz domain, 
$\mathsf{f}\in L^2(\Omega)$ is a given function and $\alpha>0$ is a regularization parameter. Later we will apply the introduced concepts to the highly non-convex class of density-based topology optimization problems where the aim is to obtain close-to-binary designs. We mention that gradient flows have been considered for topology optimization by means of implicit time-stepping schemes in \cite{GarckeHechtHinzeKahle:2015, Li:2026} and that the space-time idea for time-dependent PDEs has been used in combination with design optimization in \cite{AlexandersenAppel2026, CesaranoDapognyGangl2024, GanglKrenn2023}.

\paragraph{Structure} 
The remainder of this manuscript is organized as follows. Section~\ref{sec_grad_flow_space_time} introduces the general gradient flow framework and presents an analysis and numerical experiments for the space-pseudotime discretization of model problem \eqref{eq:model problem}. We discuss the dual weighted residual method for goal oriented error estimation in Section \ref{sec_adaptivity} and present results for the model problem on adaptively refined meshes. Section \ref{sec_opti_descent} introduces the idea to optimize the variable metric defining the gradient of the cost function in an outer optimization loop. Finally, in Section \ref{sec_topo}, we apply the presented approach to an academic and a physical topology optimization problem. We conclude the article with a discussion on potential extensions in Section \ref{sec_outlook}.

\paragraph{Notation} We use sans-serif notation for purely spatial quantities, e.g., $\mathsf{u}=\mathsf{u}(x)$ and standard italic for quantities depending also on pseudotime $t$, e.g., $u=u(x,t)$. Given a spatial domain $\Omega \subset \mathbb R^d$ and a pseudotime interval $(0,T)$, we denote the corresponding space-pseudotime cylinder by $Q:=\Omega \times (0,T) \subset \mathbb R^{d+1}$. For function spaces with respect to spatial domains $W \subset U \subset H \subset U^* \subset W^*$, we introduce the Bochner spaces $Y:= L^2(0,T; U)$ and $Z:= L^2(0,T; W)$ such that $Z \subset Y \subset L^2(0,T; H) \subset Y^* \subset Z^*$. Moreover, we will use the space $X:= \{u \in Y: \partial_t u \in Y^*\}$. Finally, the notation $\spf{\cdot}{\cdot}_Q$ denotes the duality pairing $\langle \cdot , \cdot \rangle_{Y^* \times Y}$ as an extension of the $L^2(0,T; H)$ inner product.

\section{A space-time formulation of the gradient flow equation} 
\label{sec_grad_flow_space_time}
We introduce a space-time variational formulation of the gradient flow equation \eqref{eq_abstract_grad_flow_eqn} first for an abstract optimization problem of the type \eqref{eq:abstract optimization problem} and then, more specifically, for model problem \eqref{eq:model problem}.
\subsection{Formulation in the general case}
Let $T>0$ and recall $U \subset H$ with $H$ a Hilbert space. Given $\mathsf{j} : U \rightarrow H$, we define
\begin{equation*}
    j:L^2(0,T;U) \to L^2(0,T;H),~ u \mapsto j(u), ~ j(u)(x,t):= \mathsf{j}(u(t))(x),
\end{equation*}
and $J:L^2(0,T;U) \to \R$ as
\begin{align*}
    J(u):= \int_0^T\int_\Omega j(u)(x,t) \, \dd{x}\dd{t}
    = \int_0^T \int_\Omega \mathsf{j}(u(t))(x)\,\dd{x}\dd{t} = \int_0^T \mathsf{J}(u(t))\,\dd{t}.
\end{align*}
The gradient flow equation of \eqref{eq:abstract optimization problem} is to find 
$u:\Omega \times (0,T) \to \R$ such that
\begin{subequations}\label{eq:abstract gradient flow}
    \begin{alignat}{2}
        \partial_t u + \DD J(u) &= 0 & \quad &\text{in } L^2(0,T;U^*),\\
        u(\cdot,0) &= u_0 & \quad &\text{in }H.
    \end{alignat}
\end{subequations}
Note that this system may have to be supplemented by suitable boundary conditions for $u$
depending on the considered problem \eqref{eq:abstract optimization problem}
at hand.
\begin{remark}
    If we have
    \begin{equation*}
        \DD J(u)(v) = \int_Q Dj(u)(v) \, \dd{x}\dd{t} = \int_Q g_J(u) v \, \dd{x}\dd{t}
        = \int_Q g_{\mathsf{J}}(u(t))v\, \dd{x}\dd{t}
    \end{equation*}
    the gradient flow equation can be stated as 
    \begin{subequations}\label{eq:abstract gradient flow pointwise}
    \begin{alignat}{2}
        \partial_t u(x,t) + g_J(u)(x,t) &= 0 & \quad &\text{for } x \in Q,\\
        u(x,0) &= u_0 & \quad &\text{for }x \in \Omega.
    \end{alignat}
    \end{subequations}
\end{remark}

The space-time variational formulation of \eqref{eq:abstract gradient flow} is to find 
$u \in X$ with $u(\cdot,0) = u_0 \in H$ such that
\begin{equation}\label{eq:VarForm abstract gradient flow}
    \spf{\partial_t u}{v}_Q + \DD J(u)(v) = 0
\end{equation}
is satisfied for all $v \in Y$.
In some situations, e.g., when considering discontinuous functions, 
it might be of interest to consider more general descent directions. For this case 
we introduce an opertor $A:L^2(0,T;W) \to L^2(0,T;W^*)$
in order to extend \eqref{eq:abstract gradient flow} to find $u:\Omega \times (0,T) \to \R$ and 
$w:\Omega \times (0,T) \to \R$ such that (cf. \cite[cf. p. A1855]{GarckeHechtHinzeKahle:2015})
\begin{subequations}\label{eq:general abstract gradient flow}
    \begin{alignat}{2}
        \partial_t u + w &= 0 & \quad &\text{in } L^2(0,T;U^*),\\
        Aw - \DD{J}(u) &= 0 & \quad &\text{in } L^2(0,T;W^*), \\
        u(\cdot,0) &= u_0 & \quad &\text{in }H.
    \end{alignat}
\end{subequations}
Depending on the problem at hand one may need to complement 
\eqref{eq:general abstract gradient flow} with suitable boundary conditions for $u$ and $w$.
The space-time variational formulation of \eqref{eq:general abstract gradient flow} 
is to find  $(u,w) \in X\times Z$ with $u(\cdot,0) = u_0$ such that 
\begin{equation}\label{eq:VarForm of general abstract gradient flow}
    \spf{\partial_t u}{\tq}_Q + \spf{w}{\tq}_{L^2(0,T;H)} = 0, \quad 
    \spf{Aw}{v}_Q - \DD{J}(u)(v) = 0 ,
\end{equation}
is satisfied for all $(\tq,v) \in Y \times Z$.

\subsection{Numerical strategies} \label{sec_num_strategies}
Let $X_h\subset X$, $Y_h \subset Y$, $Z_h \subset Z$ be some finite dimensional subspaces. 
Then, the discrete variational formulation of 
\eqref{eq:VarForm abstract gradient flow} reads to find 
$u_h \in X_h$ with $u_h(\cdot,0) = u_{0,h}$ such that 
\begin{equation}\label{eq:discrete VarForm gradient flow abstract}
    \spf{\partial_t u_h}{v_h}_Q + \DD J(u_h)(v_h) = 0 
\end{equation} 
is satisfied for all $v_h \in Y_h$. In the same manner we formulate the discrete 
Galerkin variational formulation of \eqref{eq:VarForm of general abstract gradient flow}, which 
is to find $(u_h,w_h)\in X_h\times Z_h$ with $u_h(\cdot,0) = u_{0,h}$ such that 
\begin{equation}\label{eq:discrete VarForm of general abstract gradient flow}
    \spf{\partial_t u_h}{\tq_h}_Q + \spf{w_h}{\tq_h}_{L^2(0,T;H)} = 0, \quad 
    \spf{Aw_h}{v_h}_Q - \DD{J}(u_h)(v_h) = 0 
\end{equation}
holds for all $(\tq_h,v_h)\in Y_h \times Z_h$.

In general, the discrete variational problems \eqref{eq:discrete VarForm gradient flow abstract} and \eqref{eq:discrete VarForm of general abstract gradient flow} result in large systems of nonlinear equations. Throughout this work we solve these systems by a damped Newton method with a line search ensuring a decrease of the residual. The arising linearized equations are solved by the parallel sparse direct solver \texttt{Pardiso} on 24 cores. 

For the case where the arising systems of linear equations corresponding to a discretization of the full space-time cylinder $Q=\Omega \times (0,T)$ are too large to be solved efficiently, we propose the following alternative strategy: One can divide the time interval of interest $(0,T)$ into $n$ sub-intervals $(\frac{i-1}{n} T, \frac{i}{n}T)$, $i=1,\dots,n$, of length $T/n$ and sequentially solve the space-time formulations \eqref{eq:discrete VarForm gradient flow abstract} or \eqref{eq:discrete VarForm of general abstract gradient flow} on these sub-intervals, each time taking the terminal state from the previous sub-interval (or a projection thereof onto the bottom of the space-time mesh) as initial condition $u_{0,h}$ for the next one. We will refer to this strategy as \textit{time-slab stepping}. This strategy can also be used to post-iterate in case the optimization variable is not yet stationary at time $T$.

\subsection{Application to model problem}
In order to derive the formulation for our model problem, we rewrite problem \eqref{eq:model problem}
in the space-time context. In view of our abstract setting we have 
$U=H=L^2(\Omega)$. Using $f\in L^2(Q)$ with $f(x,T) = \mathsf{f}(x)$
    the space-time functional $J:L^2(Q) \to \R$  reads 
    \begin{equation*}
        J(u) = \int_Q f u\,\dd{x}\dd{t} + \frac{\alpha}{2}\int_Q u^2\dd{x}\dd{t},
    \end{equation*} 
    with the corresponding derivatives 
    \begin{equation*}
        DJ(u)(v) = \spf{f + \alpha u}{v}_{L^2(Q)},\quad  
        D^2J(u)(w,v) = \spf{\alpha w}{v}_{L^2(Q)},
    \end{equation*}
    for $u,v,w\in L^2(Q)$.
    For the spaces $X= H^1(0,T;L^2(\Omega))$ and $Y= L^2(Q)$
    the space-time variational formulation 
    \eqref{eq:VarForm abstract gradient flow} is to find 
    $u \in X$ with $u(\cdot,0) = u_0 \in L^2(\Omega)$ such that 
    \begin{equation}\label{eq:VarForm p=2 for simple example}
        b(u,v):=\spf{\partial_t u}{v}_{L^2(Q)} + \alpha\spf{u}{v}_{L^2(Q)} = -\spf{f}{v}_{L^2(Q)}
    \end{equation}
    is satisfied for all $v\in Y$.
    We can also state the variational formulation \eqref{eq:VarForm of general abstract gradient flow}
    for this particular example. 
    For the choice $W=H^1(\Omega)$ we have $Z= L^2(0,T;H^1(\Omega))$ and $A:Z\to Z^*$ given by 
    \begin{equation*}
        \spf{Aw}{v}_Q: = \spf{w}{v}_{L^2(Q)} + \delta_A \spf{\nabla_x w}{\nabla_x v}_{L^2(Q)}
    \end{equation*}
    for $w,v\in Z$ and $\delta_A > 0$ the variational formulation 
    is 
    to find $(u,w) \in X \times Z$ with $u(\cdot,0) = u_0$ such that 
    \begin{subequations}\label{eq:VarForm generalized mixed gradient flow for simple example}
        \begin{align}
        \spf{\partial_t u}{\tq}_Q + \spf{w}{\tq}_{L^2(Q)} &= 0, \label{eq:VarForm generalized mixed gradient flow for simple example 1st} \\
        \spf{w}{v}_{L^2(Q)} +\delta_A \spf{\nabla_x w}{\nabla_x v}_{L^2(Q)}
         - \alpha\spf{u}{v}_{L^2(Q)} &= \spf{f}{v}_{L^2(Q)}, \label{eq:VarForm generalized mixed gradient flow for simple example 2nd}
    \end{align}
    \end{subequations} 
    holds for all $(\tq,v) \in Y\times Z$. Note that homogeneous Neumann boundary 
    conditions $\frac{\partial w}{\partial n} =0$ are incorporated in this weak formulation. Also note that, since in this example the cost function is quadratic, the gradient flow equations \eqref{eq:VarForm p=2 for simple example} and \eqref{eq:VarForm generalized mixed gradient flow for simple example} are linear.
    \subsubsection{Solvability analysis}
    In what follows we analyse the variational formulation 
    \eqref{eq:VarForm p=2 for simple example} in more detail.
    We use the spaces
    \begin{equation*}
        X:= H^1(0,T;L^2(\Omega)),~
        X_0:= \left\{u \in X:~u(\cdot,0) = 0 \in L^2(\Omega)\right\},~
        Y:= L^2(Q).
    \end{equation*}
    The related norms read 
    \begin{equation*}
        \|v\|_Y:= \sqrt{\spf{\alpha v}{v}_{L^2(Q)}},~
        \|u\|_X:=\sqrt{\|\partial_t u\|_{Y^*}^2 + \|u\|_{Y}^2} 
        = \sqrt{\|w_u\|_{Y}^2 + \|u\|_{Y}^2},
    \end{equation*}
    with the Riesz representative $w_u \in Y$ of $\partial_t u$ which is the unique solution of the variational problem 
    \begin{equation*}
        \spf{\alpha w_u}{v}_{L^2(Q)} = \spf{\partial_t u}{v}_{L^2(Q)}
    \end{equation*}
    for all $v \in Y$, i.e., $w_u = \alpha^{-1} \partial_t u$.
    Thus, we have that the bilinear form $b:X \times Y \to \R$ satisfies 
    \begin{equation}
        |b(u,v)| \leq \sqrt{2} \|u\|_X \|v\|_Y,
    \end{equation}
    i.e., it is bounded.  In order to compute a solution to 
    \eqref{eq:VarForm p=2 for simple example} we consider the splitting 
    $u = \tilde{u} + \tilde{u}_0$, where $\tilde{u}\in X_0$ and $\tilde{u}_0 \in X$
    is an extension of the initial datum satisfying 
    $\tilde{u}_0(\cdot,0) =u_0 \in L^2(\Omega)$. Note that $u_0 \in L^2(\Omega)$ ensures 
    the existence of such an extension \cite{LoescherReichletSteinbach:2026}. Hence, it remains to find 
    $\tilde{u} \in X_0$ such that 
    \begin{equation}\label{eq:reduced VarForm p=2 for simple example} 
        b(\tilde{u},v) = -\spf{f}{v}_{L^2(Q)} - b(\tilde{u}_0,v)
    \end{equation}
    holds for all $v \in Y$. For the bilinear form there holds the inf-sup 
    stability condition, \cite{KoetheLoescherSteinbach:2026,KoetheSteinbach:2026,Steinbach:2015}
    \begin{equation*}
        \|u\|_X \leq \sup_{0 \neq v\in Y}\frac{b(u,v)}{\|v\|_Y}\quad \text{for all } u\in X_0.
    \end{equation*}  
    Moreover, for $v \in L^2(Q)\setminus\{0\}$ we can define 
    $u_v:= \int_0^t v(x,s)\,\dd{s}$ which fulfills $u_v(\cdot,0) = 0$, 
    $\partial_t u_v = v \in Y$, i.e., $u_v \in X_0$. Now, we have 
    \begin{align*}
        b(u_v,v) &= \spf{\partial_t u_v}{v}_{L^2(Q)} + \alpha\spf{u_v}{v}_{L^2(Q)}\\
        &= \|v\|_{L^2(Q)}^2 + \alpha \spf{u_v}{\partial_t u_v}_{L^2(Q)}\\
        &= \|v\|_{L^2(Q)}^2 + \frac{\alpha}{2}\left(\|\gamma_T u_v\|_{L^2(\Omega)}^2 
        - \|\gamma_0 u_v\|_{L^2(\Omega)}^2\right)>0,  
    \end{align*}
    which gives surjectivity of the bilinear form $b$. Thus, the variational formulation 
    \eqref{eq:reduced VarForm p=2 for simple example} admits a unique solution by the 
    Theorem of Banach-Ne\v{c}as-Babu\v{s}ka.

    For the discretization we choose 
    conforming subspaces $X_{0,h}\subset X$, $Y_h \subset Y$, where we assume 
    $X_{0,h}\subset Y_h$.
    The related Galerkin variational formulation is to find $\tilde{u}_{h}
    \in X_{0,h}$ such 
    that 
    \begin{equation}\label{eq:reduced discrete VarForm p=2 simple example}
        b(\tilde{u}_h,v_h) = -\spf{f}{v}_{L^2(Q)}-b(\tilde{u}_0,v_h)
    \end{equation}
    is satisfied for all $v_h\in Y_h$. When using the discrete norm
    \begin{equation*}
        \|u\|_{X,h}:= \sqrt{\|u\|_Y^2 + \|w_{u,h}\|_Y^2},
    \end{equation*}
    where $w_{u,h}\in Y_h$ solves 
    \begin{equation*}
        \spf{\alpha w_{u,h}}{v_h}_{L^2(Q)} = \spf{\partial_t u}{v_h}_Q\quad \text{for all }
        v_h \in Y_h
    \end{equation*}
    one can, as in the continuous case, prove the inf-sup stability condition \cite{KoetheLoescherSteinbach:2026,KoetheSteinbach:2026,Steinbach:2015}
    \begin{equation*}
        \|u_h\|_{X,h} \leq \sup_{0 \neq v_h \in Y_h}\frac{b(u_h,v_h)}{\|v_h\|_Y}
        \quad \text{for all } u_h \in X_{0,h}
    \end{equation*}
    which ensures unique solvability of 
    \eqref{eq:reduced discrete VarForm p=2 simple example}.

     For the solvability of the mixed system \eqref{eq:VarForm generalized mixed gradient flow for simple example} we first note that \eqref{eq:VarForm generalized mixed gradient flow for simple example 2nd} is given by 
    $Aw = g$ with $\spf{g}{v}_Q = \spf{f}{v}_{L^2(Q} + \alpha \spf{u}{v}_{L^2(Q}$. Further, we see that the operator $A:Z\to Z^*$
    is defined in terms of the spatial operator $\mathsf{A}:H^1(\Omega) \to (H^1(\Omega))^*$ via 
    \begin{equation*}
        \spf{Aw}{v}_Q = \int_0^T\spf{\mathsf{A}w(t)}{v(t}_\Omega\,\dd{t}.
    \end{equation*}
    Since $\mathsf{A}$ is bounded and elliptic and hence also $A$ we conclude by the Lemma of Lax--Milgram 
    that both operators are isomorphisms and that $\mathsf{A}$ and $A$ are bounded. Since $A^{-1}$ acts pointwise in time through $\mathsf{A}^{-1}$, i.e.,
    \begin{equation*}
        \spf{A^{-1}g}{f}_Q = \int_0^T\spf{\mathsf{A^{-1}g(t)}}{f(t)}_{\Omega}\,\dd{t}
    \end{equation*}
    substituting $w = A^{-1}g$ into \eqref{eq:VarForm generalized mixed gradient flow for simple example 1st} yields the evolution problem 
    \begin{equation*}
        \partial_t u(t)+\alpha \mathsf{K}u(t)=-\mathsf{K}f(t)
        \quad\text{for a.e. }t\in(0,T),
        \qquad u(0)=u_0,
    \end{equation*}
    where $\mathsf{K}:= \restr{\mathsf{A}^{-1}}{L^2(\Omega)}$ is a linear bounded operator in $L^2(\Omega)$ due to the continuous embedding $H^1(\Omega)\hookrightarrow L^2(\Omega)$.
    Hence, the operator $-\alpha K$ generates a uniformly continuous semigroup on $L^2(\Omega)$ and standard semigroup theory, see e.g., \cite{Pazy:1983}, guarantees the existence of a unique solution
    $u\in H^1(0,T;L^2(\Omega))$.
    Consequently, \(w=A^{-1}(f+\alpha u)\in Z\), and the mixed system admits a unique solution.

    \subsubsection{Numerical example}
\begin{figure}
        \begin{minipage}[b]{0.49\textwidth}
            \centering
            \includegraphics[trim = 400 100 400 150px,clip, width=.8\textwidth]{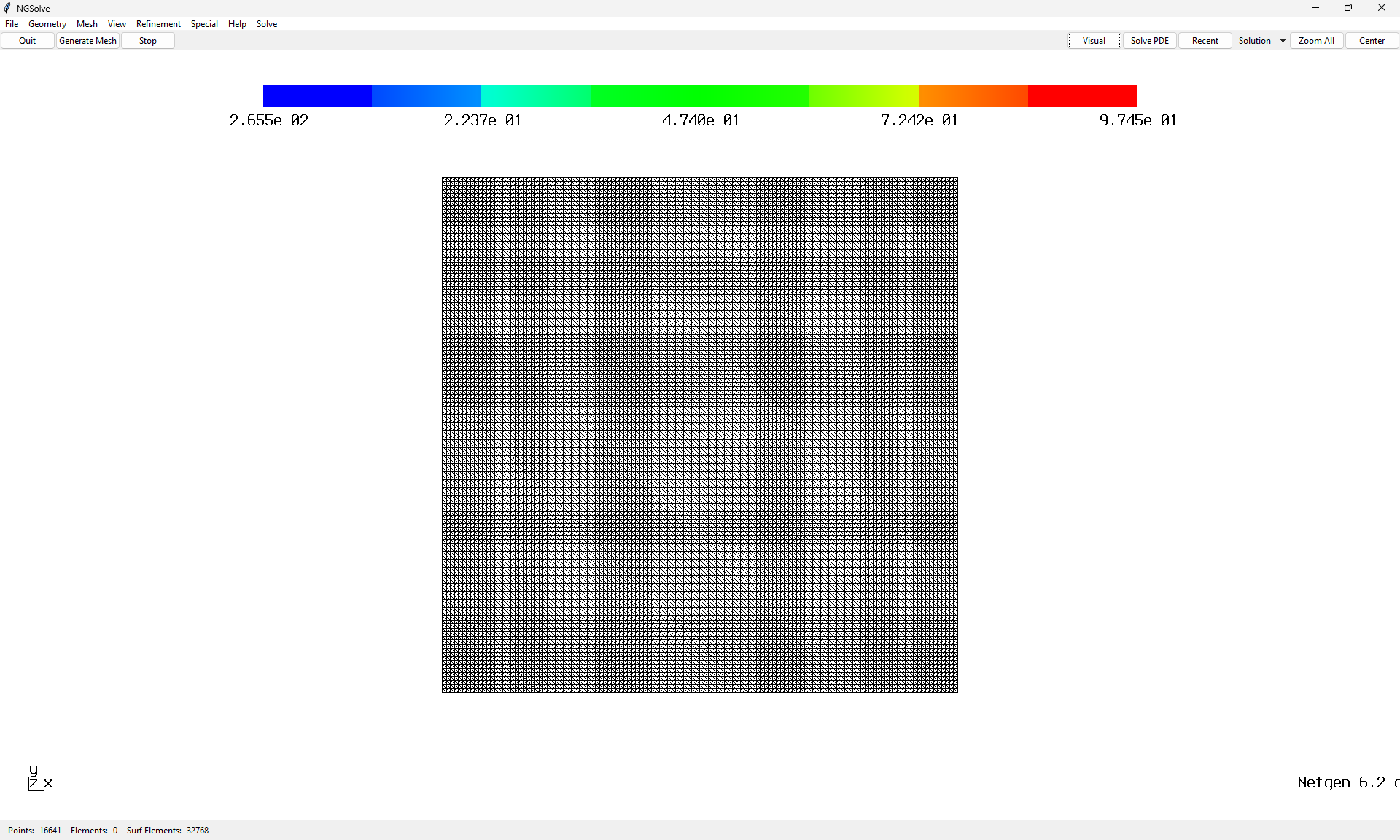}
        \end{minipage}
        \centering 
        \begin{minipage}[b]{0.49\textwidth}
        \includegraphics[width = \textwidth]{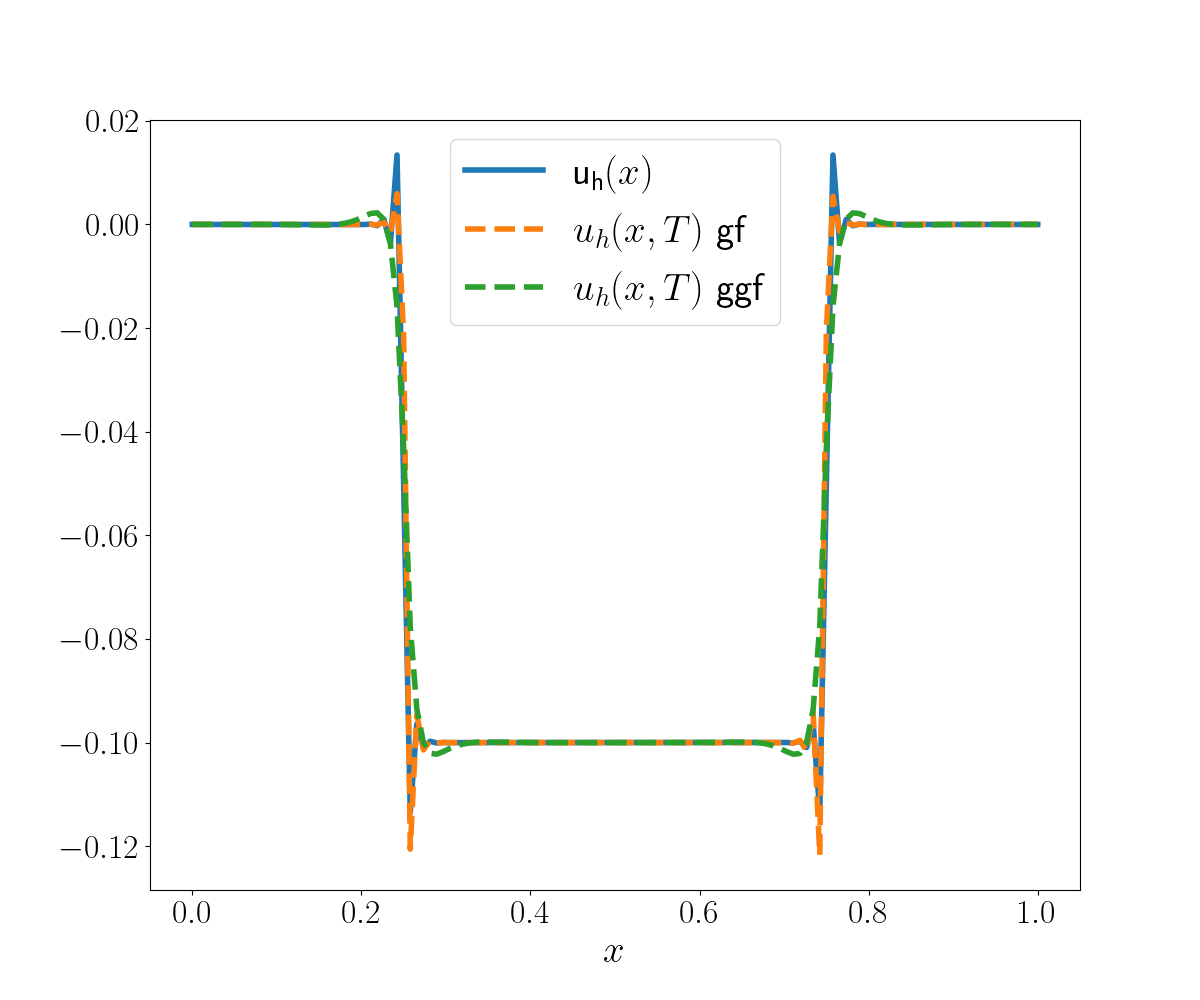}
        \end{minipage}
        \caption{Left: Uniform mesh of space-time domain $Q=(0,1)^2$ with 128 $\times$ 128 elements. Right: Numerical solutions in case of the discontinuous function \eqref{eq:f simple example}. Discrete $L^2$ projection $\mathsf{u}_h$ as well as solutions to gradient flow (gf) equation \eqref{eq:VarForm p=2 for simple example} and generalized gradient flow (ggf) equation \eqref{eq:VarForm generalized mixed gradient flow for simple example}.}
        \label{abb:uhatT for simple example}
    \end{figure}

\begin{figure}
        \centering
        \hfill
        \begin{minipage}[b]{0.49\textwidth}
            \centering
            \includegraphics[trim = 235 100 230 70px,clip,width=\textwidth]{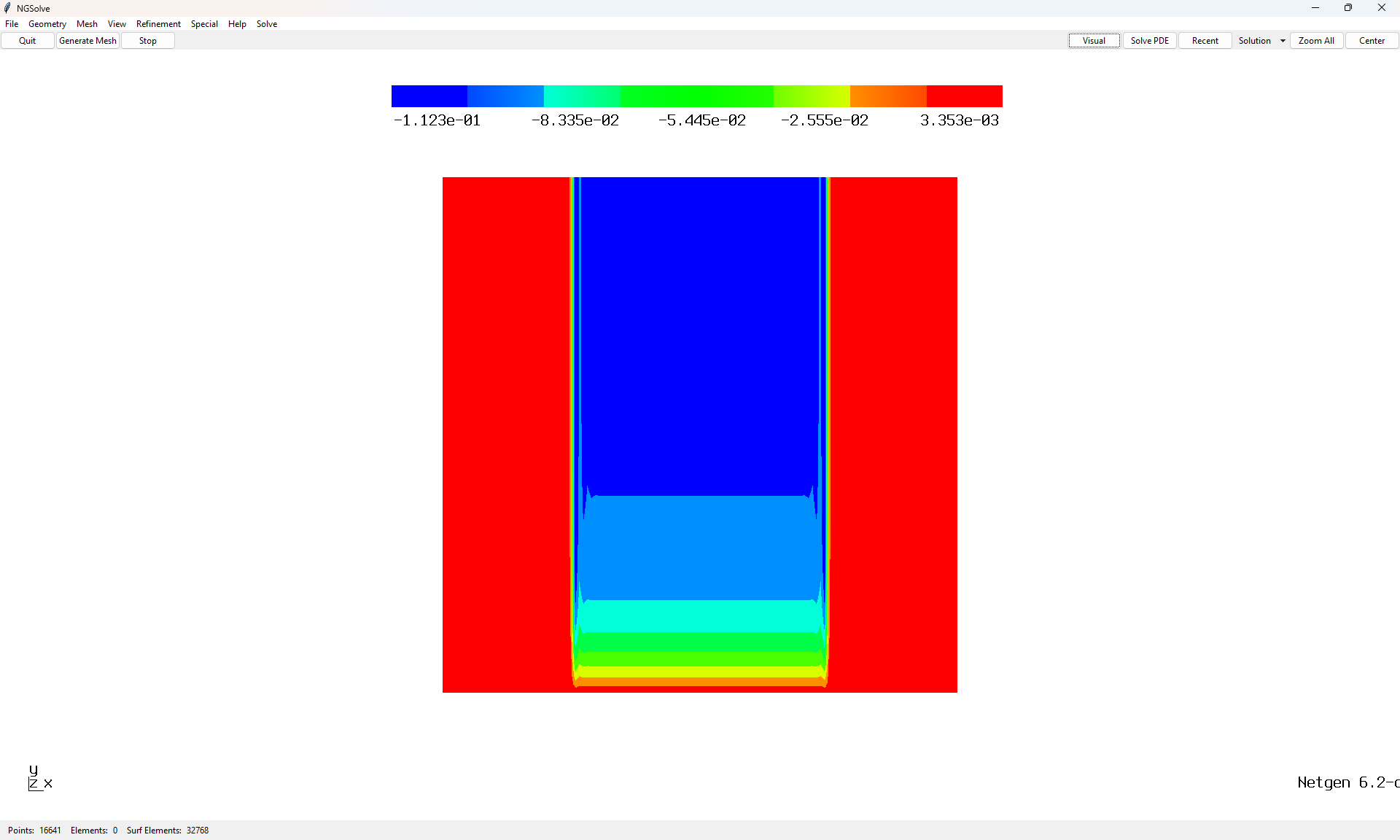}
        \end{minipage}
        \hfill
        \begin{minipage}[b]{0.49\textwidth}
            \centering
            \includegraphics[trim = 235 100 230 70px,clip,width=\textwidth]{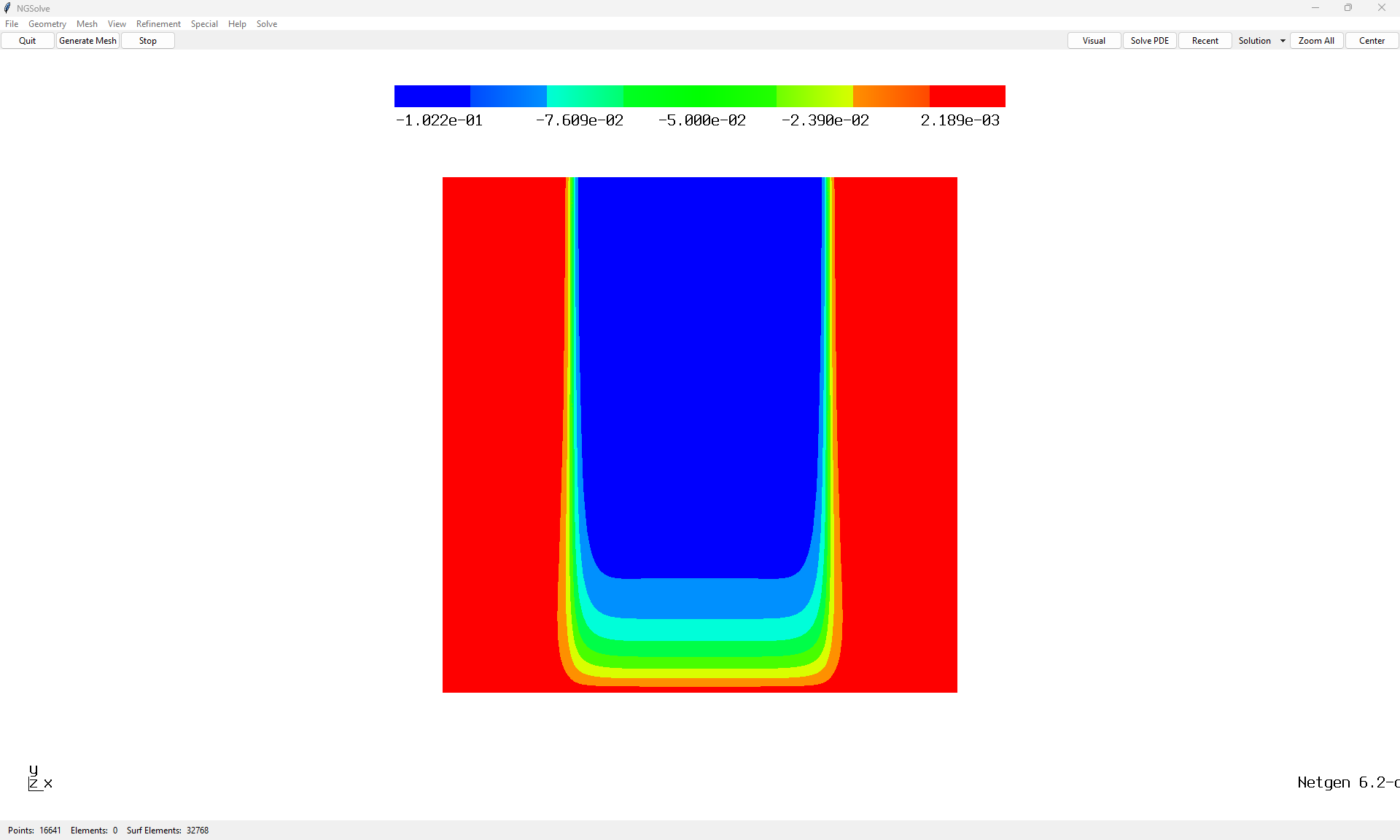}
        \end{minipage}
        \caption{Numerical results for model problem \eqref{eq:model problem} with $\alpha = 10$ plotted in the space-time domain $Q=(0,1)^2$.
        Left: Solution $u_h$ to gradient flow equation \eqref{eq:VarForm p=2 for simple example}. 
        Right: Solution $u_h$ to generalized gradient flow equation \eqref{eq:VarForm generalized mixed gradient flow for simple example}. }
        \label{abb:numerical results for for simple example uniform}
    \end{figure}

    The aim of this example is to solve 
    \eqref{eq:VarForm p=2 for simple example} and 
    the more general 
    mixed space-time variational formulation \eqref{eq:VarForm generalized mixed gradient flow for simple example}
    and to illustrate the effect of a more regular descent direction.
    In the numerical test we consider $\Omega = (0,1)$ and a 
    piecewise constant function $\mathsf{f}:\Omega \to \R$
    \begin{equation}\label{eq:f simple example}
        %f(x) = h(x-0.25)-h(x-0.75), \quad h(s) = \frac{1}{1+e^{-2ks}}, \quad k=20.
        \mathsf{f}(x) = \begin{cases}
            1, & \text{for }x \in \left(\frac{1}{4},\frac{3}{4}\right),\\
            0, & \text{else}.
        \end{cases}
    \end{equation}
    For $f\in L^2(Q)$ we use $f(x,t) = \mathsf{f}(x)$. In view of this choice the 
    exact solution of \eqref{eq:VarForm p=2 for simple example} reads 
    \begin{equation}\label{eq:exact solution simple gradient flow for f=f(x)}
        u(x,t) = e^{-\alpha t}\left(u_0 + \frac{\mathsf{f}(x)}{\alpha}\right) - \frac{\mathsf{f}(x)}{\alpha}.
    \end{equation}
    We choose as a final time horizon $T=1$ which results in $Q=(0,1)^2$. We use finite element spaces
    $X_{0,h} = Y_h = \spann\{\varphi_i\}_{i=1}^{M_X}$,
    $Z_h = \spann\{\varphi_i\}_{i=1}^{M_Z}$ of piecewise linear and continuous 
    basis functions, which are defined with respect to an admissible and locally 
    quasi-uniform decomposition of the space-time domain $Q$ into simplicial 
    shape regular space-time finite elements. We compute solutions 
    to \eqref{eq:VarForm p=2 for simple example} and 
    \eqref{eq:VarForm generalized mixed gradient flow for simple example} for the parameter $\delta_A=10^{-3}$ 
    on a uniform mesh with $128\times 128$ elements.
    For the choice $\alpha =10$, the results are given 
    in Fig. \ref{abb:uhatT for simple example} and \ref{abb:numerical results for for simple example uniform}. 
    For a comparison we also included the solution of the stationary problem 
    $\DD{\mathsf{J}}(\mathsf{u})(\mathsf{v}) = 0$, which in this particular case is to 
    find $\mathsf{u}\in L^2(0,1)$ such that
    \begin{equation}\label{eq:VarForm of DJ(u)=0 stationary}
        \alpha \spf{\mathsf{u}}{\mathsf{v}}_{L^2(0,1)} = -\spf{\mathsf{f}}{\mathsf{v}}_{L^2(0,1)}
    \end{equation}
    is satisfied for all $\mathsf{v} \in L^2(0,1)$. In fact, $\mathsf{u}$ is the 
    $L^2$-projection of $-\mathsf{f}/\alpha$. We see that the numerical solutions to 
    \eqref{eq:VarForm p=2 for simple example} and 
    \eqref{eq:VarForm generalized mixed gradient flow for simple example} obtained at $T$
    are in good agreement with the $L^2$-projection $\mathsf{u}_h$. Furthermore,
    we see some oscillations around the interface, which are typical 
    when using $L^2$ regularization in combination with discontinuous 
    functions. The numerical solution $u_h$ to 
    \eqref{eq:VarForm generalized mixed gradient flow for simple example} reduces
    these oscillations as it uses a descent direction in $L^2(0,T;H^1(\Omega))$.

\begin{figure}
        \centering
        \hfill
        \begin{minipage}[b]{0.49\textwidth}
            \centering
            \includegraphics[trim = 235 100 230 70px,clip,width=\textwidth]{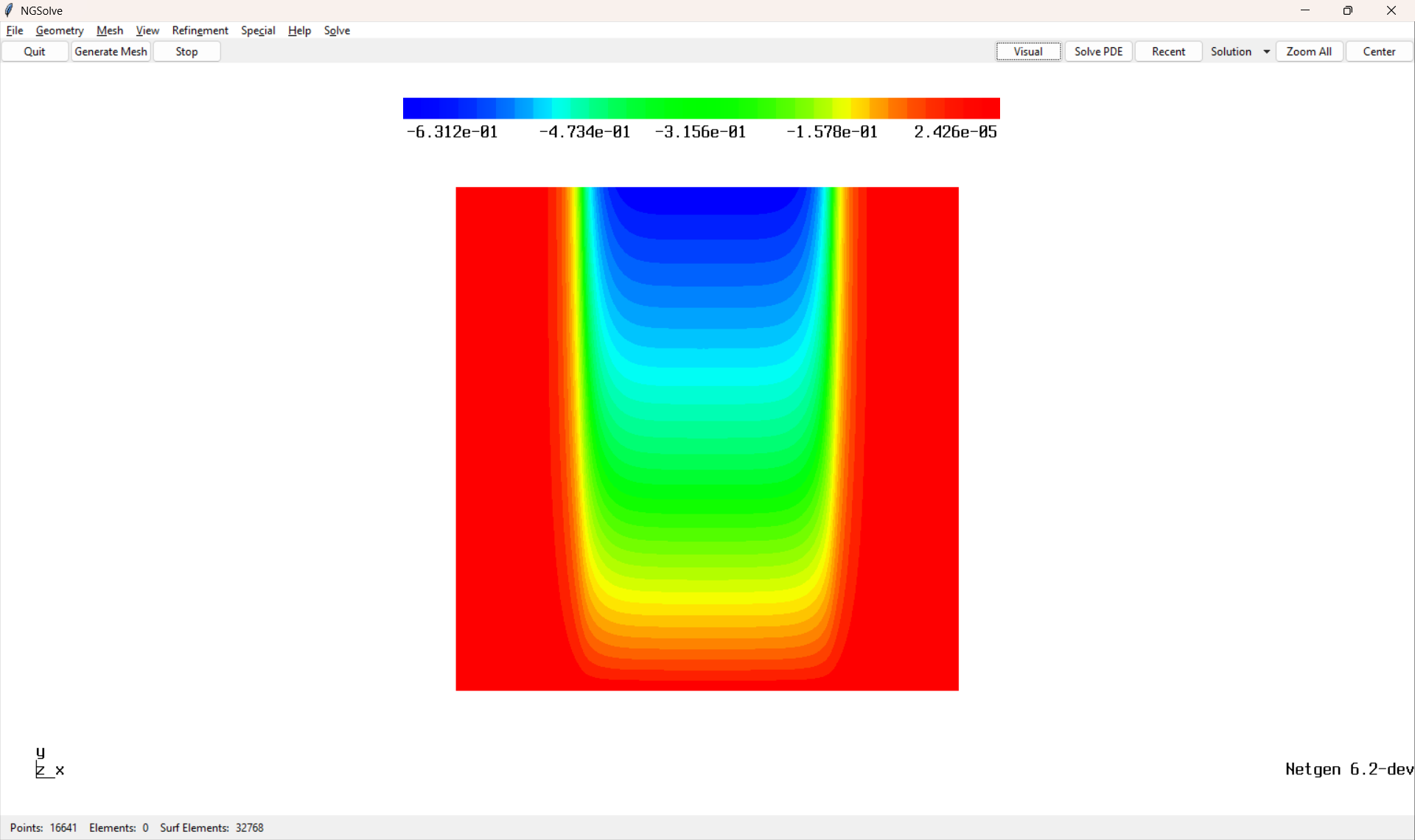}
        \end{minipage}
        \hfill
        \begin{minipage}[b]{0.49\textwidth}
            \centering
            \includegraphics[trim = 235 100 230 70px,clip,width=\textwidth]{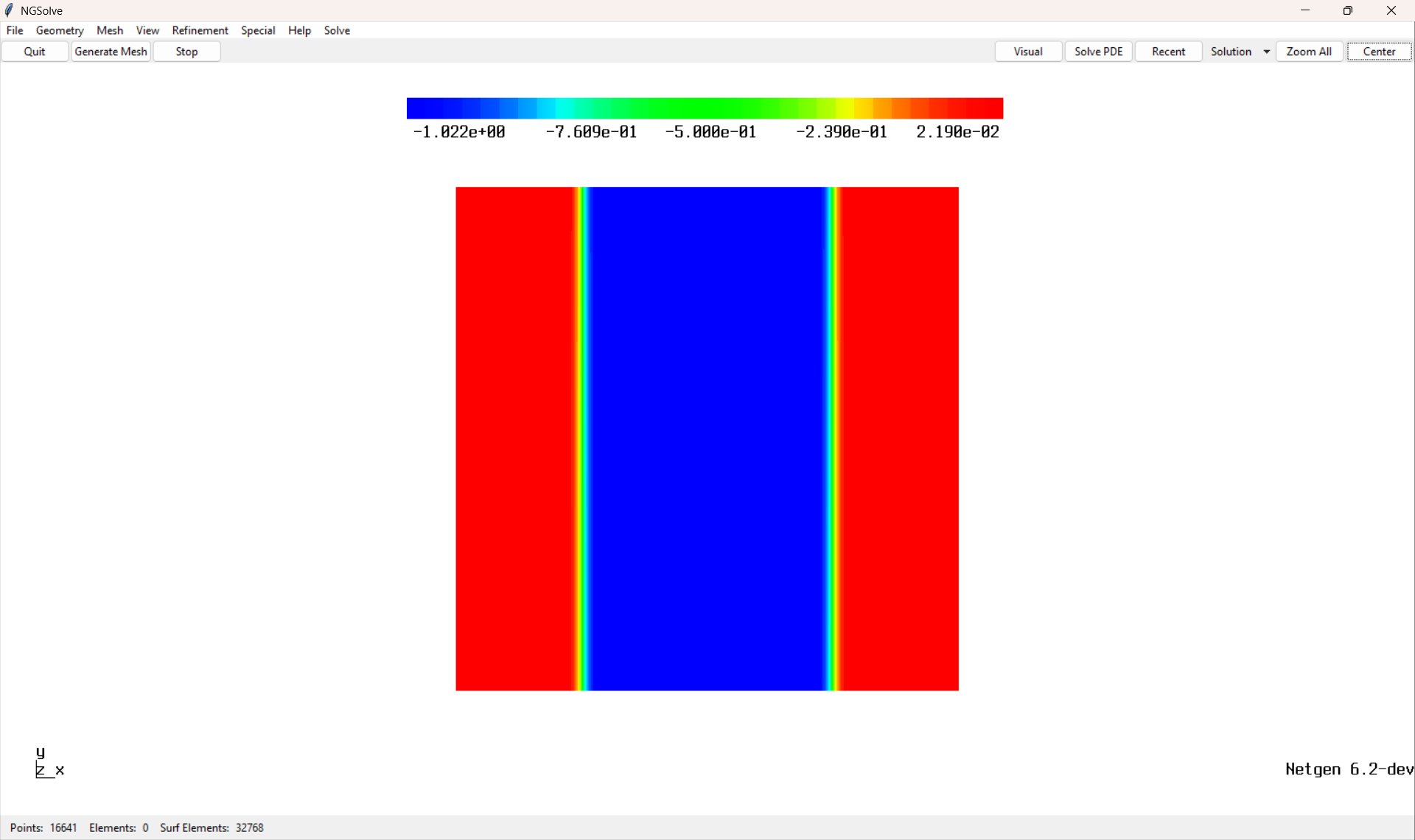}
        \end{minipage}
        \caption{Solution $u_h$ to generalized gradient flow equation \eqref{eq:VarForm generalized mixed gradient flow for simple example} for model problem \eqref{eq:model problem} with $\alpha = 1$ plotted in the space-time domain.
        Left: First iteration of time-slab stepping, $t \in (0,1)$.
        Right: Tenth iteration of time-slab stepping, $t \in (9,10)$.
        }
        \label{fig_slab_stepping}
    \end{figure}

    Figure \ref{fig_slab_stepping} (left) shows the solution $u_h$ to \eqref{eq:VarForm generalized mixed gradient flow for simple example} again for $T=1$, but now with $\alpha=1$. Here, it is obvious that the gradient flow is not stationary at $T=1$ yet. Therefore, we apply the time-slab stepping approach described in Section~\ref{sec_num_strategies} to post-iterate until $T=10$. The space-time cylinder corresponding to the time interval $(9,10)$ is depicted in Figure \ref{fig_slab_stepping} (right).
    
\section{Adaptivity} \label{sec_adaptivity}
One of the advantages of solving the gradient flow equation within a 
space-time finite element method is the 
possibility to use adaptive mesh refinement in space and time simultaneously.
In this section we discuss how to incorporate the solution of 
\eqref{eq:VarForm abstract gradient flow} and \eqref{eq:VarForm of general abstract gradient flow}
into an adaptive refinement process. Here, we focus on a functional (goal oriented)
error estimator based on the  
dual weighted residual (DWR) method \cite{BeckerRannacher:2001}. 
\subsection{DWR method for the abstract formulation} \label{sec_dwr_abstract}
Let $F:L^2(0,T;U) \to \R$ be a functional in whose evaluation we are interested 
in. Note that we can choose $F \neq J$. The error estimator is obtained by 
considering the minimization problem
\begin{equation*}
    F(u)\to \min!\quad s.t.\quad \partial_t u + \DD{J}(u) = 0,~ u(\cdot,0) = 0.
\end{equation*}
Note that for ease of presentation we restrict to homogeneuous initial condition. In order 
to derive the first order optimality conditions we set up the Langrangian 
%Setting up the Langrangian $\mathcal{L}:X\times Y \to \R$
\begin{equation*}
    \mathcal{L}(u,p) = F(u) + \spf{\partial_t u }{p}_Q+\DD{J}(u)(p)
\end{equation*}
and differentiate with respect to each variable. The optimality system is then 
to find $(u,p) \in X_0 \times X_T$ such that 
\begin{equation}\label{eq:VarForm of optimaliy system dwr method for gf}
    \spf{\partial_t u}{\tq}_Q + \DD{J}(u)(\tq) = 0, \quad 
    -\spf{\partial_t p}{v}_Q+ \DD^2{J}(u)(v,p) = -\DD{F}(u)(v)
\end{equation}
holds for all $(\tq,v) \in Y \times Y$, where $X_0:=\{u \in X:~ u(\cdot,0) = 0\}\subset X$ contains functions 
with zero initial condtions and 
$X_T:= \{p\in X:~p(\cdot,T) = 0\} \subset X$ contains functions with zero terminal conditions.
Let $X_{h}\subset X$, and $Y_h \subset Y$ be some finite dimensional subspaces.
Further, let $X_{0,h} = X_h \cap X$ and $X_{T,h} = X_h\cap X_T$.
The discrete Galerkin variational formulation of 
\eqref{eq:VarForm of optimaliy system dwr method for gf} is then to find 
$(u_h,p_h) \in X_{0,h} \times X_{T,h}$ such that 
\begin{equation}\label{eq:Discrete VarForm of optimaliy system dwr method for gf}
    \spf{\partial_t u_h}{\tq_h}_Q + \DD{J}(u_h)(\tq_h) = 0, \quad 
    -\spf{\partial_t p_h}{v_h}_Q+ \DD^2{J}(u_h)(v_h,p_h) = -\DD{F}(u_h)(v_h)
\end{equation}
holds for all $(\tq_h,v_h) \in Y_h \times Y_h$.
The error can be expressed via the identity, cf. \cite{BeckerRannacher:2001}
\begin{align*}
    F(u)- F(u_h) &= 
    \frac{1}{2}\left[\spf{\partial_t u_h}{p-p_h}_Q + \DD{J}(u_h)(p-p_h)\right] \\
    &+
    \frac{1}{2}\left[\DD{F}(u_h)(u-u_h) - 
    \spf{\partial_t p_h}{u-u_h}_Q +  \DD^2{J}(u_h)(u-u_h,p_h)\right]\\
    &+ \mathcal{R}^{(3)},
\end{align*}
where $\mathcal{R}^{(3)}$ denotes some remainder term. The strategy is now to approximate 
the continuous solutions $u$ and $p$ by FE solutions using a higher 
polynomial degree, e.g., quadratic instead of linear. We denote 
the corresponding solutions by $u_{2,h}$ and $p_{2,h}$.
The error estimator is then defined as 
\begin{align*}
    \eta_h&:= \frac{1}{2}\left[\spf{\partial_t u_{h}}{p_{2,h}-p_h}_Q +
    \DD{J}(u_{h})(p_{2,h}-p_h)\right] \\
    &+
    \frac{1}{2}\left[\DD{F}(u_h)(u_{2,h}-u_h) - 
    \spf{\partial_t p_h}{u_{2,h}-u_h}_Q +  \DD^2{J}(u_h)(u_{2,h}-u_h,p_h)\right] 
\end{align*}

In the same fashion, we can also set up the error estimator for the generalized gradient flow 
equation \eqref{eq:general abstract gradient flow}. In fact, 
the Lagrangian reads 
\begin{equation*}
    \mathcal{L}(u,w,p_u,p_w) := F(u,w) + \spf{\partial_t u + w}{p_u}_Q + 
    \spf{Aw}{p_w}_Q - \DD J(u)(p_w).
\end{equation*}
The optimality system is given in terms of the state and adjoint system. The state system 
is to find $(u,w) \in X_0 \times Z$ such that 
\begin{equation}\label{eq:abstract generalized VarForm of state system dwr method}
    \spf{\partial_t u}{\tq}_Q + \spf{w}{\tq}_{L^2(0,T;H)} = 0,\quad 
    \spf{Aw}{v}_Q - \DD{J}(u)(v) = 0
\end{equation}
holds for all $(\tq,v)\in Y \times Z$. The adjoint system is to find $(p_u,p_w) \in X_T \times Z$
such that 
\begin{align}\label{eq:abstract generalized VarForm of adjoint system dwr method}
\begin{aligned}
    -\spf{\partial_t p_u}{\tq}_Q - \DD^2 J(u)(\tq,p_w) =& -\DD_u F(u,w)(\tq),\\ 
    \spf{p_u}{v}_{L^2(0,T;H)} + \spf{A^*p_w}{v}_Q =& -\DD_w F(u,w)(v),
\end{aligned}
\end{align}
is satisfied for all $(\tq,v) \in Y \times Z$.
The discrete Galerkin variational formulation of 
\eqref{eq:abstract generalized VarForm of state system dwr method} is to find $(u_h,w_h) \in X_{0,h} \times Z_h$
such that 
\begin{equation}\label{eq:discrete abstract generalized VarForm of state system dwr method}
    \spf{\partial_t u_h}{\tq_h}_Q + \spf{w_h}{\tq_h}_{L^2(0,T;H)} = 0,\quad 
    \spf{Aw_h}{v_h}_Q - \DD{J}(u_h)(v_h) = 0
\end{equation} 
holds for all $(\tq_h,v_h)\in Y_h \times Z_h$. Moreover, the Galerkin variational formulation 
of \eqref{eq:abstract generalized VarForm of adjoint system dwr method} reads to find 
$(p_{u,h},p_{w,h}) \in X_{T,h}\times Z_h$ such that 
\begin{equation}\label{eq:discrete abstract generalized VarForm of adjoint system dwr method}
    \begin{split}
        -\spf{\partial_t p_{u,h}}{\tq_h}_Q - \DD^2 J(u_h)(\tq_h,p_{w,h}) &= -\DD_u F(u_h, w_h)(\tq_h),\\ 
        \spf{p_{u,h}}{v_h}_{L^2(0,T;H)} + \spf{A^*p_{w,h}}{v_h}_Q &= -\DD_w F(u_h, w_h)(v_h),
    \end{split}
\end{equation}
is satisfied for all $(\tq_h,v_h) \in Y_h \times Z_h$.
The error allows for the representation, cf. \cite{BeckerRannacher:2001} 
\begin{align*}
    F&(u,w)- F(u_h,w_h) =\\
    &
    \frac{1}{2}\Big[\spf{\partial_t u_h + w_h}{p_{u} - p_{u,h}}_Q +\spf{Aw_h}{p_w - p_{w,h}}_Q   - \DD{J}(u_h)(p_w- p_{w,h})\Big] \\
    &+\frac{1}{2}\Big[  - \spf{\partial_t p_{u,h}}{u-u_h}
    - \DD^2 J(u_h)(u-u_h,p_{w,h}) + \DD_u{F}(u_h, w_h)(u - u_h)\Big]\\
    &  + \frac{1}{2} \left[ \spf{p_{u,h}}{w -w_h}_Q + \spf{A^*p_{w,h}}{w-w_h}_Q +  \DD_w{F}(u_h, w_h)(w - w_h)  \right]
    + \mathcal{R}^{(3)}.
\end{align*}
Replacing the continuous solutions $(u,w)$ and $(p_u,p_w)$ by FE solutions
$(u_{2,h},w_{2,h})$ for the state and  $(p_{u2,h},p_{w2,h})$ for the adjoint using
basis functions with higher polynomial degree gives the error estimator
\begin{align*}
    \eta_h&:= \frac{1}{2}\left[\spf{\partial_t u_{h} + w_{h}}{p_{u2,h} - p_{u,h}}_Q 
    + \spf{Aw_{h}}{p_{w2,h} - p_{w,h}}_Q -\DD{J}(u_{h})(p_{w2,h}- p_{w,h})  \right]\\
    &+ \frac{1}{2}\left[  - \spf{\partial_t p_{u,h}}{u_{2,h}-u_h}_Q - \DD^2{J}(u_{h})(u_{2,h} - u_h,p_{w,h}) + \DD_u{F}(u_{h}, w_h)(u_{2,h} - u_h) \right]\\
    &+\frac{1}{2}\left[ 
    \spf{p_{u,h}}{w_{2,h} - w_h}_Q + \spf{A^*p_{w,h}}{w_{2,h}-w_h}_Q + \DD_w{F}(u_{h}, w_h)(w_{2,h} - w_h) \right].
\end{align*}
\subsection{DWR method for the model problem}
    We revisit our model problem \eqref{eq:model problem}. Now, we want to incorporate
    adaptivity based on the DWR method in the solution process.
    For illustration, we choose to adapt the mesh in such a way that we obtain a better 
    approximation of the quantity 
    \begin{equation}\label{eq:cali J1 for simple example}
        F(u) = \int_Q fu\,\dd{x}\dd{t}.
    \end{equation}
    Note that $F$ is given in terms of the first part of $J$. The 
    second part in $J$ is for regularization purposes and ensures the boundedness and 
    well-posedness of $u$.
    The optimization problem to determine the error estimator reads 
    \begin{equation*}
        F(u)\to \min!\quad \text{s.t. } b(u,v) = -\spf{f}{v}_{L^2(Q)},~ u(\cdot,0)=u_0,
    \end{equation*}
    with the bilinear form $b$ defined in \eqref{eq:VarForm p=2 for simple example}.
    This gives the state and adjoint system, which is to find 
    $(\tilde{u},p) \in X_0 \times X_T$ such that 
    \begin{equation}\label{eq:optimality system of dwr method for simple example}
        b(\tilde{u} + \tilde{u}_0,\tq) = -\spf{f}{\tq}_{L^2(Q)}, \quad b_T(p,v) = -\DD F(u)(v)  = -\spf{f}{v}_{L^2(Q)}
    \end{equation} 
    holds for all $(\tq,v)\in Y\times Y$, where $u = \tilde{u} + \tilde{u}_0$
    and the bilinear form $b_T:X_T \times Y \to \R$ is defined 
    as 
    \begin{equation*}
        b_T(p,v) = -\spf{\partial_t p}{v}_Q + \alpha \spf{p}{v}_{L^2(Q)}.
    \end{equation*}
    The discretization of \eqref{eq:optimality system of dwr method for simple example}
    gives $(\tilde{u}_h, p_h) \in X_{0,h}\times X_{T,h}$, which solve 
    \begin{equation}\label{eq:discrete optimality system of dwr method for simple example}
        b(\tilde{u}_h + \tilde{u}_{0,h},z_h) = -\spf{f}{z_h}_{L^2(Q)}, \quad b_T(p_h,v_h)
        = -\spf{f}{v_h}_{L^2(Q)},
    \end{equation}
    for all $(z_h, v_h)\in Y_h \times Y_h$. Defining $u_h = \tilde{u}_h + \tilde{u}_{0,h}$, the solutions of \eqref{eq:optimality system of dwr method for simple example},
    \eqref{eq:discrete optimality system of dwr method for simple example} define the not computable (continuous) error estimator 
    \begin{align*}
        \eta = \frac{1}{2}\left[b(u_h,p-p_h) + \spf{f}{p-p_h}_{L^2(Q)}\right]
        + \frac{1}{2}\left[\spf{f}{u-u_h}_{L^2(Q)} + b_T(p_h,u-u_h)\right].
    \end{align*}
    For the implementation we replace $u,p$ with FE solutions $u_{2,h}, p_{2,h}$, which 
    are computed with piecewise quadratic and continuous basis functions. This gives the 
    computable goal oriented error estimator
    \begin{equation}\label{eq:error estimator for simple example gf}
        \begin{split}
        \eta_h =& \frac{1}{2}\left[b(u_{h},p_{2,h}-p_h) + \spf{f}{p_{2,h}-p_h}_{L^2(Q)}\right]\\
        &+ \frac{1}{2}\left[\spf{f}{u_{2,h}-u_h} + b_T(p_h,u_{2,h}-u_h)_{L^2(Q)}\right].
        \end{split} 
    \end{equation}
    In the numerical example we use \eqref{eq:error estimator for simple example gf}
    to drive an adaptive refinement scheme for \eqref{eq:VarForm p=2 for simple example}. 
    \subsubsection{Numerical example}
\begin{figure}
        \centering
        \begin{minipage}[b]{0.31\textwidth}
            \centering
            \includegraphics[trim = 350 120 350 150px,clip, width=\textwidth]{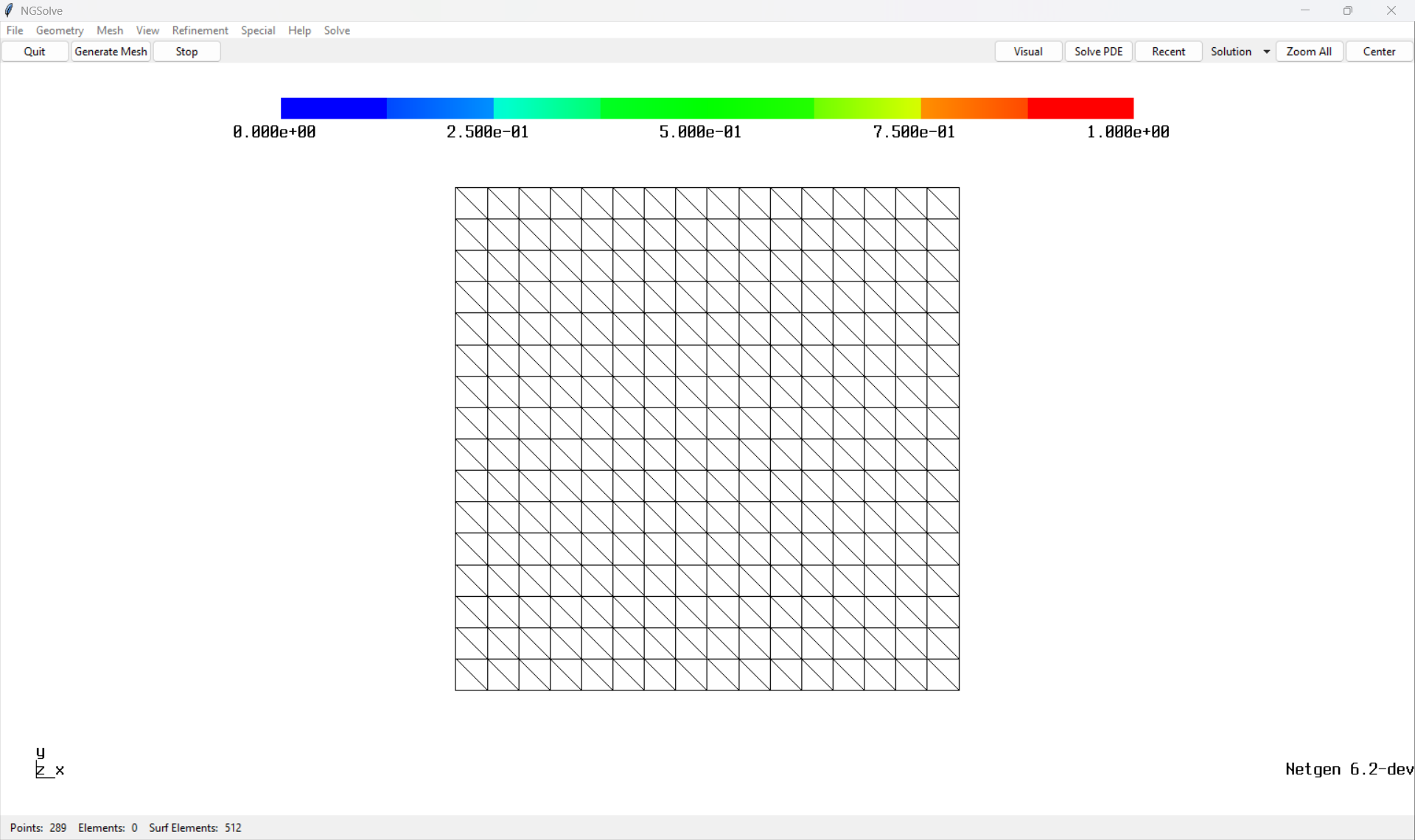}
        \end{minipage}
        \hfill
        \begin{minipage}[b]{0.31\textwidth}
            \centering
            \includegraphics[trim = 350 120 350 150px,clip,width=\textwidth]{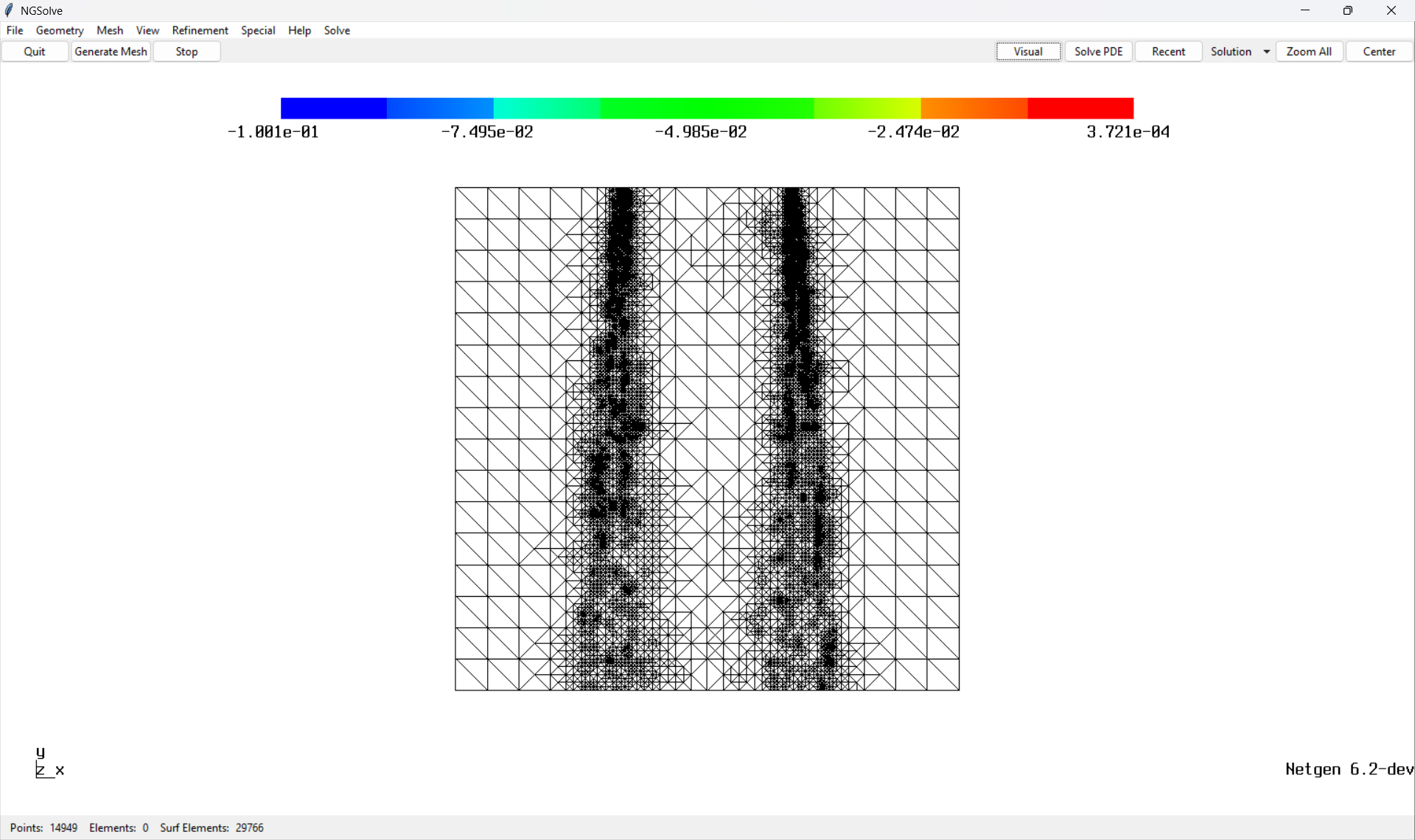}
        \end{minipage}
        \hfill
        \begin{minipage}[b]{0.31\textwidth}
            \centering
            \includegraphics[trim = 350 120 350 150px,clip,width=\textwidth]{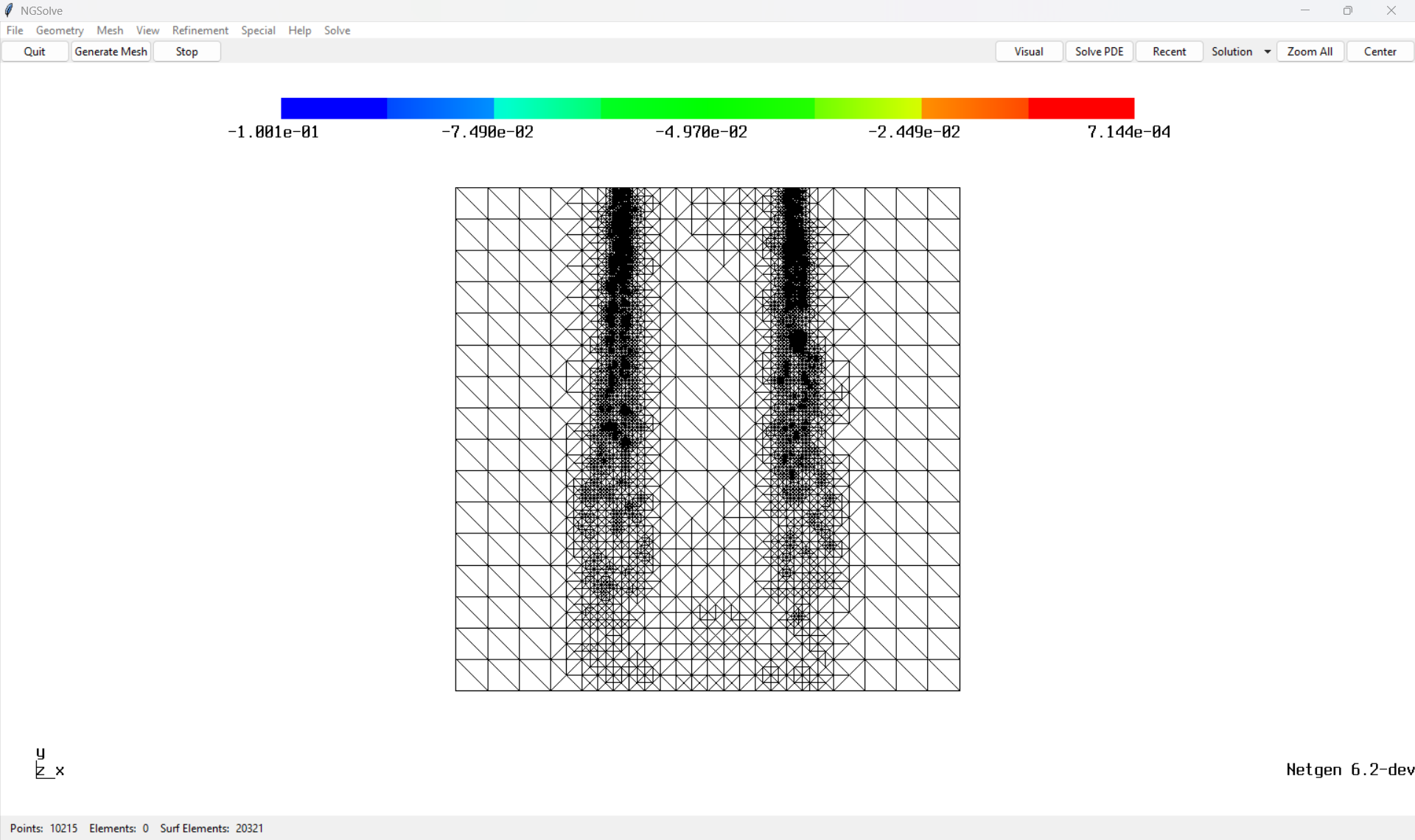}
        \end{minipage}
        \caption{Obtained adaptively refined meshes.
        Left: Uniform starting mesh with $16\times 16$ elements.
        Center: Adaptive mesh on $L=11$ with $14949$ dofs in case of \eqref{eq:cali J1 for simple example}. 
        Right: Adaptive mesh on $L=11$ with $10215$ dofs in case of \eqref{eq:cali J2 for simple example}.}
        \label{abb:adaptive refined meshes for simple example}
    \end{figure}

\begin{figure}
        \centering 
        \includegraphics[width = 0.8\textwidth]{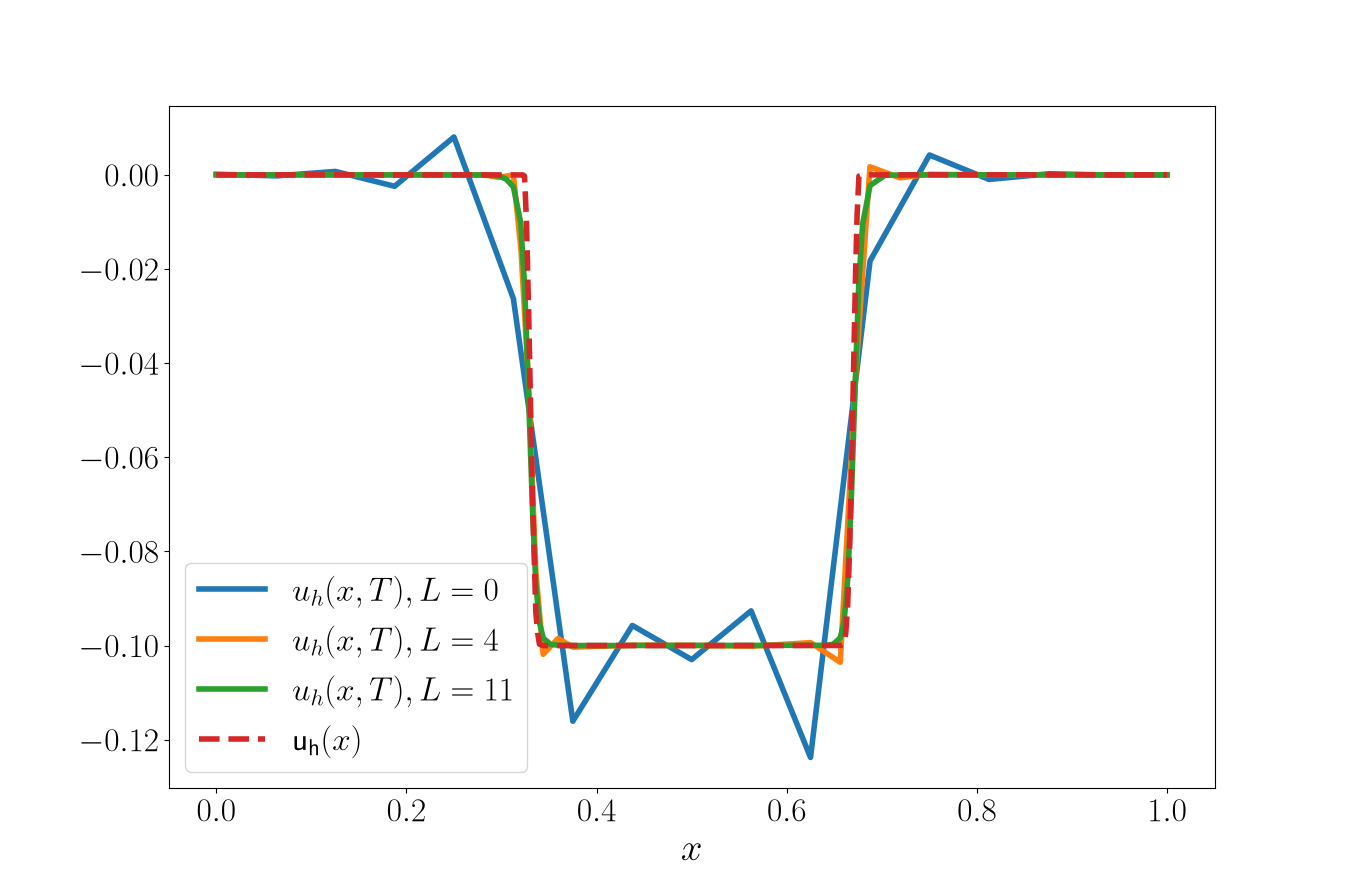}
        \caption{Numerical solutions $u_h(x,T)$ computed via 
        \eqref{eq:discrete optimality system of dwr method for simple example} on different refinement levels.}
        \label{abb:Adaptive uhatT for simple example with cali1}
    \end{figure}

\begin{figure}
        \centering
        \begin{minipage}[b]{0.48\textwidth}
            \centering
             \includegraphics[trim = 300 120 300 80px,clip, width=0.85\textwidth]{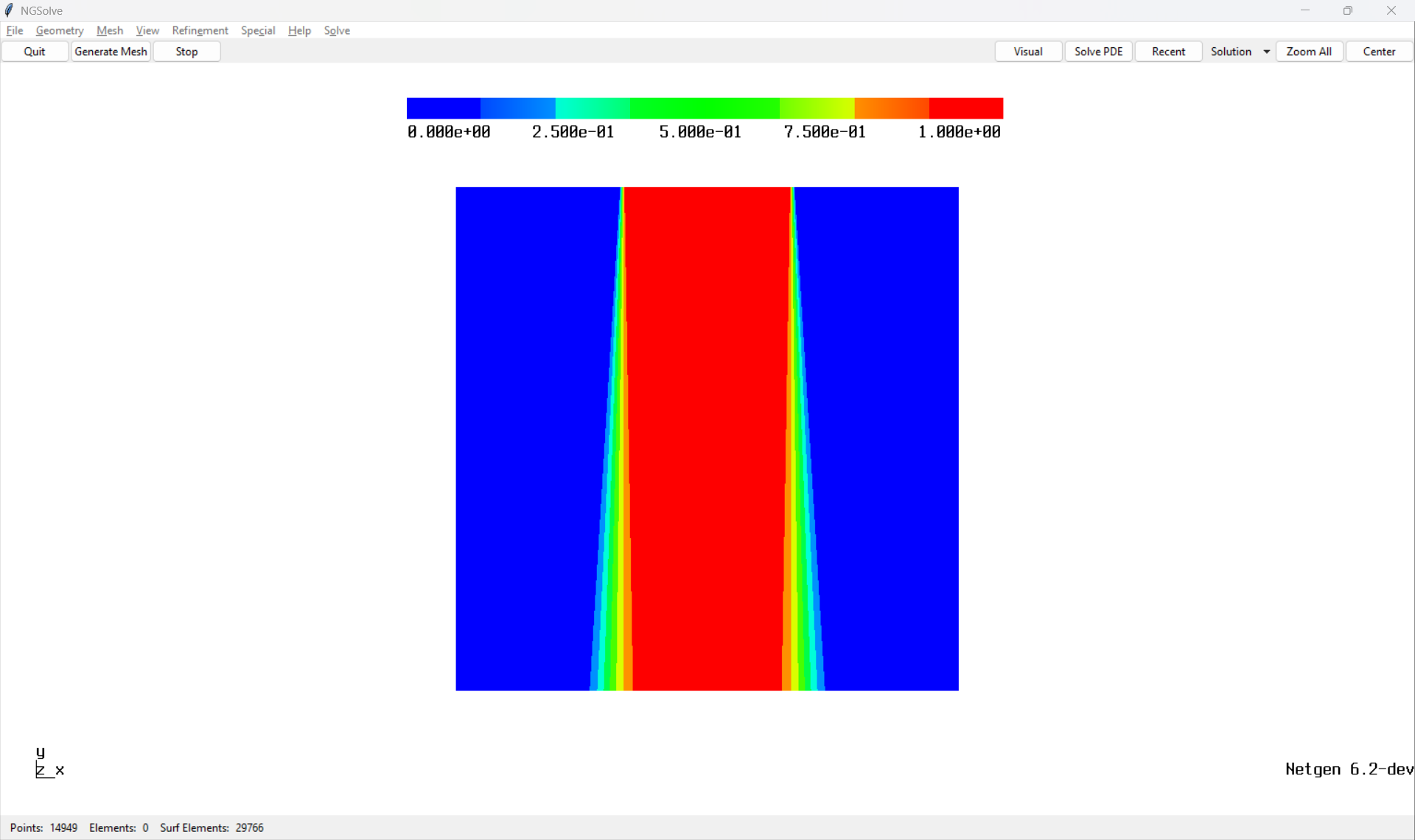}
        \end{minipage}
        \hfill
        \begin{minipage}[b]{0.48\textwidth}
            \centering
            \includegraphics[trim = 300 120 300 80px,clip,width=0.85\textwidth]{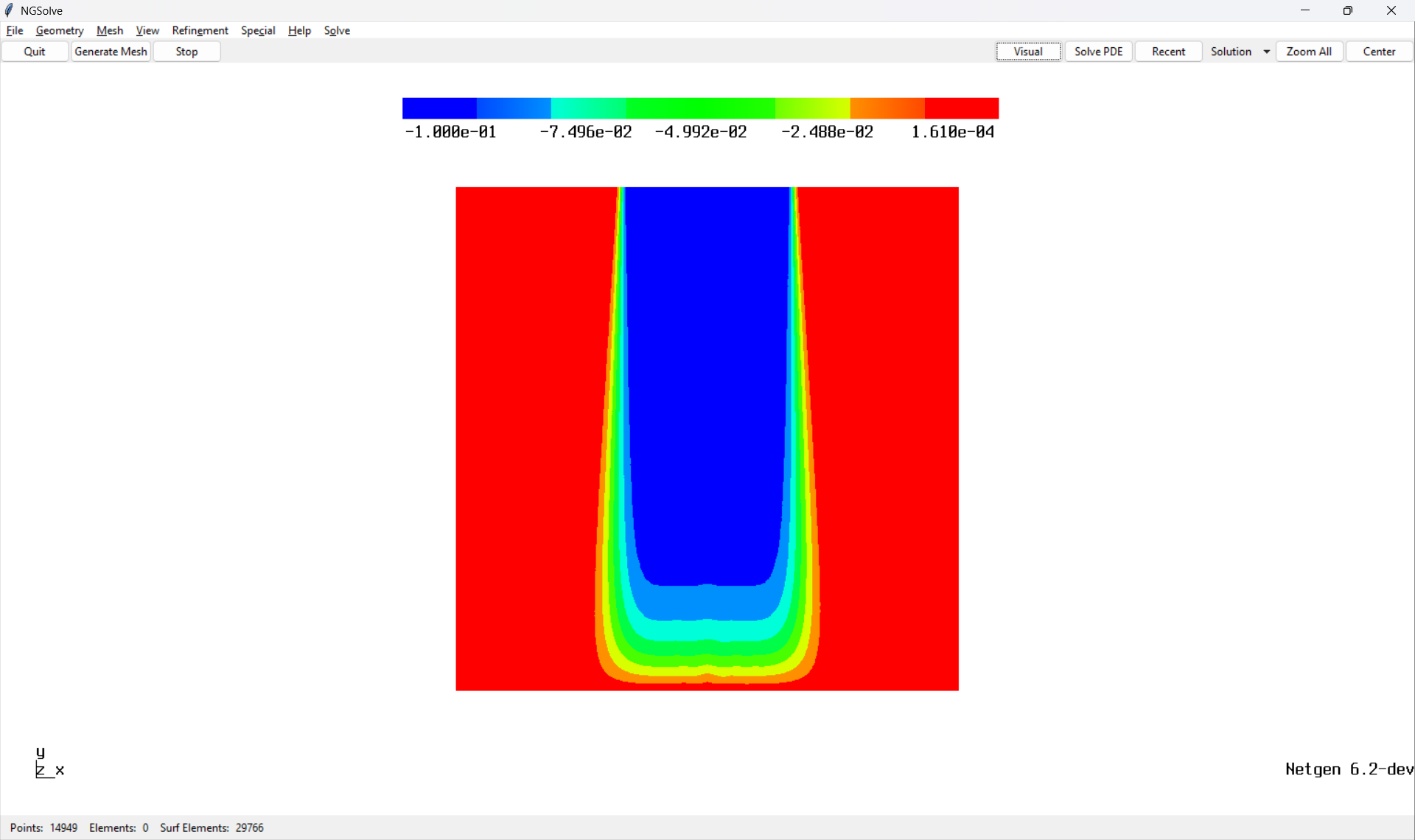}
        \end{minipage}
        \caption{Plot of the function $f$ given in \eqref{eq:space-time function f for adaptivity} and $u_h$ 
        computed from \eqref{eq:discrete optimality system of dwr method for simple example} on $L=11$.}
        \label{abb:plot of uh and f on adaptive refined meshes for simple example}
    \end{figure}

    In our numerical experiment, we consider $\Omega = (0,1)$ and the smooth function 
    $\mathsf{f}:\Omega \to \R$ \cite{JohnKnobloch:2023,KoetheSteinbach:2026} 
    \begin{equation}\label{eq:spatial function f for adaptivity}
        \mathsf{f}(x) = 
        \begin{cases}
            1 - \frac{1}{4}\left( 1 - \cos\left(\frac{1/3 + \xi  -x }{2 \xi}
            \pi \right)\right)^2
            & \text{for }x \in \left[\frac{1}{3} - \xi, \frac{1}{3} + \xi \right], \\
            1 & \text{for }x \in \left(\frac{1}{3} + \xi, \frac{2}{3} - \xi
            \right), \\
            1 - \frac{1}{4}\left( 1 - \cos\left(\frac{x-2/3 + \xi }{2 \xi}
            \pi \right)\right)^2 
            & \text{for }x \in \left[\frac{2}{3} - \xi , \frac{2}{3} + \xi\right], \\
            0 & \text{else}.
        \end{cases}
    \end{equation}
    for $\xi = 10^{-2}$ defining the transition width. The solution of the stationary problem $\DD\mathsf{J}(\mathsf{u}) = 0$ is given by the solution 
    \eqref{eq:VarForm of DJ(u)=0 stationary}, i.e., $\mathsf{u} = -\frac{\mathsf{f}}{\alpha}$.
    In the spirit of parameter continuation which is often employed in order to gradually increase the difficulty of optimization problems, we choose $f(x,t)$ with less steep gradients in the beginning of the optimization, thus reducing the risk of oscillatory behavior. 
    We choose
    \begin{equation}\label{eq:space-time function f for adaptivity}
        f(x,t) = 
        \begin{cases}
            1 - \frac{1}{4}\left( 1 - \cos\left(\frac{1/3 + \xi(t)  -x }{2 \xi(t)}
            \pi \right)\right)^2
            & \text{for }x \in \left[\frac{1}{3} - \xi(t), \frac{1}{3} + \xi(t) \right], \\
            1 & \text{for }x \in \left(\frac{1}{3} + \xi(t), \frac{2}{3} - \xi(t)
            \right), \\
            1 - \frac{1}{4}\left( 1 - \cos\left(\frac{x-2/3 + \xi(t) }{2 \xi(t)}
            \pi \right)\right)^2 
            & \text{for }x \in \left[\frac{2}{3} - \xi(t) , \frac{2}{3} + \xi(t)\right], \\
            0 & \text{else},
        \end{cases}
    \end{equation}
    where $\xi(t) = t/T\cdot10^{-2} + (T-t)/T\cdot 10^{-1}$ and $T=1$.
    We solve \eqref{eq:discrete optimality system of dwr method for simple example} with piecewise 
    linear finite elements and zero initial conditions in an adaptive refinement loop. As a marking strategy, we use 
    the D\"orfler criterion \cite{Doerfler:1996} with parameter $\theta = 0.8$. 
    The marked elements are then refined using the newest vertex bisection. In order to focus the refinement more towards $t=T$, we also consider the functional 
    \begin{equation}\label{eq:cali J2 for simple example}
        F(u) = \int_Q t^3fu \, \dd{x} \dd{t}
    \end{equation}
    and modify the right hand side of the adjoint problem 
    in \eqref{eq:discrete optimality system of dwr method for simple example} and the 
    error estimator $\eta_h$ given in \eqref{eq:error estimator for simple example gf} 
    accordingly. The results are given in
    Fig. \ref{abb:adaptive refined meshes for simple example} and Fig. \ref{abb:Adaptive uhatT for simple example with cali1}.
    In Fig. \ref{abb:adaptive refined meshes for simple example}, the obtained adaptive meshes are depicted. We see that the estimator works well 
    and refines especially in the transition intervals of the function $f$. As expected the 
    refinement is more concentrated towards the final time horizon $T$ when using the goal functional
    \eqref{eq:cali J2 for simple example}. In Fig. \ref{abb:Adaptive uhatT for simple example with cali1}
    we provide a comparison of the numerical solution $u_h$ at the final horizon $T=1$ on different 
    refinement levels together with the solution $\mathsf{u_h}$ of the stationary problem. The solution 
    $\mathsf{u_h} \in S_h^1(0,1)$ solves the variational problem 
    \begin{equation*}
        \alpha \spf{\mathsf{u_h}}{\mathsf{v_h}}_{L^2(0,1)} = -\spf{\mathsf{f}}{\mathsf{v_h}}_{L^2(0,1)}
    \end{equation*} 
    for all $\mathsf{v_h}\in S_h^1(0,1)$ with the piecewise linear and globally continuous finite element space $S_h^1(0,1)$ defined on a very fine uniform grid . For the visualization, we chose the same grid points for the interval $(0,1)$ as 
    obtained from the adaptive refinement process at $T=1$. While on $L=0$, $L=4$ the solutions $u_h$ at $T$
    possess some over- and undershoots due to the coarse resolution we get a very good approximation at 
    $L=11$ which is in good accordance with the solution of the stationary problem. Finally, 
    in Fig. \ref{abb:plot of uh and f on adaptive refined meshes for simple example}
    we provide a plot of the numerical solution $u_h$ and $f$.


\section{Bilevel variable-metric optimization} \label{sec_opti_descent}

A new challenge that arises when considering gradient flows by means of space-time finite element methods is the choice of the final time horizon $\overline T$, which, in contrast to time-stepping methods, has to be fixed a priori. A straightforward approach to deal with this would be the time-slab stepping method introduced in Section \ref{sec_num_strategies}, i.e., to choose a moderately large value $T$ and iteratively compute the solution on the space-time slab of size $T$ with the previous terminal state used as initial condition. If the chosen stationarity condition is satisfied after $n$ iterations, this strategy yields the solution of the gradient flow equation on a space-pseudotime cylinder of size $\overline T = n T$. 

In this section, we propose an alternative iterative method to deal with this issue. We begin by noting that the gradient flow equation \eqref{eq:VarForm abstract gradient flow} with unknown time horizon $T$ can be transformed to a fixed time interval $(0, T)$ via the transformation $\varphi(t) = b \, t$ with $b=\overline T/T >1$ as
\begin{align}  \label{eq_grad_flow_scaled}
    \int_0^{\overline T} \int_\Omega \partial_t \overline u \, \overline z \; \mbox dx \mbox dt + \DD J(\overline u)(\overline z) 
    =\int_0^{T} \int_\Omega  \partial_t u  z \; \mbox dx \mbox dt + b \DD J(u)(z)
\end{align}
where $ u(x,t) := \overline u(x, \varphi(t))$, $ z(x,t) := \overline z(x, \varphi(t))$, thus resulting in a scaling of the sensitivity. We further note that this is equivalent to 
\begin{align}
    \int_0^{T} \int_\Omega  \partial_t u z + w z \; \mbox dx \mbox dt, \qquad \int_0^T \int_\Omega \frac{1}{b}   w  v \; \mbox dx \mbox dt  = \DD J(u)(v),
\end{align}
which is an instance of \eqref{eq:VarForm of general abstract gradient flow}. Thus, the choice of the ideal time horizon $\overline T$ where the solution becomes stationary can be translated to the optimal choice of the parameter $b>0$. Therefore, one could run an outer optimization loop in order to determine $b>0$ such that a chosen stationarity condition at $t=T$ is met as well as possible.

The idea of this section goes one step further, by replacing the constant $1/b$ with a spatially and temporally varying field $B(x,t)$ and optimizing for that. In order to ensure positivity of $B$, we parametrize it in terms of $B(x,t) = \mathrm{exp}\,a(x,t)$ and optimize for $a$.

\subsection{Abstract general framework}
We fix a final time horizon $T$ and compute a solution to the 
optimization problem 
\begin{subequations}\label{eq:abstract model problem for optimizing the descent direction}
   \begin{equation} \label{eq_defG}
    \min_{a\in \mathcal{Z}} G(u) := \|\DD J(u) (T)\|_{U^*}^2 = 
    \spf{R_U^{-1}\DD{\mathsf{J}}(u(T))}{\DD{\mathsf{J}}(u(T))}_{\Omega} %{A(a,T)^{-1}}^2
\end{equation}
subject to 
\begin{alignat}{2}
    \partial_t u + w &= 0 & \quad &\text{in } L^2(0,T;U^*),\\
    A(a)w - \DD{J}(u) &= 0 & \quad &\text{in } L^2(0,T;W^*),\\
    u(\cdot,0) &= u_0 &\quad &\text{in }H, 
\end{alignat} 
\end{subequations}
where $R_U:U \to U^*$ denotes the Riesz operator.
Roughly speaking we want to determine a descent direction in such way such that a minimum is reached at $t=T$.
\begin{remark}
    If $U = H = L^2(\Omega)$, we have that $R_U = \mathrm{id}$ is the identity mapping and 
    the derivative $DJ(u) \in L^2(0,T;U^*)$ admits a representation 
    as an $L^2$ function, i.e., one may write 
    \begin{equation*}
        \DD{J}(u)(q) = \spf{\nabla J(u)}{q}_{L^2(Q)}.
    \end{equation*}
    In this case the optimization problem boils down to 
    \begin{subequations}
        \begin{equation}
            \min_{a \in \mathcal{Z}} \spf{\nabla \mathsf{J}(u(T))}{\nabla \mathsf{J}(u(T))}_{L^2(\Omega)}
        \end{equation}
        subject to 
        \begin{alignat}{2}
            \partial_t u + w &= 0 & \quad &\text{in } L^2(Q),\\
            A(a)w - \DD{J}(u) &= 0 & \quad &\text{in } L^2(0,T;W^*),\\
            u(\cdot,0) &= u_0 &\quad &\text{in }L^2(\Omega).
        \end{alignat}
    \end{subequations}    
\end{remark}

Setting up the Lagrangian for \eqref{eq:abstract model problem for optimizing the descent direction}
gives 
\begin{align*}
    \mathcal{L}(a,u,w,q_u,q_w)&:= 
    \spf{R_U^{-1}\DD{\mathsf{J}}(u(T))}{\DD{\mathsf{J}}(u(T))}_{\Omega} 
    + \spf{\partial_t u + w}{q_u}_Q \\
    &+ 
    \spf{A(a)w}{q_w}_Q - \DD{J}(u)(q_w).
\end{align*}
The optimality system is obtained by differentiating with respect to 
each variable and is given in terms of the state system, the adjoint system and 
the sensitivity regarding the optimization parameter $a$. In more detail
the state system is to find 
$(u,w) \in X \times Z$ with $u(\cdot,0) = u_0$ such that 
\begin{equation}
    \spf{\partial_t u}{\tq}_Q + \spf{w}{\tq}_{L^2(0,T;H)} = 0, \quad \spf{A(a)w}{v}_Q - \DD{J}(u)(v) = 0,
\end{equation}
holds for all $(\tq,v) \in Y \times Z$.
The adjoint system for given $(u,w) \in X \times Z$ is to find $(q_u,q_w) \in X \times Z$ with terminal condition given by
$\langle q_u(T), \cdot \rangle_\Omega = -2 \DD^2{\mathsf{J}}(u(T))(\cdot,R_U^{-1}\DD{\mathsf{J}}(u(T)))$ such that 
\begin{equation}\label{eq_adjoint_opti_a}
    \begin{split}
        -\spf{\partial_t q_u}{\tq}_Q - \DD^2{J}(u)(\tq,q_w) = 0,\quad
        \quad \spf{q_u}{v}_{L^2(0,T;H)} + \spf{A(a)v}{q_w}_Q = 0,
    \end{split}
\end{equation}
holds for all $(\tq,v) \in Y \times Z$.
The sensitivity information regarding the optimization parameter 
is given as 
\begin{equation} \label{eq_sens_Da}
    \DD_a\mathcal{L}(a,u,w,q_u,q_w)(\hat{a}) = \spf{A^\prime(a)(\hat{a})w}{q_w}_Q
\end{equation}
and a descent direction for the optimization parameter $a:Q\to \R$ can be obtained via an auxiliary boundary 
value problem, e.g., find $w_a \in \mathcal{Z}$ such that 
\begin{equation} \label{eq_descent_dir_wa}
    d(w_a,\hat{a}) = -\DD_a\mathcal{L}(a,u,w,q_u,q_w)(\hat{a}) = - \spf{A^\prime(a)(\hat{a})w}{q_w}_Q
\end{equation}
holds for all $\hat{a} \in \mathcal{Z}$, where $d:\mathcal{Z}\times \mathcal{Z}\to \R$
is a positive definite
bilinear form. Given the descent direction $w_a$, we suggest to use a simple gradient descent method, $a_{k+1} = a_k + \tau_k w_{a,k}$ where $\tau_k$ is determined by a line search in order to reduce $G$.

Note the differences between the adjoint problems \eqref{eq:abstract generalized VarForm of adjoint system dwr method} and \eqref{eq_adjoint_opti_a} corresponding to cost functions $F$ and $G$, respectively. In particular, if the same criterion is chosen for adaptive mesh refinement and optimization of descent direction, i.e., if $F = G$, then the adjoint states $(p_u,p_w)$ and $(q_u, q_w)$ coincide.

\subsection{Framework in case of the model problem}
    Once more we consider model problem \eqref{eq:model problem}. Since 
    $U = H = L^2(\Omega)$ we choose $R_U = \mathrm{id}$. The state system 
    is then to find $(u,w) \in X \times Z$ with $u(\cdot,0) = u_0$ in $L^2(\Omega)$
    such that 
    \begin{equation}\label{eq:state system simple example opt descent direction}
        \spf{\partial_t u}{\tq}_{L^2(Q)} + \spf{w}{\tq}_{L^2(Q)} = 0,\quad 
        \spf{A(a)w}{v}_Q - \alpha \spf{u}{v}_{L^2(Q)} = \spf{f}{v}_{L^2(Q)}
    \end{equation}
    holds for all $(\tq,v)\in Y \times Z$. The adjoint system for given 
    $(u,w) \in X \times Z$ is to find $(q_u,q_w)\in X \times Z$ with 
    $q_u(T) = -2\alpha(f(T) +\alpha u(T))$ such that 
    \begin{equation}\label{eq:adjoint system simple example opt descent direction}
        -\spf{\partial_t q_u}{\tq}_{L^2(Q)} - \alpha \spf{q_w}{\tq}_{L^2(Q)} = 0,\quad 
        \spf{q_u}{v}_{L^2(Q)} + \spf{A(a)v}{q_w}_Q = 0
    \end{equation}
    is satisfied for all $(\tq,v)\in Y \times Z$.
    \subsubsection{Numerical example}
\begin{figure}
        \centering
        \begin{minipage}[b]{0.32\textwidth}
            \centering
            \includegraphics[trim = 400 150 400 100px,clip, width=\textwidth]{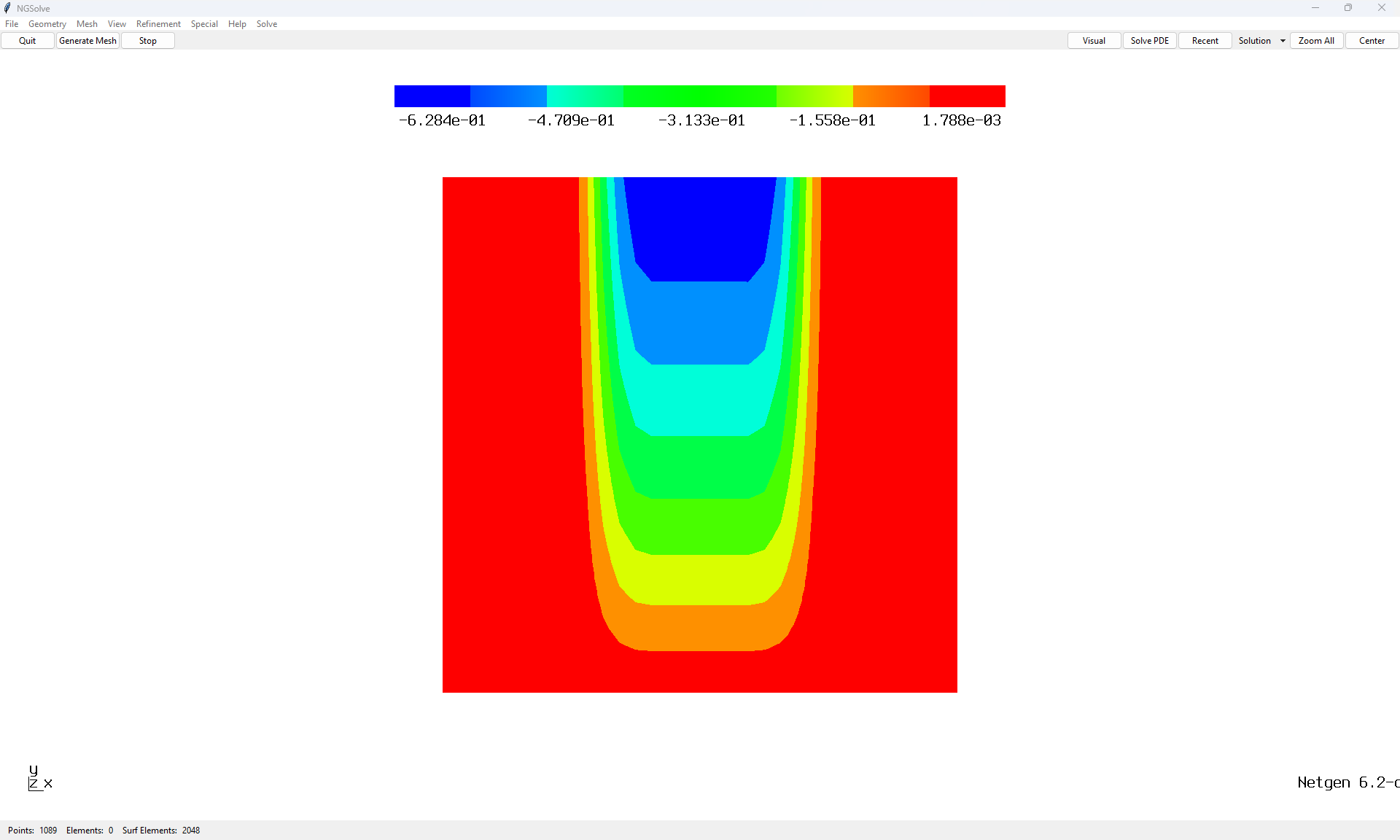}
        \end{minipage}
        \hfill
        \begin{minipage}[b]{0.32\textwidth}
            \centering
            \includegraphics[trim = 400 150 400 100px,clip,width=\textwidth]{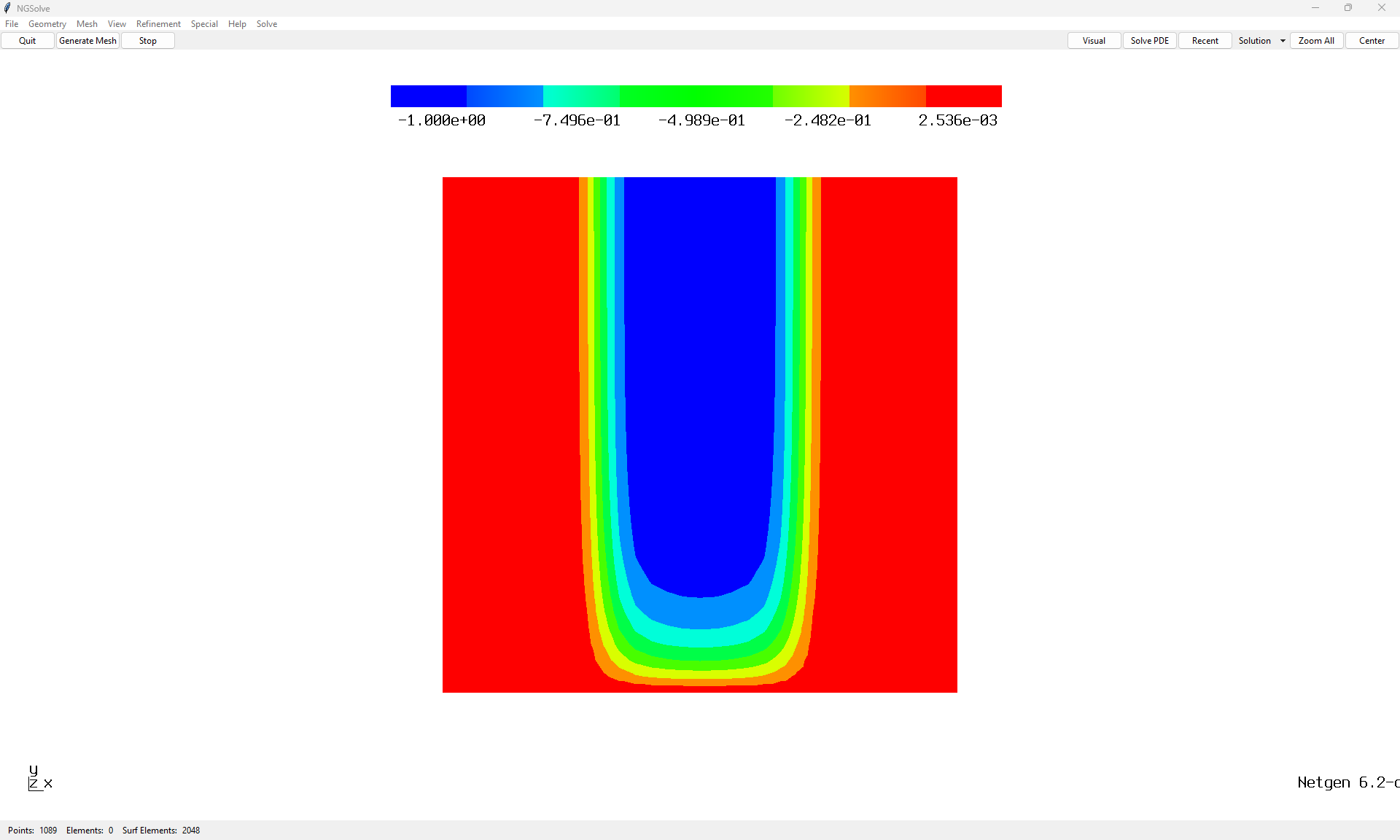}
        \end{minipage}
        \hfill 
        \begin{minipage}[b]{0.32\textwidth}
            \centering 
            \includegraphics[trim = 400 150 400 100px,clip,width=\textwidth]{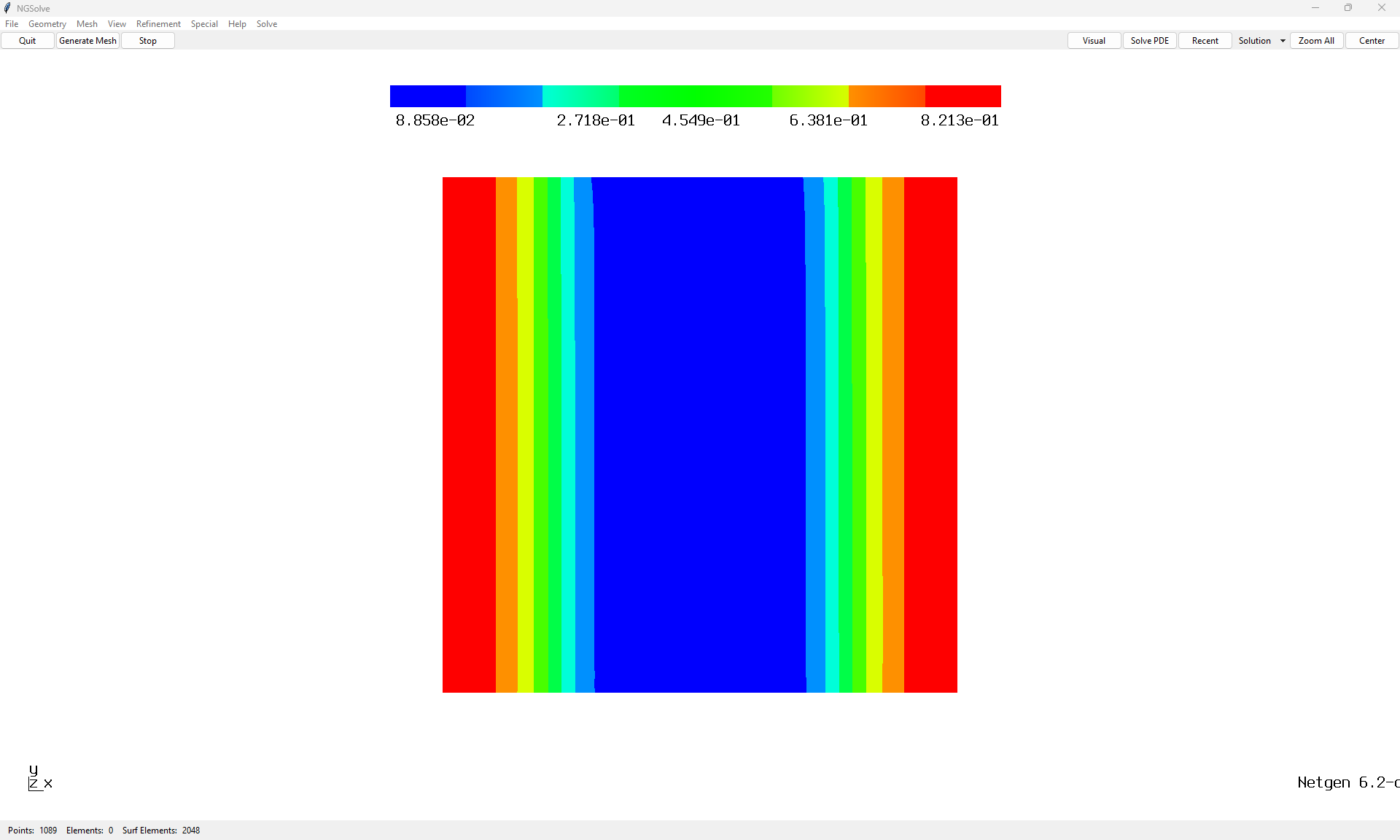}
        \end{minipage}
        \caption{Comparison of the numerical solution obtained via the solution of the gradient flow equation
        \eqref{eq:reduced discrete VarForm p=2 simple example} and 
        the proposed minimization problem \eqref{eq:abstract model problem for optimizing the descent direction}.
        Left: $u_h$ computed from the gradient flow equation. Middle: $u_h$ computed via the minimization problem.
        Right: Optimized coefficient $\exp(a_h)$.}
        \label{abb:uh_gf vs uh optdescent}
    \end{figure}

\begin{figure}
        \centering 
        \includegraphics[width = 0.8\textwidth]{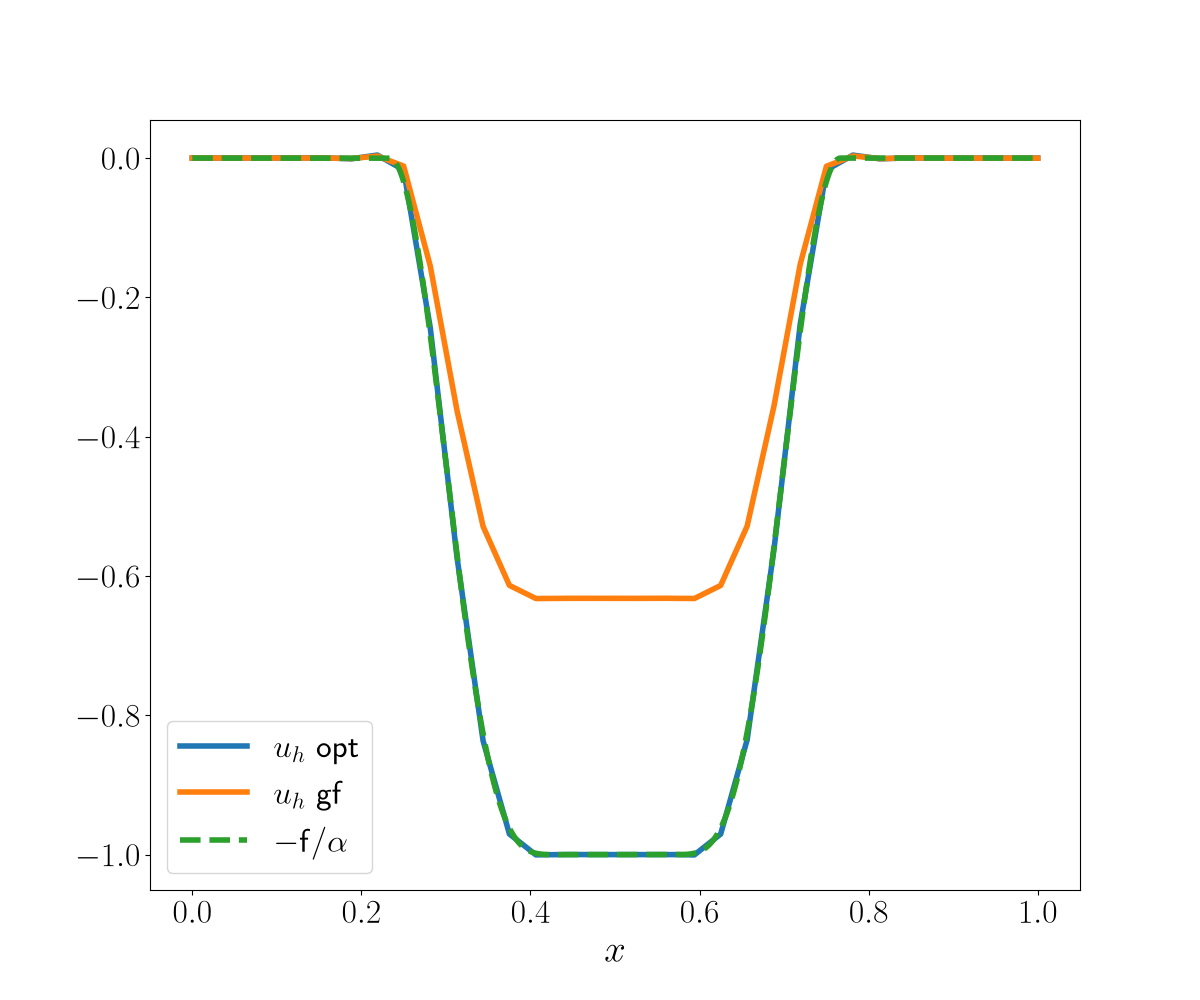}
        \caption{$u_h(x,T)$ computed via gradient flow equation \eqref{eq:reduced discrete VarForm p=2 simple example} on $(0,T)$ and via optimization problem \eqref{eq:abstract model problem for optimizing the descent direction}.}
        \label{abb:uh_gf vs uh optdescent at T}
    \end{figure}

\begin{figure}
    \centering
	\begin{minipage}[b]{0.45\textwidth}
        \centering
		\begin{tikzpicture}[scale = 0.7]
			\begin{axis}[
				ymode = log,
				xlabel= $k$,
				ylabel= {error},
				legend style={font=\small}, legend pos = north east]
				\addplot[mark = square*,blue] table [col sep=&, y=abs_J-Jref, x=iter]
                {tables/SimData_ex_simple_1d1d_optdescent_32x32_stopping1e-05_norm_DJatT_L2.dat};
				\addlegendentry{$|\mathsf{J}(u_h^k(T)) - \mathsf{J}(-\mathsf{f}/\alpha)|$}

			\end{axis}
		\end{tikzpicture}
	\end{minipage}
    \hfill
    \begin{minipage}[b]{0.45\textwidth}
        \centering
		\begin{tikzpicture}[scale = 0.7]
			\begin{axis}[
				ymode = log,
				xlabel= $k$,
				ylabel= {norms},
				legend style={font=\small}, legend pos = north east]
				\addplot[mark = square*,blue] table [col sep=&, y=norm_DJatT_L2, x=iter]
                {tables/SimData_ex_simple_1d1d_optdescent_32x32_stopping1e-05_norm_DJatT_L2.dat};
				\addlegendentry{$\|\DD{J}(u_h^k)(T)\|_{L^2(0,1)}$}
			
				\addplot[mark = square*,red] table [col sep=&, y=norm_Da, x=iter]
                {tables/SimData_ex_simple_1d1d_optdescent_32x32_stopping1e-05_norm_DJatT_L2.dat};
				\addlegendentry{$\|w_a\|_d$}
			\end{axis}
		\end{tikzpicture}
	\end{minipage}
    \caption{Convergence behaviour of the cost as well its derivative in optimization problem \eqref{eq:abstract model problem for optimizing the descent direction}.}
	\label{abb:simple_ex_optdescent_error}
    \end{figure}
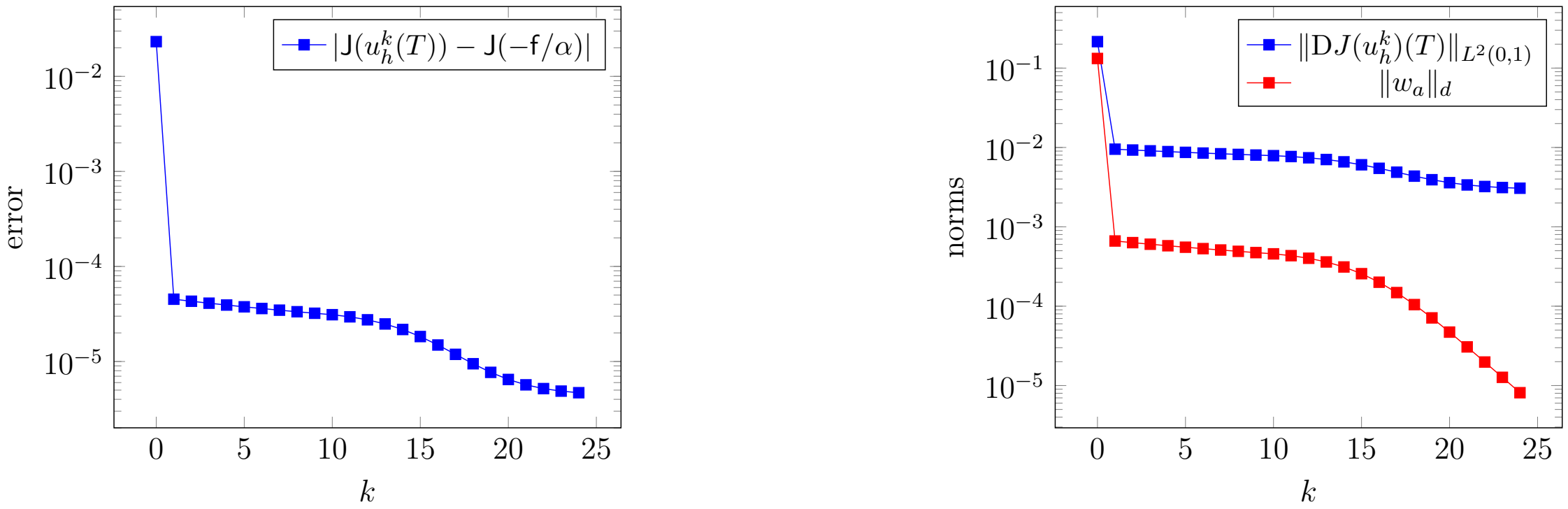

    In our numerical example we choose $\Omega = (0,1)$, the final time horizon $T=1$, 
    $\alpha = 1$ and $f(x,t) = \mathsf{f}(x)$,
    where $\mathsf{f}(x)$ is given as in
    \eqref{eq:spatial function f for adaptivity} with $\xi = 10^{-1}$.
    The exact solution of the gradient flow equation 
    \eqref{eq:VarForm p=2 for simple example} is given in 
    \eqref{eq:exact solution simple gradient flow for f=f(x)}. From 
    \eqref{eq:exact solution simple gradient flow for f=f(x)} it is obvious 
    that solving the gradient flow equation until $T=1$ will not give 
    a good approximation of the steady state solution. Hence, we apply the proposed 
    minimization approach. We use a gradient descent algorithm with 
    an Armijo backtracking line search to solve 
    \eqref{eq:abstract model problem for optimizing the descent direction}, 
    where we choose $\mathcal{Z} = H^1(Q)$ and start 
    with $a_0 = 0$. Further we choose $W = L^2(\Omega)$ and 
    the operator $A(a):L^2(Q) \to L^2(Q)^*$ as 
    \begin{equation*}
        \spf{A(a)w}{v}_Q = \int_0^T\int_{\Omega} e^{a(x,t)}w(x,t)v(x,t)\,\dd{x}\dd{t}.
    \end{equation*}
    The state and adjoint systems are given as in
    \eqref{eq:state system simple example opt descent direction}, 
    \eqref{eq:adjoint system simple example opt descent direction},
    resepectively, where we set $u_0 = 0$.
    We compute a descent direction $w_a \in H^1(Q)$ by solving 
    \begin{equation}\label{eq:descent direction simple example}
        d(w_a,\hat{a}):= \spf{w_a}{\hat{a}}_{L^2(Q)} + 
        \delta_d \spf{\nabla w_a}{\nabla \hat{a}}_{L^2(Q)} = -\spf{e^a w q_w}{\hat{a}}_{L^2(Q)}
    \end{equation}
    for all $\hat{a} \in H^1(Q)$ with the parameter $\varepsilon_d = 10^{-2}$.
    The discretization of \eqref{eq:state system simple example opt descent direction},
    \eqref{eq:adjoint system simple example opt descent direction} and 
    \eqref{eq:descent direction simple example} is done uisng 
    finite elements with piecewise linear and globally continuous basis 
    functions. In our numerical experiment we terminate the gradient descent 
    algorithm if the conditon 
    \begin{equation} \label{eq_wa_dnorm}
        \|w_a\|_d:= \sqrt{d(w_a,w_a)} < \varepsilon_\text{tol},
    \end{equation}
    for the choice $\varepsilon_{tol} =  10^{-5}$ is reached. In Fig. \ref{abb:uh_gf vs uh optdescent}
    we present a comparison of the numerical solutions obtained via 
    the gradient flow and the proposed minimization approach. Moreover, in 
    Fig. \ref{abb:uh_gf vs uh optdescent at T} we plot the numerical solutions at the final time horizon. 
    While the solution of the gradient flow equation has not 
    reached the steady state, the solution of the proposed minimization 
    approach is in good agreement with the steady state solution.
    Finally, in Fig. \ref{abb:simple_ex_optdescent_error} 
    the convergence of the cost to the reference value 
    is depicted. We see that the stopping criterion is fulfilled at iteration $k=24$.

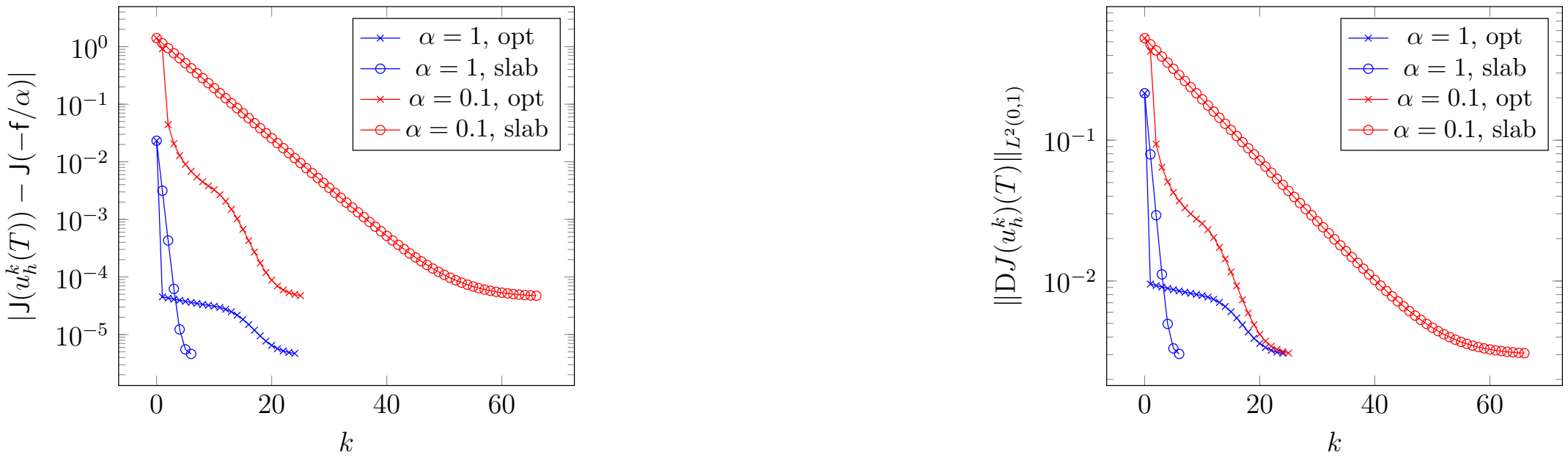
\begin{figure}
    \centering
	\begin{minipage}[b]{0.45\textwidth}
        \centering
		\begin{tikzpicture}[scale = 0.6]
			\begin{axis}[
				%xmode = log,
				ymode = log,
				xlabel= $k$,
				ylabel= $|\mathsf{J}(u_h^k(T)) - \mathsf{J}(-\mathsf{f}/\alpha)|$,
				legend style={font=\small}, legend pos = north east]
				\addplot[mark = x,blue] table [col sep=&, y=abs_J-Jref, x=iter]
                {tables/SimData_ex_simple_1d1d_optdescent_32x32_stopping1e-05_norm_DJatT_L2.dat};
				\addlegendentry{$\alpha = 1$, opt}
                
                \addplot[mark = o,blue] table [col sep=&, y=abs_J-Jref, x=iter]
                {tables/SimData_ex_simple_1d1d_spacetimeslab_32x32_norm_DJatT_L2_kleinergleich_norm_DJatT_L2optdescent_alpha1.dat};
				\addlegendentry{$\alpha = 1$, slab}

                \addplot[mark = x,red] table [col sep=&, y=abs_J-Jref, x=iter]
                {tables/SimData_ex_simple_1d1d_optdescent_32x32_stopping1e-05_norm_DJatT_L2_alpha1e-01.dat};
				\addlegendentry{$\alpha = 0.1$, opt}

                \addplot[mark = o,red] table [col sep=&, y=abs_J-Jref, x=iter]
                {tables/SimData_ex_simple_1d1d_spacetimeslab_32x32_norm_DJatT_L2_kleinergleich_norm_DJatT_L2optdescent_alpha1e-01.dat};
				\addlegendentry{$\alpha = 0.1$, slab}

			\end{axis}
		\end{tikzpicture}
	\end{minipage}
    \hfill
    \begin{minipage}[b]{0.45\textwidth}
        \centering
		\begin{tikzpicture}[scale = 0.6]
			\begin{axis}[
				%xmode = log,
				ymode = log,
				xlabel= $k$,
				ylabel= $\|\DD{J}(u_h^k)(T)\|_{L^2(0,1)}$,
				legend style={font=\small}, legend pos = north east]
				\addplot[mark = x,blue] table [col sep=&, y=norm_DJatT_L2, x=iter]
                {tables/SimData_ex_simple_1d1d_optdescent_32x32_stopping1e-05_norm_DJatT_L2.dat};
				\addlegendentry{$\alpha = 1$, opt}
			
				\addplot[mark = o,blue] table [col sep=&, y=norm_DJatT_L2, x=iter]
                {tables/SimData_ex_simple_1d1d_spacetimeslab_32x32_norm_DJatT_L2_kleinergleich_norm_DJatT_L2optdescent_alpha1.dat};
				\addlegendentry{$\alpha = 1$, slab}

                \addplot[mark = x,red] table [col sep=&, y=norm_DJatT_L2, x=iter]
                {tables/SimData_ex_simple_1d1d_optdescent_32x32_stopping1e-05_norm_DJatT_L2_alpha1e-01.dat};
				\addlegendentry{$\alpha = 0.1$, opt}
			
				\addplot[mark = o,red] table [col sep=&, y=norm_DJatT_L2, x=iter]
                {tables/SimData_ex_simple_1d1d_spacetimeslab_32x32_norm_DJatT_L2_kleinergleich_norm_DJatT_L2optdescent_alpha1e-01.dat};
				\addlegendentry{$\alpha = 0.1$, slab}

			\end{axis}
		\end{tikzpicture}
	\end{minipage}
    \caption{Convergence behaviour of the cost as well its derivative for the parameters $\alpha = 0.1$ and $\alpha= 1$ in case of the proposed minimization approach and the time-slab stepping method.}
	\label{abb:simple example optdescent vs space-time slab}
    \end{figure}

    In a second numerical experiment we compare the proposed approach with the 
    time-slab stepping method mentioned at the beginning of the section and also in Sec. \ref{sec_num_strategies}. In order to make 
    a fair comparison, in the time-slab stepping approach we solve 
    until $\|\DD{J}(u_h^k)(T)\|_{L^2(0,1)}$ is less or equal the vaule 
    that we obtained in the final iteration of our proposed method. In view of this choice
    we 
    can compare the number of iterations for the same level of accuracy. The numerical results are depicted 
    in Fig. \ref{abb:simple example optdescent vs space-time slab} 
    for two different choices of the regularization parameter $\alpha$.
    For $\alpha = 1$ we see that the time-slab stepping method performs better and terminates 
    after 7 iterations, while our proposed method needs 25 iterations. However,
    the situation changes when considering $\alpha = 0.1$. In this case 
    our proposed method needs only 26 iterations while the time-slab stepping method 
    needs 67 iterations. 
    
    We see that, in general it is not clear whether the proposed optimization approach outperforms the more straightforward time-slab stepping method for a given problem. We mention that making an objective comparison between the two methods is difficult since both can be tuned with respect to some parameters: For the optimization approach, the choice of the initial field $a_{0,h}$ and the chosen line search parameters play a role; in the time-slab stepping one could accelerate the evolution by using a scaling parameter $b>1$ in \eqref{eq_grad_flow_scaled} provided that the mesh is fine enough to resolve the accelerated evolution. A major benefit of the proposed optimization approach, however, is that it can be combined with adaptive mesh refinement as will be illustrated in the next section.

\section{Application to topology optimization} \label{sec_topo}
Finally we illustrate the application of the proposed ideas to topology optimization problems where one is interested in (almost) binary designs.
We consider a generic design optimization problem 
\begin{align} \label{eq_abstract_topo}
    \underset{\rho}{\mbox{inf }} & \tilde{ \mathsf{J}}_1(\rho) 
    \quad \mbox{ s.t. } \; \rho(x) \in \{0,1\} \mbox{ a.e. in }  \Omega
\end{align}
with a given cost function $\tilde{\mathsf{J}}_1$, which may depend on the design variable $\rho$ via the solution to a PDE. In order to allow for derivative-based optimization methods, the binary control variable is typically relaxed to a density variable that also allows for intermediate values, $0 \leq \rho(x) \leq 1$; these values, however, are penalized in order to recover an approximate black-and-white design. In this work, we consider a variant of the phase-field method for topology optimization \cite{BourdinChambolle2003} which consists in considering $\rho \in H^1(\Omega)$ and adding a weight times the Ginzburg-Landau energy term
\begin{align}
    \tilde{\mathsf{P}}_\epsilon(\rho) := \frac{\epsilon}{2} \int_\Omega |\nabla \rho|^2 \; \mbox dx  + \frac{1}{\epsilon} \int_\Omega \tilde{\omega}(\rho) \; \mbox dx
\end{align}
to the cost function in \eqref{eq_abstract_topo}. Here, the potential $\tilde{\omega}(\rho)$ in the second term penalizes intermediate density values and can be chosen as the double-well potential $\tilde{\omega}(\rho)= \rho^2 (1-\rho)^2$ or as the double-obstacle potential $\tilde{\omega}(\rho)= \rho (1-\rho)$. The first term serves as a regularization. The parameter $\epsilon>0$ controls the thickness of the gray layer and is often used as a continuation variable. The problem to minimize $\tilde{\mathsf{J}}_1(\rho) + \beta \tilde{\mathsf{P}}_\epsilon(\rho)$ over $H^1(\Omega)$ with $\beta>0$ has a solution \cite{BourdinChambolle2003} and, for small $\epsilon>0$, can be seen as an approximation to \eqref{eq_abstract_topo} with a perimeter penalization \cite{BourdinChambolle2006}.

In order to deal with the box constraints $0 \leq \rho(x) \leq 1$, we follow the idea used, e.g., in \cite{BellNavasPortilloRomero2025, Bluhm2021, KimLazarovSurowiecKeith_SIAM_2025, KimLazarovSurowiecKeith_SAMO_2025} and introduce a reparametrization by a latent variable via a sigmoid function,
\begin{align*}
    \rho = \sigma (\mathsf{u}) = \frac{1}{1+e^{-\mathsf{u}}}
\end{align*}
with the properties that $\sigma(\mathsf{u})$ approaches $0$ or $1$ as $\mathsf{u}$ tends to $-\infty$ or $\infty$, respectively. While, theoretically, this parametrization does not allow for exact phases $\rho(x) \in \{0,1\}$, latent variables in the order of $\pm 10$ typically give good enough approximations \cite{KimLazarovSurowiecKeith_SAMO_2025}. Summarizing, we consider the problem
\begin{align} \label{eq_abstract_topo_phasefield}
    \underset{\mathsf{u} \in H^1(\Omega)}{\mbox{min }} & \mathsf{J}(\mathsf{u}) := \mathsf{J}_1(\mathsf{u}) + \beta \mathsf{P}_\epsilon(\mathsf{u})
\end{align}
with $\mathsf{J}_1(\mathsf{u}):=\tilde{\mathsf{J}}_1(\sigma(\mathsf{u}))$ where we introduced a modified Ginzburg-Landau energy
\begin{align*}
     \mathsf{P}_\epsilon(\mathsf{u}) := \left( \frac{\epsilon}{2} \int_\Omega |\nabla \mathsf{u}|^2 \; \mbox dx  + \frac{1}{\epsilon} \int_\Omega \omega(\mathsf{u}) \; \mbox dx \right),
\end{align*}
i.e., we replaced $|\nabla \sigma(\mathsf{u})|^2$ by $|\nabla \mathsf{u}|^2$ and defined $\omega(\mathsf{u}):= \tilde \omega(\sigma(\mathsf{u}))$. We introduce the related space-time cost function $J: L^2(0,T; H^1(\Omega)) \rightarrow \mathbb R$,
\begin{align}
    J(u) := \int_0^T \mathsf{J}(u(t)) \; \mbox dt.
\end{align}

\subsection{An academic topology optimization problem} \label{sec_topo_aca}
As a first step towards the application of our space-time gradient flow framework to optimal design problems, we consider the cost function \eqref{eq_abstract_topo_phasefield} with 
\begin{align} \label{eq_abstract_topo_J1d}
    \tilde{\mathsf{J}}_1(\rho) = \int_\Omega \mathsf{f} \rho \; \mbox dx
\end{align}
for a given function $\mathsf{f} \in C(\Omega)$. Note that, when setting $\beta=0$ and allowing for discontinuous density fields, the optimal solution is the characteristic function of the set of points where $\mathsf{f}$ is negative, i.e., $\rho^* = \chi_{\{x:\mathsf{f}(x) < 0\} }$.

\subsubsection{A spatially one-dimensional example} \label{sec_spatially1d}
We present the combination of space-time gradient flow with adaptive mesh refinement and descent direction optimization as introduced in Sections \ref{sec_grad_flow_space_time}, \ref{sec_adaptivity} and \ref{sec_opti_descent}, respectively. Let $\Omega = (0,1)$ and 
\begin{align} \label{eq_abstract_topo_f1d}
    f(x,T) = \mathsf{f}(x) = \frac{1}{1+e^{-2k(x-0.25)}} - \frac{1}{1+e^{-2k(x-0.75)}} - 0.5
\end{align}
with steepness coefficient $k$ which we set to $k=5$ for the problem of interest. We choose $T=1$, $\beta = 10^{-4}$, $\epsilon=5\cdot 10^{-4}$, used the double-obstacle potential $\tilde \omega(\rho) = \rho(1-\rho)$ and start from the initial design given by $u_0(x) = 0$, corresponding to an initial density $\rho_0 = \sigma(u_0) = 0.5$.

Let $H= L^2(\Omega)$ and $U=W = H^1(\Omega)$ and recall that $Y=L^2(0,T; U)$, $X = \{u \in Y: \partial_t u \in Y^* \}$ and $Z=L^2(0,T; W)$.
The generalized gradient flow equation \eqref{eq:VarForm of general abstract gradient flow} reads: Find $(u, w) \in X \times Z$ with $u(\cdot, 0) = 0$ such that
\begin{align}\label{eq_grad_flow_topo_1d}
     \langle \partial_t u +  w, \tq \rangle_Q = 0, \qquad 
     \langle \mathrm{exp}(a) w, v\rangle_Q - \DD J(u)(v) = 0,
\end{align}
for all $(\tq,v)\in Y \times Z$ where
\begin{align*}
    \DD J(u)(\hat u) =& \int_Q \left[(f \sigma'(u) + \beta \frac{1}{\epsilon} \omega'(u))  \, \hat u + \beta \epsilon \nabla u \cdot \nabla \hat u \right]\; \mbox{d}x\mbox{d}t.
\end{align*}
In order to facilitate convergence, we perform a continuation $\epsilon = \epsilon(t) =(1-t) \cdot 1 + t \cdot 5\cdot 10^{-4} $ to gradually decrease the interface thickness.

\begin{remark}
    Continuation of parameters is also a well-established technique used in standard gradient descent or gradient flow methods in order to gradually increase the level of difficulty of optimization problems, often employed to avoid poor local minimizers \cite{BourdinChambolle2003}. In these approaches, however, the end time is unknown, thus making it harder to evolve these parameters uniformly over the optimization history. In our approach, a linear decay over the optimization time interval $(0,T)$ is easily enforced by linear interpolation. This can be seen as an additional feature of the gradient flow with descent direction optimization in combination with adaptive mesh refinement.
\end{remark}

We optimize with respect to the field $a$ to minimize $G(u) = \langle R_U^{-1} \DD\mathsf{J}(u(T)), \DD\mathsf{J}(u(T)) \rangle_\Omega$ where $u=u(a)$ depends on $a$ via \eqref{eq_grad_flow_topo_1d}. Here, $R_U = - \delta_R \Delta + \mathrm{id}$ with $\delta_R = 10^{-2}$. The resulting derivative with respect to the field $a$ is given by
\begin{align*}
    \frac{d}{da}G(u(a))(\hat a) = \partial_a \mathcal L(a, u, w, q_u, q_w)(\hat a) = \langle\mathrm{exp}(a) \hat a w, q_w \rangle_Q
\end{align*}
where $q_w$ is obtained via the adjoint problem to find $(q_u, q_w) \in X \times Z$ with terminal condition on $q_u$ defined by $\langle q_u(T), \cdot \rangle_\Omega = - 2 ( \DD^2 \mathsf{J}(u(T)) (\cdot, R_U^{-1} \DD\mathsf{J}(u(T))) )$ such that
\begin{align} \label{eq_adjoint_opti_topo1d}
    \langle -\partial_t q_u, \tq \rangle_Q - \DD^2 J(u)(\tq, q_w) = 0, \quad 
    \langle q_u, v \rangle_{Q} + \langle \mathrm{exp}(a) v, q_w \rangle_Q = 0
\end{align}
for all $(\tq, v) \in Y \times Z$ as in \eqref{eq_adjoint_opti_a}--\eqref{eq_sens_Da}. Here,
\begin{align*}
    \DD^2 J(u)(\tilde u, \hat u) =& \int_Q \left[(f  \sigma''(u) + \beta \frac{1}{\epsilon} \omega''(u)) \, \tilde u \, \hat u + \beta \epsilon \nabla \tilde u \cdot \nabla \hat u \right]\; \mbox{d}x\mbox{d}t.
\end{align*}
Given the derivative with respect to $a$, we compute a gradient via \eqref{eq_descent_dir_wa} by finding $w_a \in H^1(Q)$ such that
\begin{align} \label{eq_grada_topo1d}
    \int_Q \left(\delta_d \nabla w_a \cdot \nabla v + w_a v \right) \; \mbox d x \mbox dt = \int_Q \mathrm{exp}(a)w q_w \, v \;\mbox{d}x \mbox dt    
\end{align}
for all $v \in H^1(Q)$ with $\delta_d=10^{-1}$.

We apply adaptivity to the functional 
\begin{align*}
   F(u,w) = \int_Q t^7 \mathrm{exp}(a) w^2 \; \mbox dx \mbox dt
\end{align*}
with the aim of accurately approximating the optimization goal $G(u)$ towards the final time, noting that $w$ is a Riesz representative of $\DD J(u)$ with respect to the inner product $\langle \mathrm{exp}(a)\cdot, \cdot \rangle_Q$, see \eqref{eq_grad_flow_topo_1d}. Introducing the discretized optimization variable $a_h$, following the lines of Section \ref{sec_dwr_abstract}, this results in the error estimator
\begin{align} 
\label{eq_error_estimator_topo1d}
\begin{aligned}
    \eta_h:=& \frac{1}{2}\left[\spf{\partial_t u_{h} + w_{h}}{p_{u2,h} - p_{u,h}}_Q 
    + \spf{\mathrm{exp}(a_h) w_{h}}{p_{w2,h} - p_{w,h}}_Q-\DD{J}(u_{h})(p_{w2,h}- p_{w,h})  \right]\\
    &+ \frac{1}{2}\left[
      - \spf{\partial_t p_{u,h}}{u_{2,h}-u_h}_Q - \DD^2{J}(u_{h})(u_{2,h} - u_h,p_{w,h}) \right]\\
    &+\frac{1}{2}\left[
     \spf{p_{u,h} + \mathrm{exp}(a_h) p_{w,h}}{w_{2,h}-w_h}_Q+ \spf{2 t^7 \mathrm{exp}(a_h) w_h}{w_{2,h} - w_h}_Q\right]
\end{aligned}
\end{align}
where $(p_{u,h}, p_{w,h})$ and $(p_{u2,h}, p_{w2,h})$ are solutions to the discretized adjoint system \eqref{eq:discrete abstract generalized VarForm of adjoint system dwr method} using polynomial degrees $1$ and $2$, respectively, i.e., $(p_{u,h}, p_{w,h}) \in X_{T,h}\times Z_h$ solves
\begin{equation}\label{eq_adjoint_adap_topo1d}
    \begin{split}
        -\spf{\partial_t p_{u,h}}{\tq_h}_Q - \DD^2 J(u_h)(\tq_h,p_{w,h}) &=0,\\ 
        \spf{p_{u,h}}{v_h}_{L^2(0,T;H)} + \spf{\mathrm{exp}(a_h) p_{w,h}}{v_h}_Q &= -\int_Q 2 t^7 \mathrm{exp}(a_h)w_h v_h \, \mbox dx \mbox dt,
    \end{split}
\end{equation}
for all $(\tq_h,v_h) \in Y_h \times Z_h$ with piecewise linear and globally continuous finite element spaces $X_{T,h}, Y_h, Z_h$ as defined in Section \ref{sec_dwr_abstract}; moreover, $(p_{u2,h}, p_{w2,h})$ solves the same system with piecewise quadratic and globally continuous finite element spaces. In both cases, $a_h$ is represented by piecewise linear and continuous finite elements.

The overall numerical algorithm combining space-time finite elements for gradient flow to minimize a quantity $J(u)$ employing adaptive mesh refinement and descent direction optimization is summarized in Algorithm \ref{algo_all}. Here, when referring to equation numbers \eqref{eq_grad_flow_topo_1d}, \eqref{eq_adjoint_opti_topo1d},
\eqref{eq_grada_topo1d}, we mean the corresponding discrete Galerkin formulations with piecewise polynomial and continuous finite elements of polynomial degree $1$ unless stated differently. 
\begin{algorithm}
    \caption{Adaptive space-time gradient flow with descent direction optimization}\label{algo_all}
    \begin{algorithmic}
    \Require $a_{0,h}(x,t)$, $\beta>0$, $\epsilon>0$, $\varepsilon_{\text{tol}}>0$, $\varepsilon_{\text{ref}}>0$, $n_\text{dof}^\text{max} \in \mathbb N$, $\theta \in (0,1)$
    \Ensure $u_h(T)$
    \State $a_h \gets a_{0,h}$
    \State Compute $(u_h,w_h)$ from \eqref{eq_grad_flow_topo_1d} \Comment{Solve gradient flow equation}
    \While{not converged}
    \State Compute $(q_{u,h}, q_{w,h})$ from \eqref{eq_adjoint_opti_topo1d} \Comment{Solve adjoint system for optimization}
    \State Compute $w_{a,h}$ from \eqref{eq_grada_topo1d} \Comment{Compute descent direction w.r.t. $a$}
    \If{$\|w_{a,h}\|_d < \varepsilon_{\text{tol}}$}
        \State break
    % \ElsIf{$N$ is odd}
    \EndIf
    \State Perform line search to find $a_h^{\text{new}} = a_h - \tau w_{a,h}$ with $G(u_h(a_h^{\text{new}})) < G(u_h)$ where $(u_h(a_h^\text{new}),w_h(a_h^\text{new}))$ computed from \eqref{eq_grad_flow_topo_1d} with $a_h^{\text{new}}$
    \State $a_h \gets a_h^{\text{new}}$, $u_h \gets u_h(a_h^{\text{new}})$, $w_h \gets w_h(a_h^{\text{new}})$    
    \If{$\|w_{a,h}\|_d < \varepsilon_{\text{ref}}$ and $n_\text{dof}< n_\text{dof}^\text{max}$}     \Comment{Error estimation and adaptive refinement}
    \State Compute $(u_{2,h}, w_{2,h})$ from \eqref{eq_grad_flow_topo_1d} with polynomial degree $2$ 
    \State Compute $(p_{u,h}, p_{w,h})$ from \eqref{eq_adjoint_adap_topo1d} with polynomial degree $1$
    \State Compute $(p_{u2,h}, p_{w2,h})$ from \eqref{eq_adjoint_adap_topo1d} with polynomial degree $2$
    \State Evaluate and localize error estimator $\eta_h$ \eqref{eq_error_estimator_topo1d}
    \State Perform D\"orfler marking with threshold $\theta$ and refine
    \State Re-evaluate $(u_h,w_h)$ from \eqref{eq_grad_flow_topo_1d} 
    \EndIf
    \EndWhile
    \end{algorithmic}
\end{algorithm}
    
\begin{figure}
    \centering
    \begin{tabular}{cc}
        \begin{tikzpicture}
            \node[anchor=south west, inner sep=0] (base) at (0,0) {
            \includegraphics[width=0.48\linewidth, trim=300 0 290 0, clip]{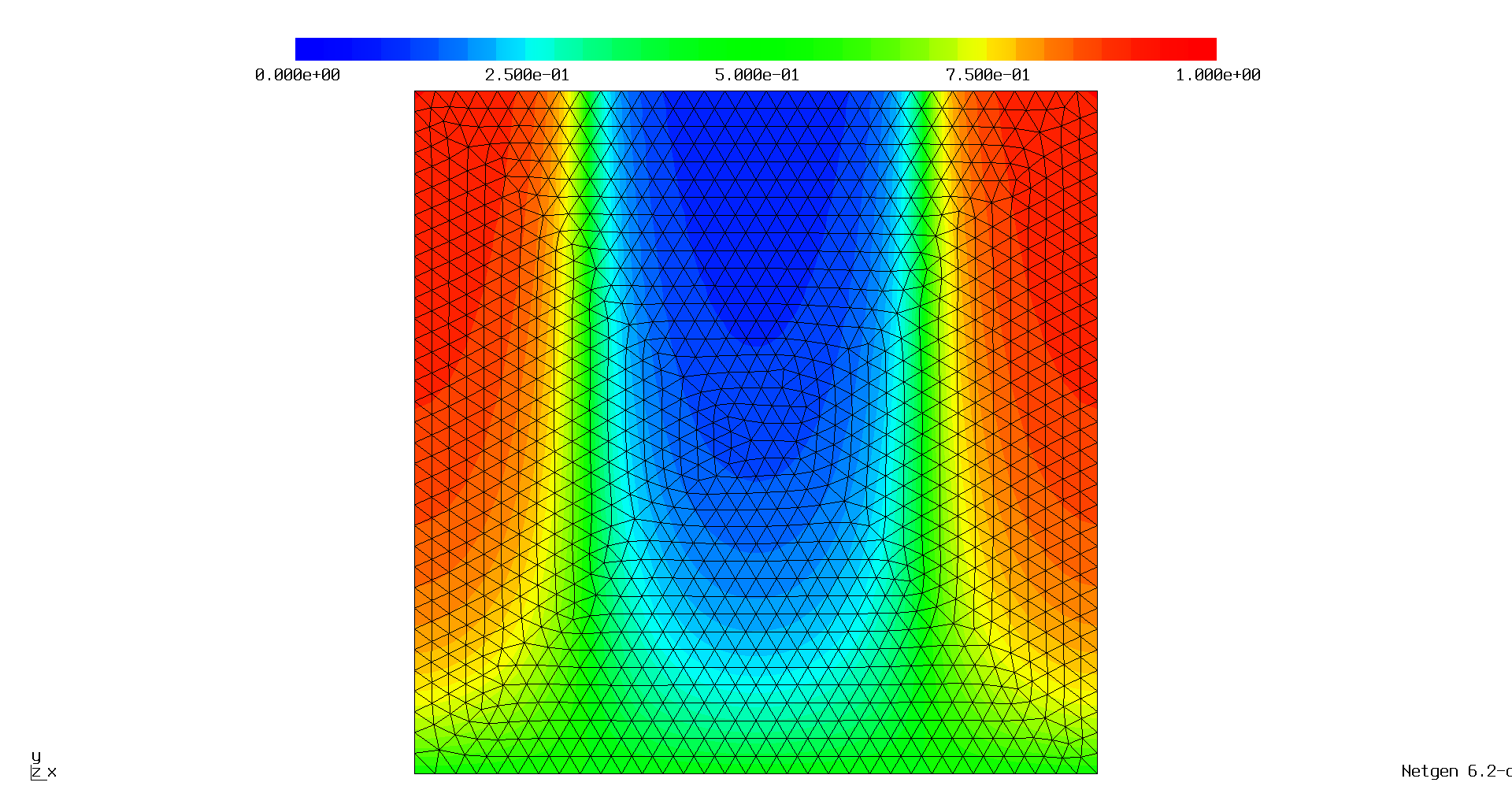}
            };
            \node[anchor=south west, inner sep=0] at (-0.4, 0) {
                \includegraphics[width=0.1\linewidth]{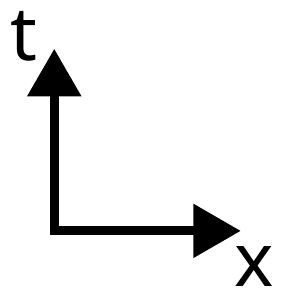}
            };
        \end{tikzpicture}
        &
        \includegraphics[width=0.48\linewidth, trim=300 0 290 0, clip]{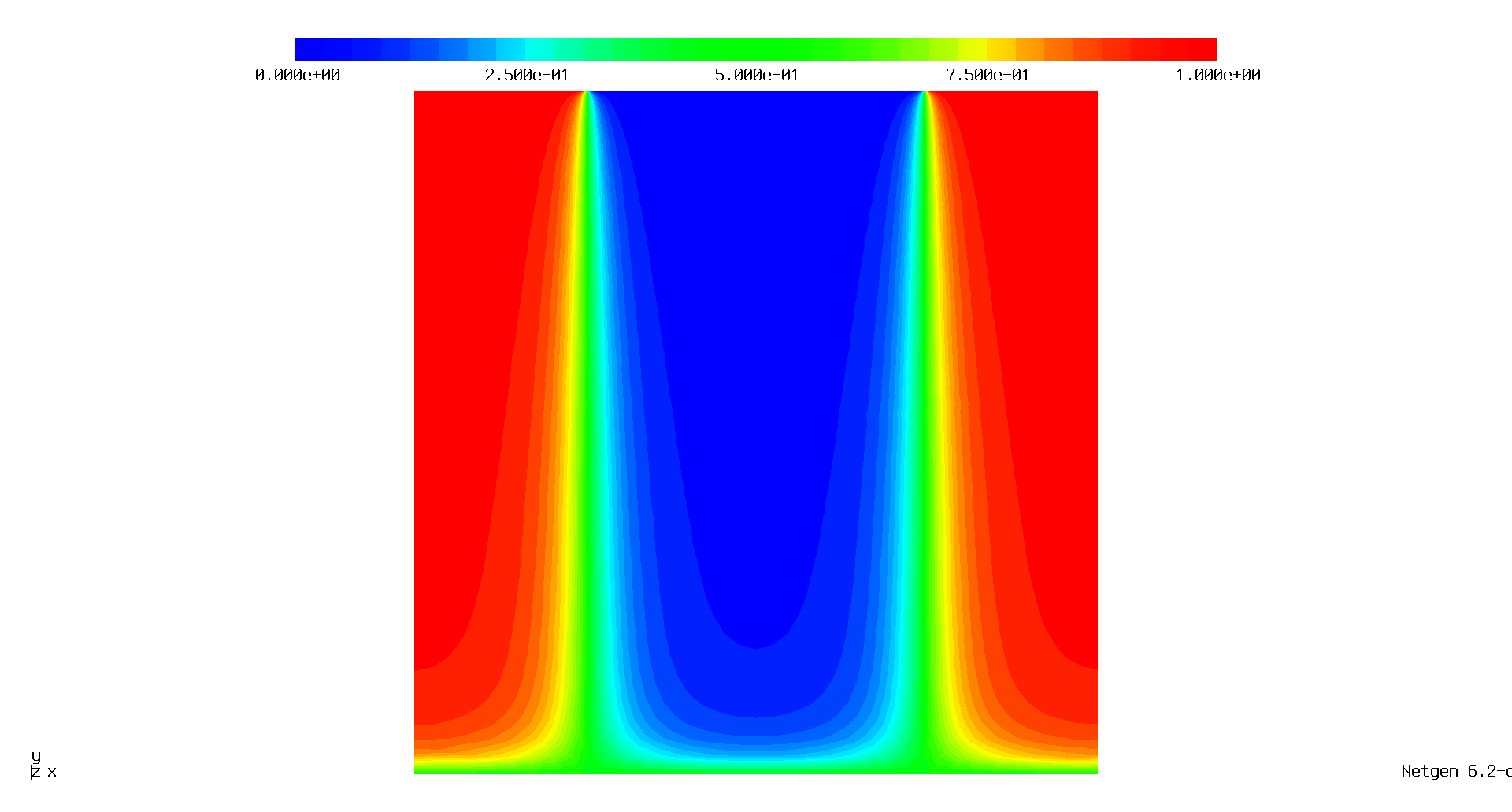}
        \\
        \includegraphics[width=0.48\linewidth]{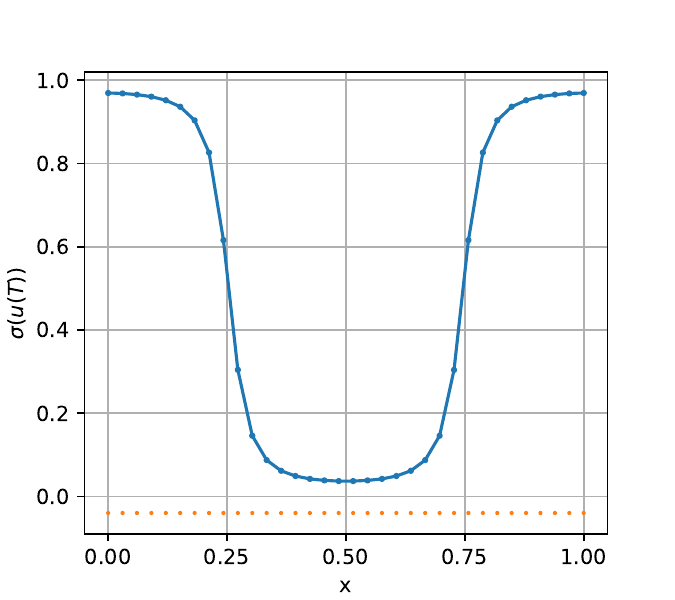}
        &
        \includegraphics[width=0.48\linewidth]{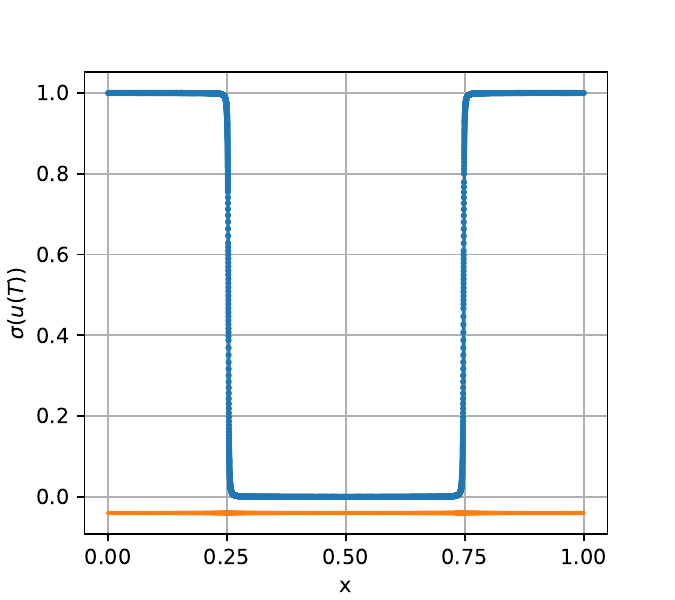}
    \end{tabular}
    \caption{Density $\rho_h = \sigma(u_h)$ with $u_h$ solution to \eqref{eq_grad_flow_topo_1d}. Left: Evolution for initial $a_h=a_{0,h}$ on initial mesh (top) and plot of density at final time $t=T$ (bottom). Right: Evolution for optimized $a_h=a_{25,h}$ on adaptively refined mesh (top) and plot of density at final time $t=T$ (bottom). Bottom graphs also indicate mesh nodes at $t=T$; see Section \ref{sec_spatially1d}.}
    \label{fig_gfrho_0_25}
\end{figure}

\begin{figure}
    \centering
    \includegraphics[width=\textwidth]{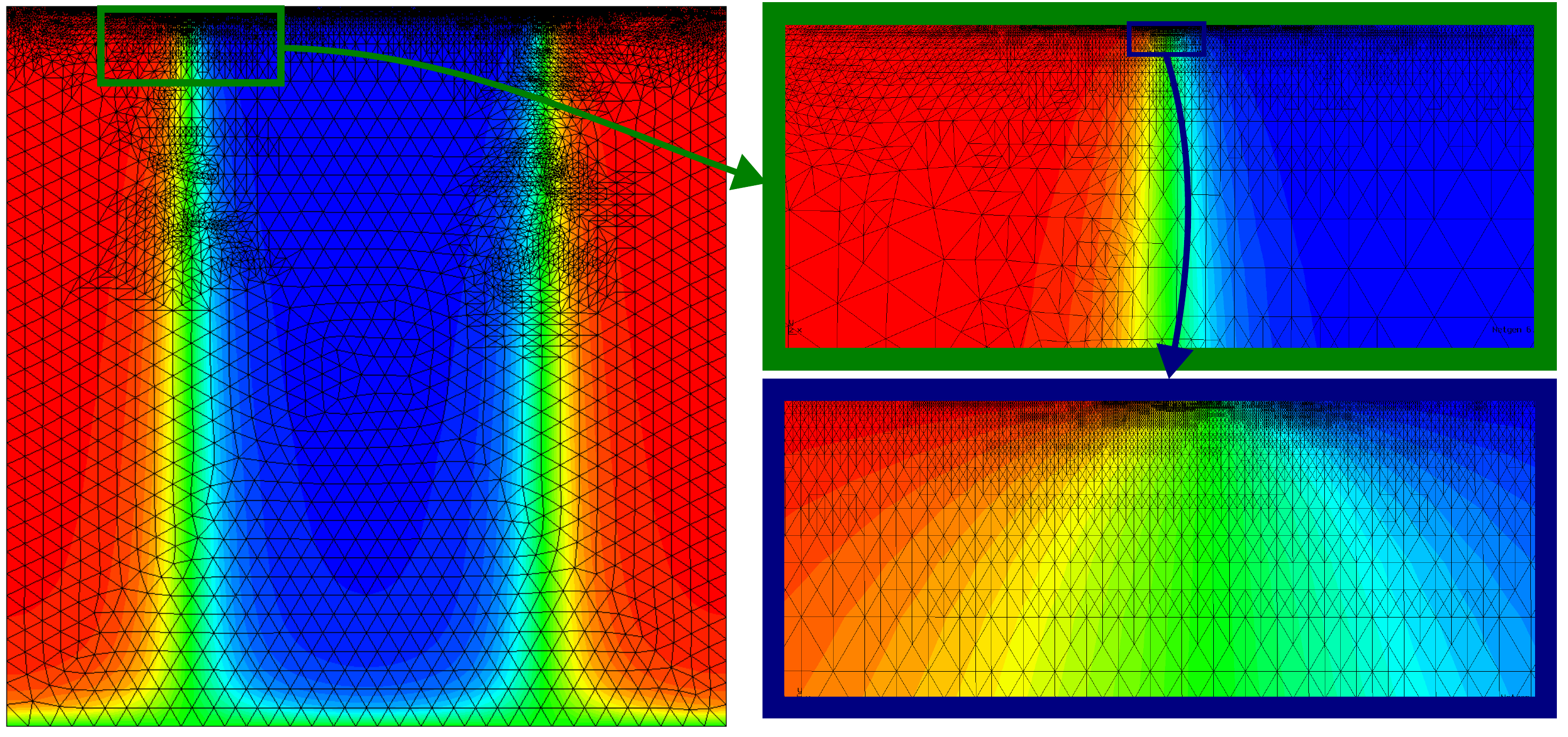}
    \caption{Mesh obtained after 10 adaptive refinements in the course of Algorithm \ref{algo_all} applied to \eqref{eq_abstract_topo_phasefield} with \eqref{eq_abstract_topo_J1d} and \eqref{eq_abstract_topo_f1d} and zooms of highly refined region; see Section \ref{sec_spatially1d}.}
    \label{fig_gfrho25_mesh}
\end{figure}

\begin{figure}
    \centering
    \begin{tabular}{cc}
    \includegraphics[width=0.5\linewidth, trim=300 0 290 0, clip]{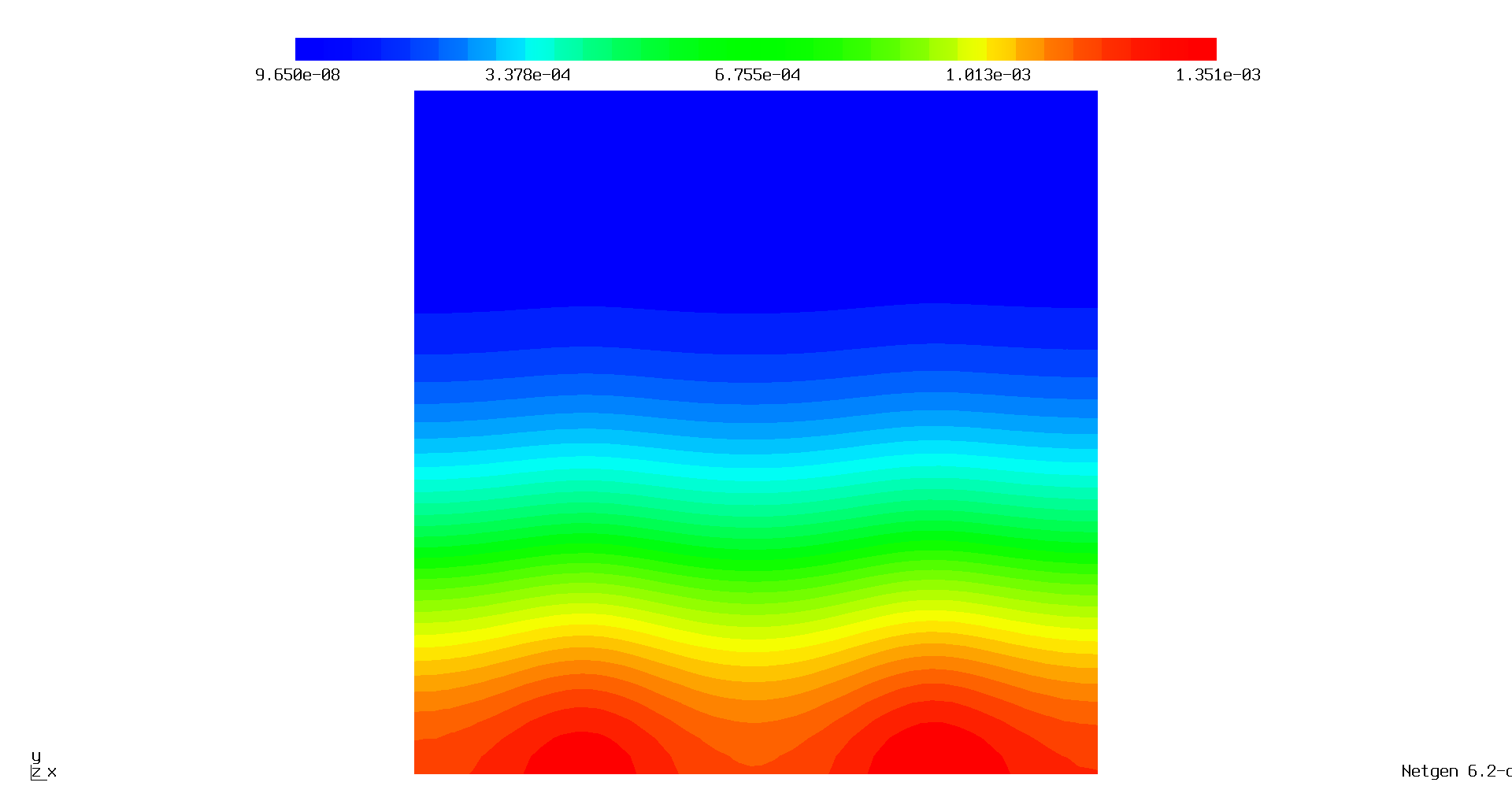} & 
    \includegraphics[width=0.5\linewidth]{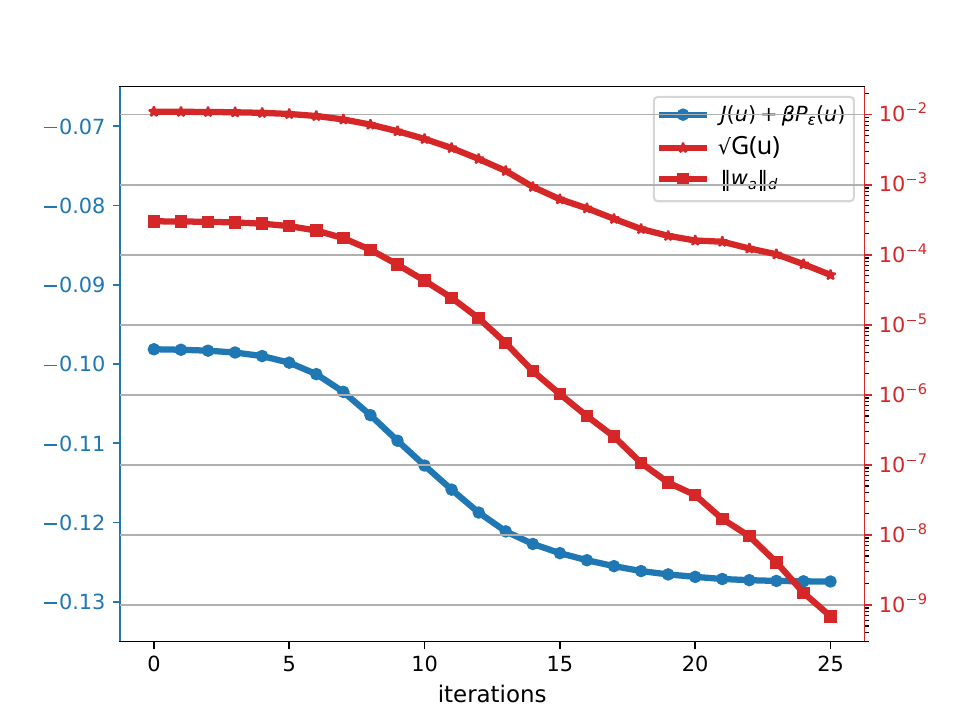} 
    \end{tabular}
    \caption{Left: $\mathrm{exp}(a_h^\star(x,t))$ for optimized field $a_h^\star = a_{25,h}$ obtained after 25 iterations of Algorithm \ref{algo_all} applied to \eqref{eq_abstract_topo_phasefield} with \eqref{eq_abstract_topo_J1d} and \eqref{eq_abstract_topo_f1d}. Right: Evolution of cost function at final time $t=T$ (blue) and stationarity measures $\sqrt{G(u_h)}$ and $\|w_{a,h}\|_d$ for inner and outer optimization problems, respectively; see Section \ref{sec_spatially1d}.}
    \label{fig_gfrho_0_25_expa}
\end{figure}

The results of applying Algorithm \ref{algo_all} to problem \eqref{eq_abstract_topo_phasefield} with parameters $\varepsilon_\text{tol}=10^{-9}$, $\varepsilon_\text{ref}=10^{-5}$, $\theta=0.8$, $n_\text{dof}^\text{max}=20000$ with the cost function given by \eqref{eq_abstract_topo_J1d} and \eqref{eq_abstract_topo_f1d} are depicted in Figures \ref{fig_gfrho_0_25} -- \ref{fig_gfrho_0_25_expa}. The algorithm starts out from a mesh with 1353 vertices and terminates after 25 iterations. The mesh is refined ten times between iterations 13 and 22 reaching a total of 28791 vertices. The evolution in pseudotime of the density variable $\rho = \sigma(u)$ is depicted in Figure \ref{fig_gfrho_0_25} for the initial and final iterations. We also see that, while for the initial iteration the density is far from being converged, in the final iteration it exhibits a very steep gradient and approximates the desired $0$-$1$ design $\rho^* = \chi_{\{x:f(x,T) < 0\} } \approx 1-\chi_{(0.25,0.75)}$ extremely well. The final, ten times adaptively refined mesh is depicted in Fig. \ref{fig_gfrho25_mesh} along with a zoom on the top region where the solution gradient is steepest. We can see that the regions with the steepest gradients are refined most. Finally, Figure \ref{fig_gfrho_0_25_expa} (left) depicts the final field $\mathrm{exp}(a(x,t))$ obtained by the outer optimization loop. We see that the field becomes very small towards the end of the pseudotime horizon $T=1$ which, via \eqref{eq_grad_flow_topo_1d}, results in a very strong scaling of the gradient $w$ and thus an acceleration of the gradient flow, cf. the discussion in the beginning of Section \ref{sec_opti_descent}. Of course, this fast evolution requires a sufficiently fine mesh, making adaptive mesh refinement an important ingredient. Figure \ref{fig_gfrho_0_25_expa} (right) shows the evolution of the cost function \eqref{eq_abstract_topo_phasefield} of the inner optimization problem evaluated at $t=T$ (blue) as a function of the outer optimization iterations; moreover we see the evolution of $G(u)$ \eqref{eq_defG} measuring the stationarity of the inner optimization problem and the evolution of the norm of the gradient $w_{a,h}$, cf. \eqref{eq_grada_topo1d}, \eqref{eq_wa_dnorm},  measuring stationarity of the outer optimization problem.


\subsubsection{A spatially two-dimensional example}
\begin{figure}
    \centering
    \begin{minipage}[b]{0.49\textwidth}
        \centering
        \includegraphics[trim = 180 80 200 80px,clip, width=\textwidth]{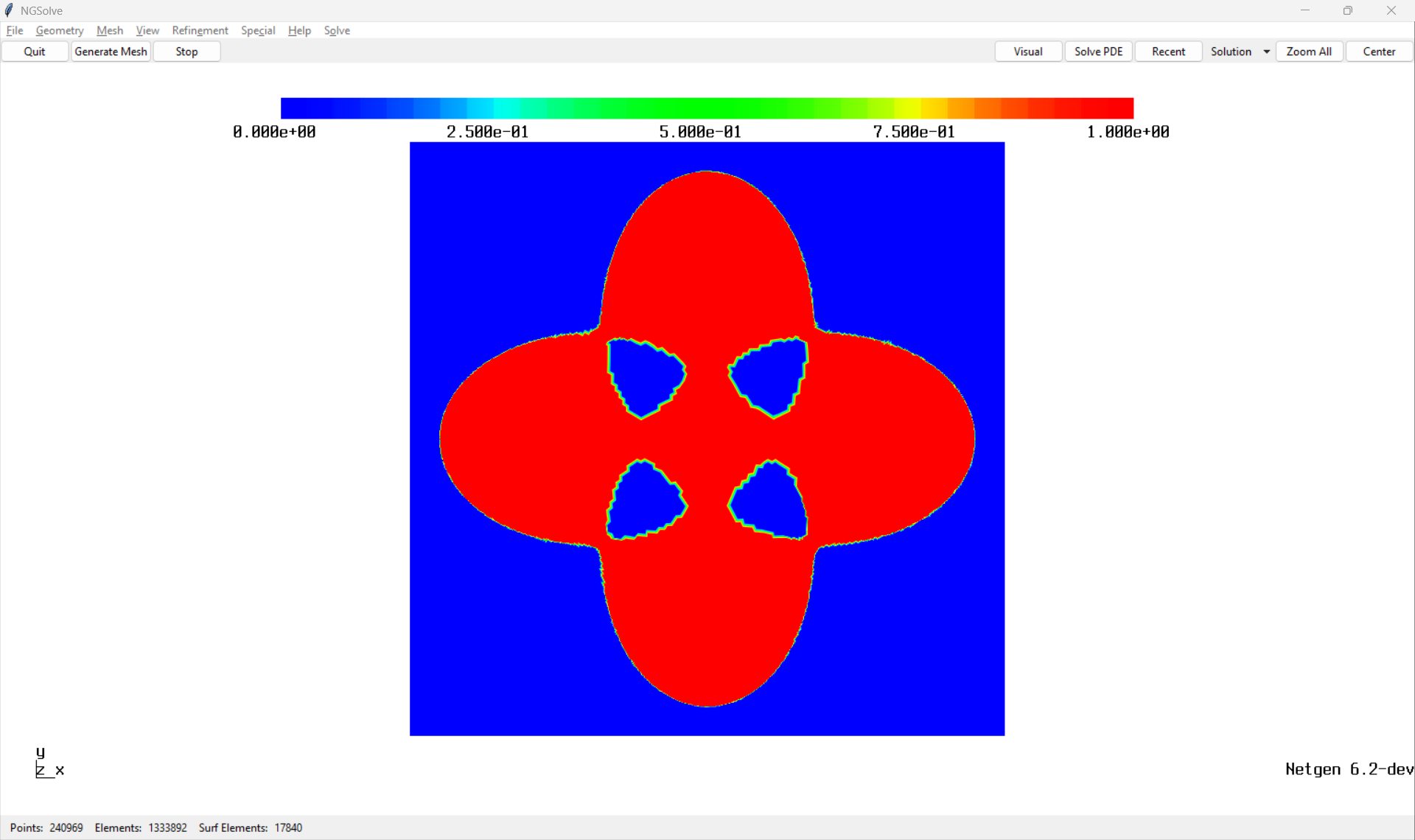}
    \end{minipage}
    \hfill
    \begin{minipage}[b]{0.49\textwidth}
        \centering
        \includegraphics[trim = 180 80 200 80px,clip, width=\textwidth]{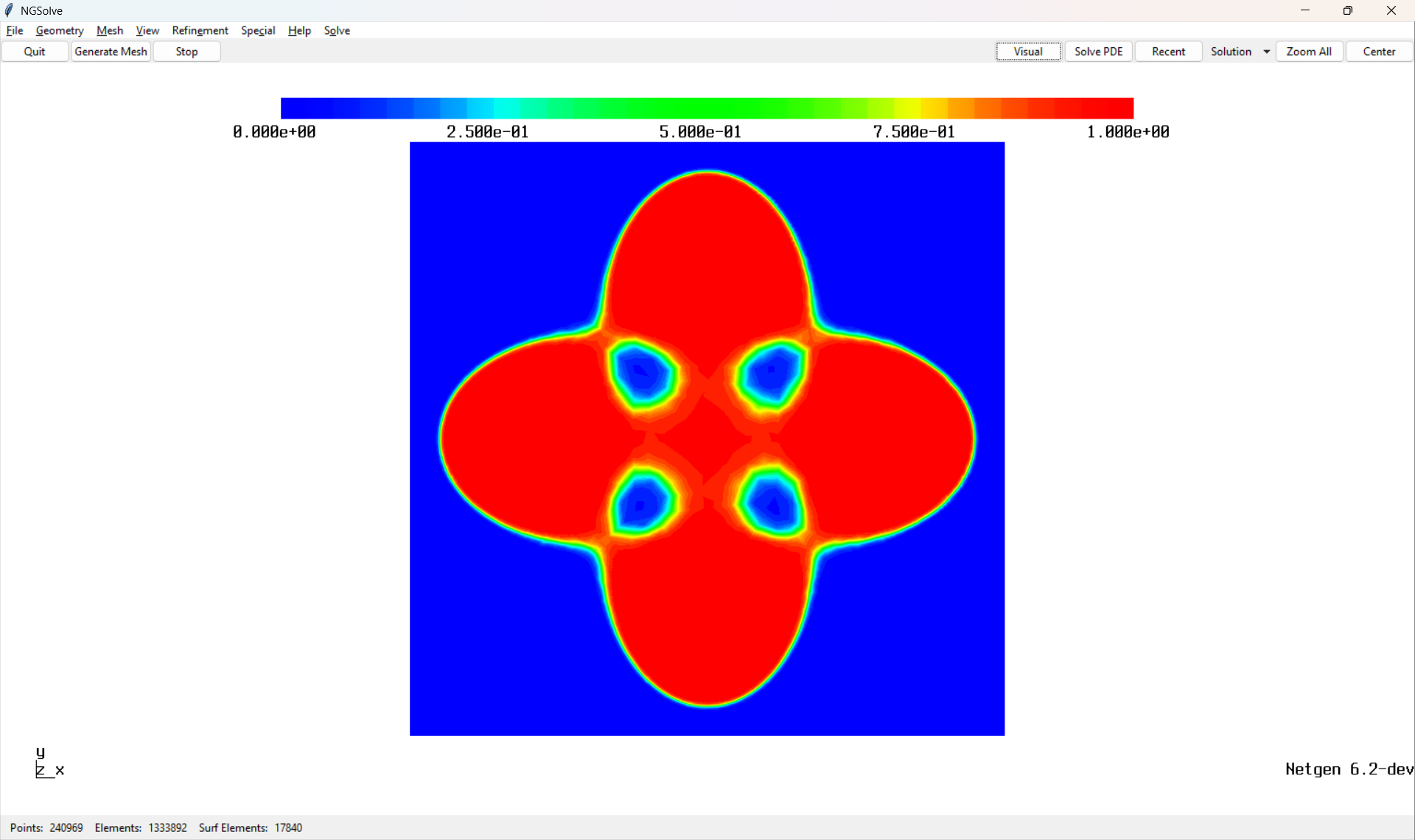}
    \end{minipage}
    \caption{Comparison between the desired domain $\rho^\star = \chi_{\left\{x:f(x,T)<0\right\}}$ (left) and 
    the optimized design $\rho_h = \sigma(u_h(T))$ (right) for problem \eqref{eq_abstract_topo_phasefield} 
    with the cost given by \eqref{eq_abstract_topo_J1d} and \eqref{eq:clover}.}
    \label{abb:comparison desired and optimized design clover}
\end{figure}

\begin{figure}
        \centering
        \begin{minipage}[b]{0.49\textwidth}
            \centering
            \includegraphics[trim = 290 100 300 80px,clip, width=\textwidth]{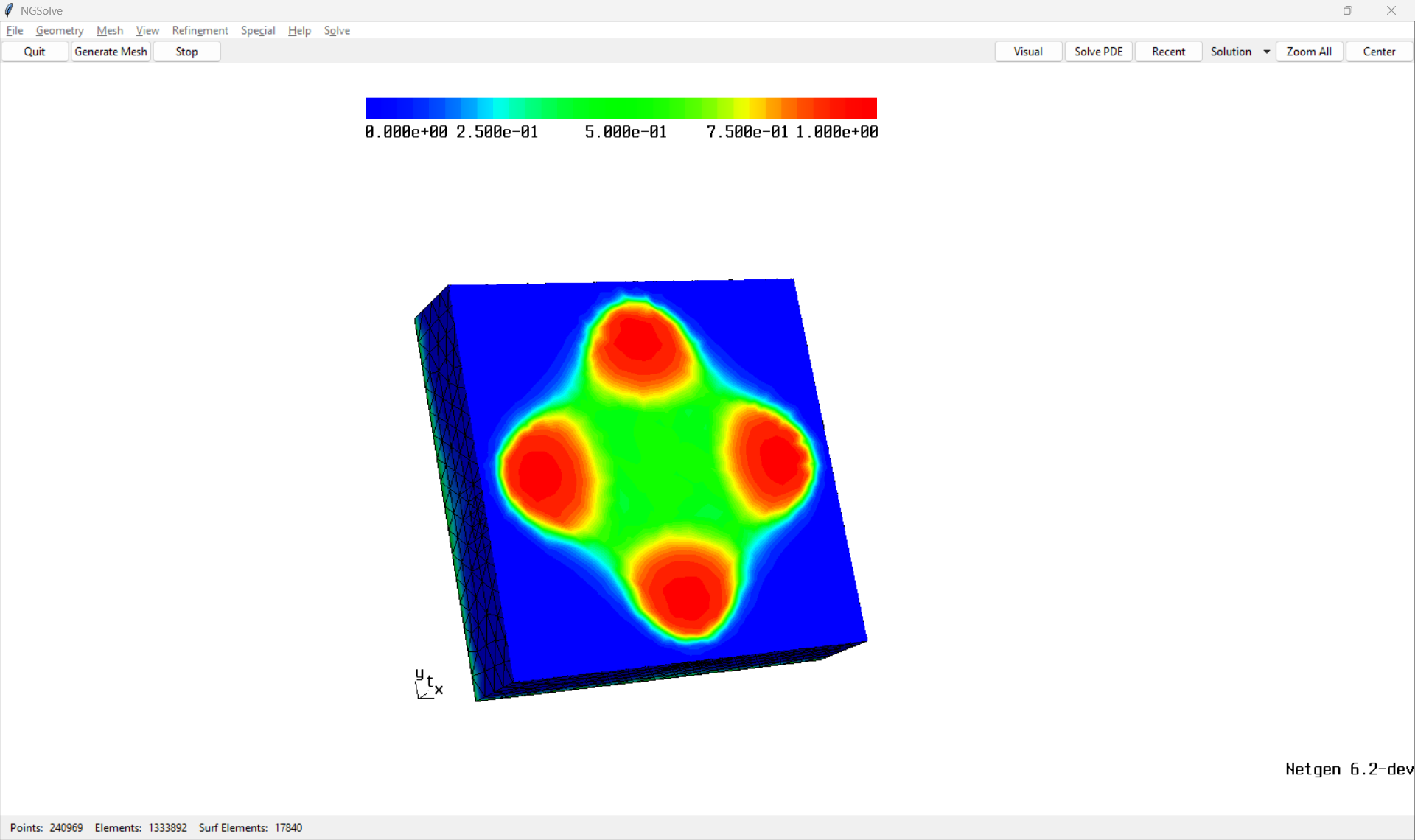}
        \end{minipage}
        \hfill
        \begin{minipage}[b]{0.49\textwidth}
            \centering
            \includegraphics[trim = 290 100 300 80px,clip,width=\textwidth]{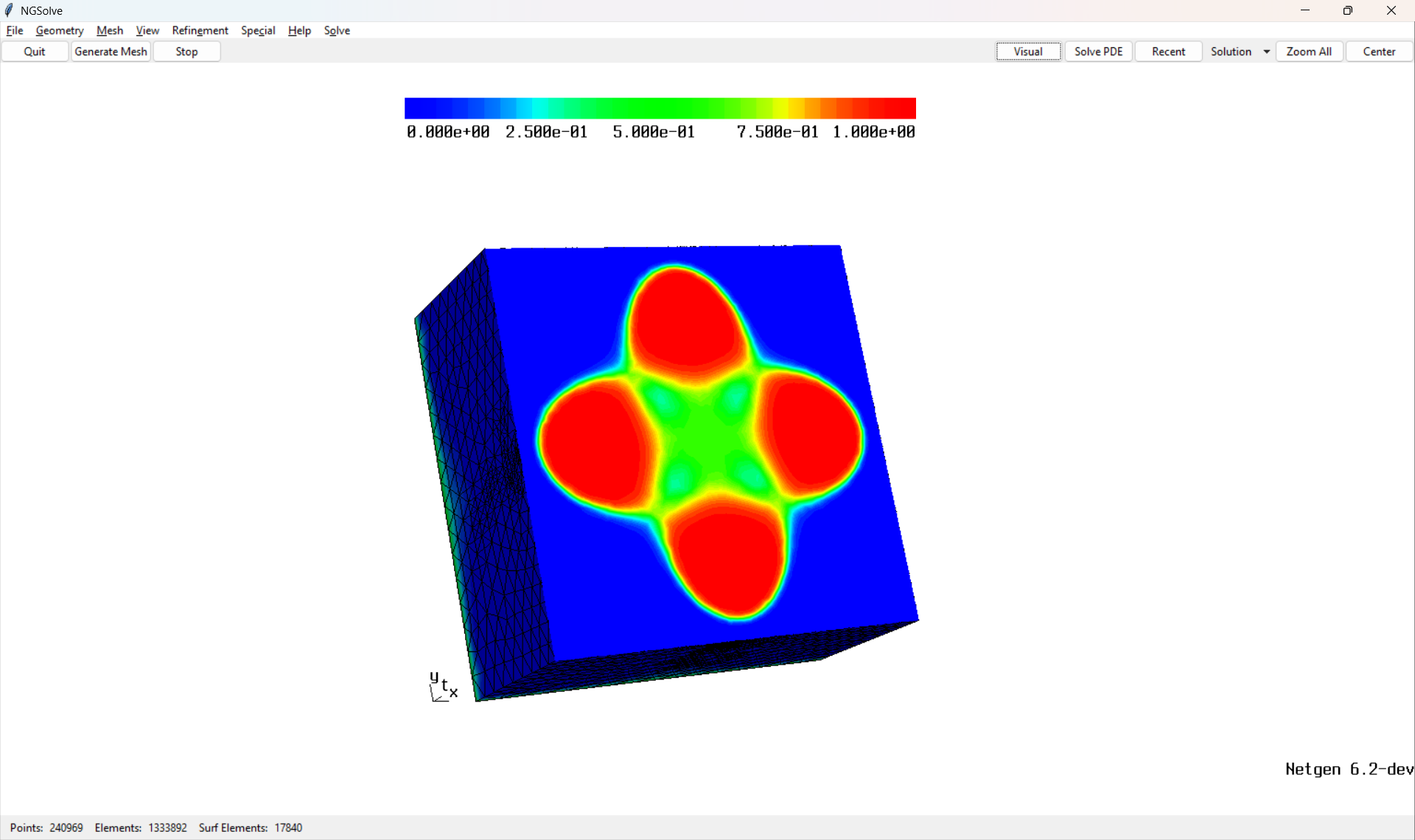}
        \end{minipage}
        \\ 
        \begin{minipage}[b]{0.49\textwidth}
            \centering 
            \includegraphics[trim = 290 100 300 80px,clip,width=\textwidth]{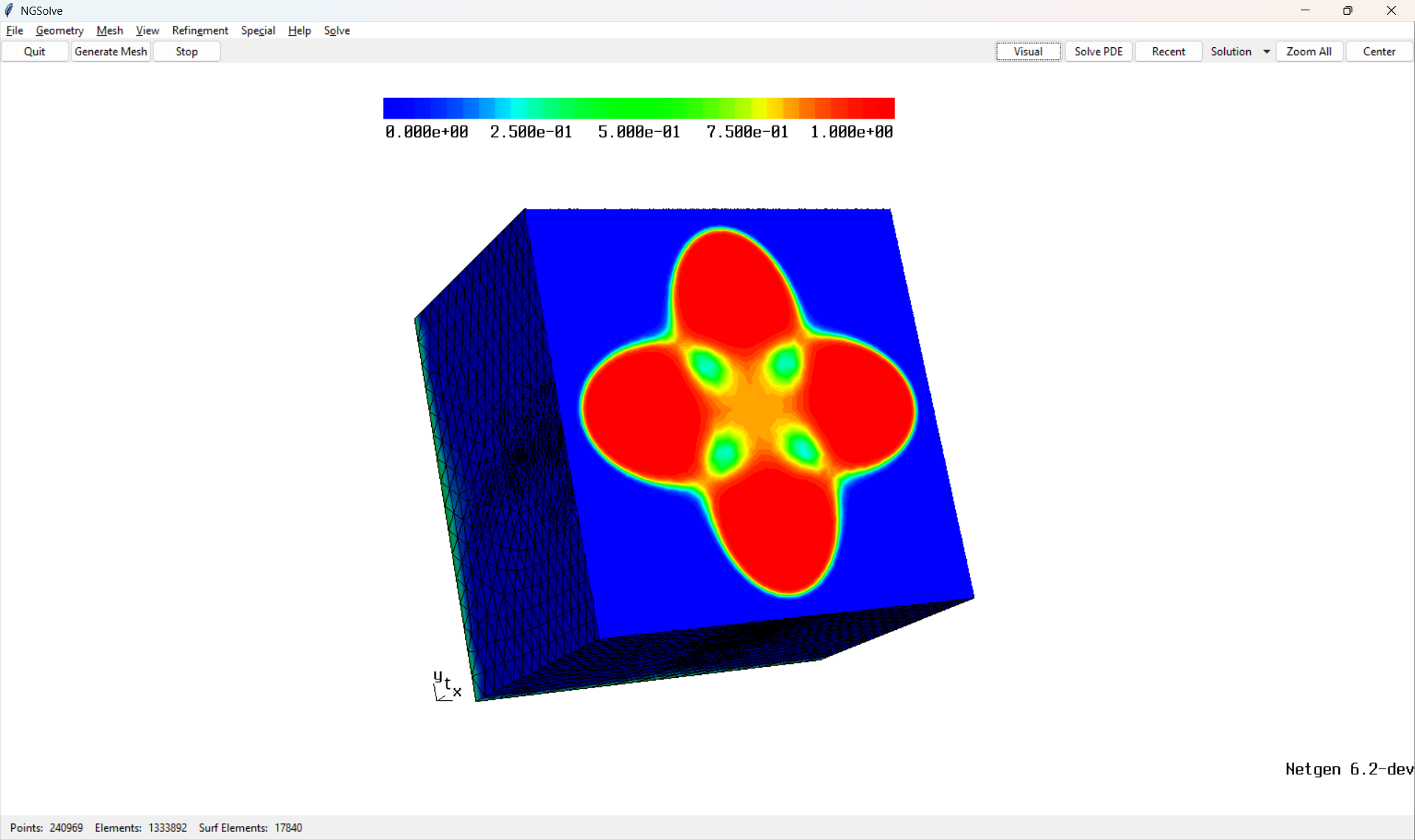}
        \end{minipage}
        \hfill 
        \begin{minipage}[b]{0.49\textwidth}
            \centering 
            \includegraphics[trim = 290 100 300 80px,clip,width=\textwidth]{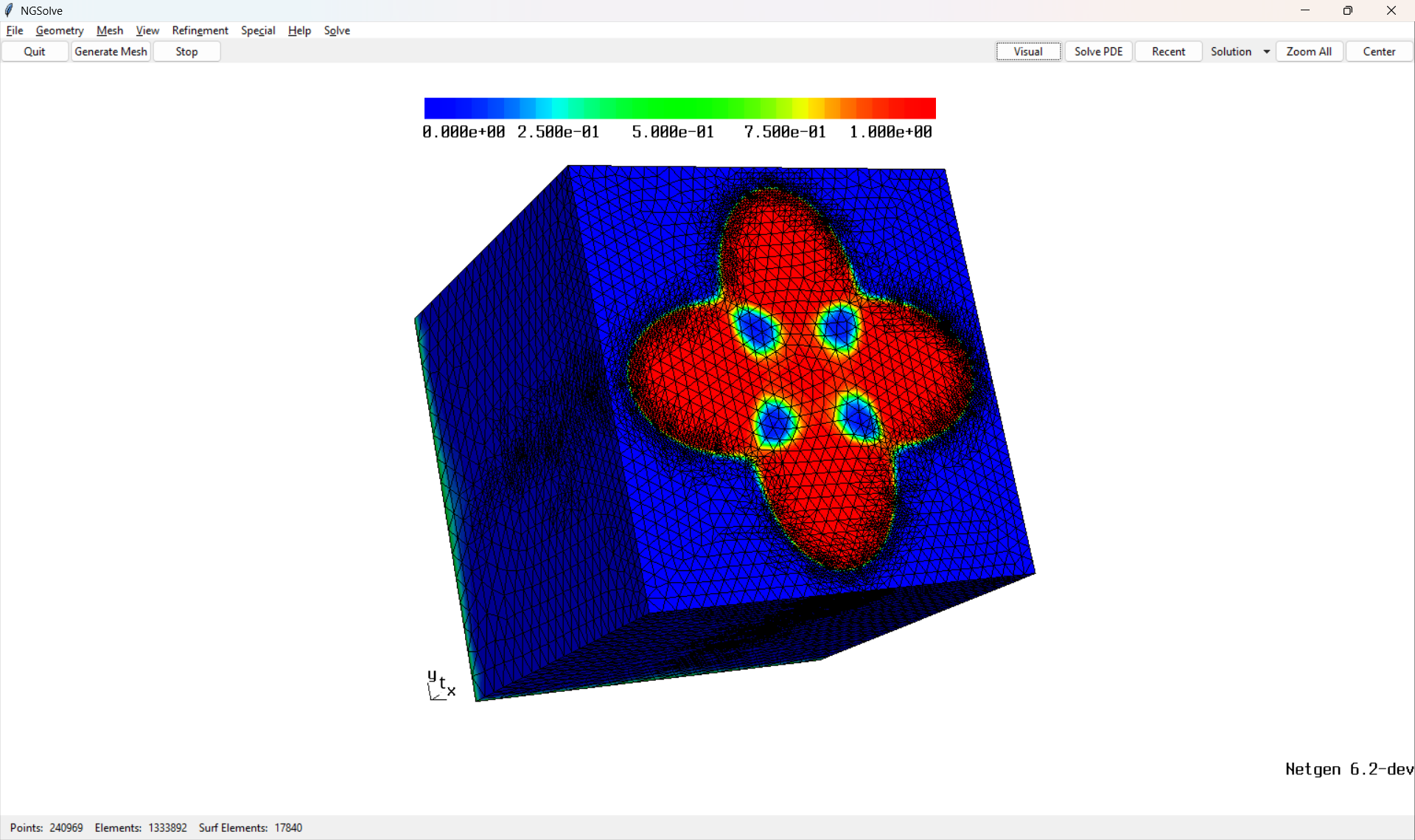}
        \end{minipage}
        \caption{Evolution of the density $\rho_h = \sigma(u_h)$ plotted at $t=0.25$ (top left), $t=0.5$ (top right), $t=0.75$ (bottom left), and at the final time $t= 1$ (bottom right)}
        \label{abb:evolution density intf2d1d with clover}
\end{figure}

\begin{figure}
    \centering
\begin{tikzpicture}[scale=0.6]

    % Left axis: cost functional
    \begin{axis}[
        width=11cm,
        height=8cm,
        xlabel={iterations},
        xmin=-2, xmax=60,
        ymin=-0.08, ymax=0.04,
        axis y line*=left,
        axis x line*=bottom,
        y axis line style={blue},
        ytick style={blue},
        yticklabel style={blue},
        scaled y ticks=false,
        yticklabel style={
            blue,
            /pgf/number format/fixed,
            /pgf/number format/precision=2
        },
        ytick distance=0.01,
        grid=major,
        grid style={gray!40},
        tick label style={font=\small},
        label style={font=\small},
    ]

    % Cost functional
    \addplot[
        blue,
        mark=*,
        mark size=1.5pt,
        thick
    ]
    table[
        col sep=&,
        x=iter,
        y=cost
    ] {tables/SimData_intf_2d1d_optdescent_mesh_240969.dat};

    \end{axis}

    % Right axis: G(u) and error norm
    \begin{axis}[
    width=11cm,
    height=8cm,
    xmin=-2, xmax=60,
    ymin=1e-10, ymax=5e-1,
    ymode=log,
    axis y line*=right,
    axis x line=none,
    ylabel={},
    yticklabel style={red},
    ytick style={red},
    xtick=\empty,
    tick label style={font=\small},
    legend style={
        font=\small,
        at={(0.98,0.98)},
        anchor=north east,
        draw=black,
        fill=white
    }
    ]

    % Cost functional (legend entry only)
    \addlegendimage{blue, mark=*, mark size=1.5pt, thick}
    \addlegendentry{$\mathsf{J}(u_h(T))$}

    % G(u)
    \addplot[
        red,
        mark=*,
        mark size=1.5pt,
        thick
    ]
    table[
        col sep=&,
        x=iter,
        y=normH1_DJatT
    ] {tables/SimData_intf_2d1d_optdescent_mesh_240969.dat};
    \addlegendentry{$\sqrt{G(u_h)}$}

    % Error norm
    \addplot[
        red,
        mark=triangle*,
        mark size=1.5pt,
        thick
    ]
    table[
        col sep=&,
        x=iter,
        y=norm_Da
    ] {tables/SimData_intf_2d1d_optdescent_mesh_240969.dat};
    \addlegendentry{$\|w_{a,h}\|_d$}

    \end{axis}

\end{tikzpicture}
\caption{Evolution of the cost $\mathsf{J}(u_h(T))$, the stationarity measure $G(u_h)$, and $\|w_{a,h}\|_d$
    for inner and outer optimization problems in the course of Algorithm \ref{algo_all} applied to 
    problem \eqref{eq_abstract_topo_phasefield} with \eqref{eq_abstract_topo_J1d} and \eqref{eq:clover}.}
\label{abb:convergence history intf 2d1d clover}
\end{figure}
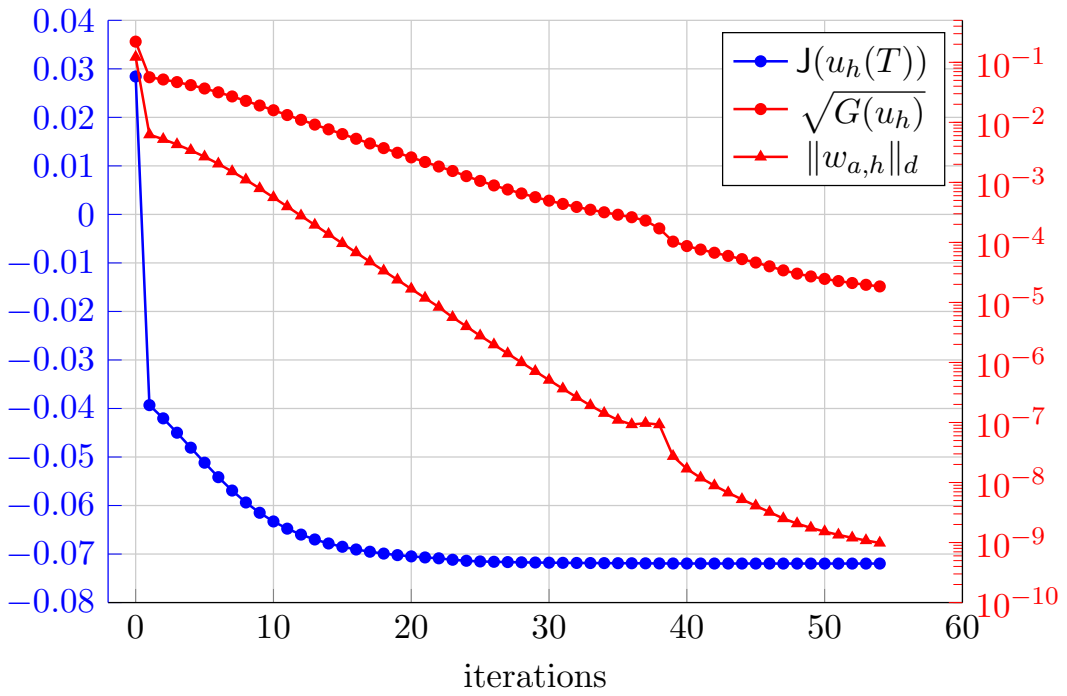

We consider the domain $\Omega = (0,1)^2$ and the function $\mathsf{f}$ defined as 
\begin{equation}\label{eq:clover}
        \begin{split}
        f(x,y,t)=\mathsf{f}(x,y) =& 
        \left(\sqrt{(\varphi(x) - a)^2 + b  \varphi(y)^2} - 1\right) 
        \left(\sqrt{(\varphi(x) + a)^2 + b  \varphi(y)^2} - 1\right) \\ 
        &\left(\sqrt{b  \varphi(x)^2 + (\varphi(y) - a)^2} - 1\right) 
        \left(\sqrt{b  \varphi(x)^2 + (\varphi(y) + a)^2} - 1\right) \\
        &- 0.002,
    \end{split}
\end{equation}
with the parameters and the function $\varphi:\R \to \R$ given by
\begin{equation*}
    a = \frac{4}{5}, \quad b=2, \quad \varphi(s) = 4(s-0.5).
\end{equation*}
The desired domain $\rho^\star = \chi_{\left\{x:f(x,T)<0\right\}}$ is depicted in Figure \ref{abb:comparison desired and optimized design clover} (left).
We choose $T=1$, $\beta = 10^{-4}$, $\epsilon = 8\cdot 10^{-3}$ and the modified double-well 
potential $\tilde{\omega}(\rho) = (\rho- \delta_\omega)^2(1- \delta_\omega-\rho)^2$ for $\delta_\omega>0$ small following \cite{BellNavasPortilloRomero2025}. Similarly as before,
we perform continuation with respect to some parameters in order to facilitate 
convergence. In particular, we choose 
$\epsilon=\epsilon (t) = 10^{-1}(1-t) + 8 \cdot 10^{-3}t$, and 
$\delta_\omega = \delta_\omega(t) = 0.5 (1-t) + 0.001 t $ in order to control the phase separation as also suggested in \cite{BellNavasPortilloRomero2025}. Moreover, we use continuation also within the 
reparametrization 
$\sigma(u)$, which in this example is chosen to be 
$\sigma(u) = (1 + e^{-\alpha(t)u})^{-1}$ with $\alpha(t) = 1+2t$. 
Similarly as before, we apply Algorithm \ref{algo_all} with the 
parameters $\varepsilon_{\mathrm{tol}}=10^{-9}$, $\varepsilon_{\mathrm{ref}}=10^{-5}$, $\theta = 0.8$
and set $n_{\mathrm{dof}}^{\mathrm{max}} = 100000$. The results can be seen in Fig. \ref{abb:comparison desired and optimized design clover}--\ref{abb:convergence history intf 2d1d clover}.
The algorithm starts out from a mesh with 23612 vertices and the 
initial density $\sigma(u_h(\cdot,0)) = \sigma(0) = 0.5$ as well as $a_{0,h} = 0$
and terminates after 54 iterations. The mesh is refined three times, in iteration 22, 23 and 24 reaching 
a total number of 240969 vertices. Note that in case of piecewice quadratic finite elements this 
corresponds to 1824749 dofs, which gets doubled in the overall 
system when computing $(u_{2,h},w_{2,h})$ from \eqref{eq_grad_flow_topo_1d} 
and $(p_{u2,h},p_{w2,h})$ from 
\eqref{eq_adjoint_adap_topo1d}. All systems of linear equations were solved with the sparse direct solver \texttt{Pardiso}.
The evolution in pseudo-time of the density variable $\rho = \sigma(u)$ for the optimized field $a_{54,h}$ is depicted in Fig. \ref{abb:evolution density intf2d1d with clover} at four different times, i.e.,  $t=0.25, 0.5, 0.75$ and $t=1$.
While for $t=0.25$ we are far from being converged we obtain a very good approximation 
of the desired design $\rho^\star = \chi_{\left\{x:f(x,T)<0\right\}}$ for $t=1$ as depicted in 
Fig. \ref{abb:comparison desired and optimized design clover}.
Finally in Fig. \ref{abb:convergence history intf 2d1d clover} we present the convergence history of the cost function 
$\mathsf{J}(u_h(T))$ given in \eqref{eq_abstract_topo_phasefield} 
as well as the stationarity measures $\sqrt{G(u_h)}$ for the inner optimization problem and 
$\|w_{a,h}\|_d$ for the outer optimization problem. 

\subsection{Topology optimization of a cantilever beam}

Finally, we also consider the optimal design of a cantilever, which is a classical PDE-constrained topology optimization problem. Let $\Omega = (0,2)\times(0,1)$ denote the spatial computational domain with the disjoint partition of its boundary $\partial \Omega = \Gamma_D \cup \Gamma_N \cup \Gamma$ where $\Gamma_D = \{0\} \times  (0,1 )$ corresponds to Dirichlet conditions and $\Gamma_N = \{2\} \times (0.45,0.55)$ and $\Gamma = \partial \Omega \setminus(\Gamma_D \cup \Gamma_N)$ to inhomogeneous and homogeneous Neumann boundary conditions, respectively. We are interested in finding an optimal material distribution in order to minimize the arising structure's mechanical compliance, i.e., in order to maximize its stiffness, while penalizing too high volume consumption. Again, we use the modified Ginzburg-Landau energy functional to regularize the problem and to penalize intermediate material densities. We denote the mechanical displacement by $\mathbf u$ as customary in the field and point out that it should not be confused with the control variable $u$. The problem reads
\begin{subequations} \label{eq_topo_canti}
\begin{align}
    \underset{u \in H^1(\Omega)}{\mbox{min }} \mathsf{J}(\mathsf{u}, \mathbf u)& := \mathsf{J}_1(\mathbf u) + \beta \mathsf{P}_\epsilon(\mathsf{u}) + \gamma \text{Vol}(\sigma(\mathsf{u}))  \label{eq_topo_canti_cost}\\
    \mbox{s.t. } \mathbf u \in H^1_{\Gamma_D}(\Omega)^2: & \quad  \big\langle e(\mathsf{u}; \mathbf u), \mathbf v \big\rangle =  \int_{\Gamma_N} g_N \cdot \mathbf v \; \mbox d s  \quad \forall \mathbf v \in H^1_{\Gamma_D}(\Omega)^2 \label{eq_topo_canti_pde}
\end{align}
\end{subequations}
with the PDE operator $e(\mathsf{u}; \cdot):H^1_{\Gamma_D}(\Omega)^2 \rightarrow (H^{1}_{\Gamma_D}(\Omega)^2)^* $ given by
\begin{align*}
\big\langle e(\mathsf{u}; \mathbf u), \mathbf v \big\rangle = \int_\Omega \bigg( \lambda(\mathsf{u}) \mathrm{div}(\mathbf u) \mathrm{div}(\mathbf v) + 2 \mu(\mathsf{u}) \varepsilon(\mathbf u) : \varepsilon(\mathbf v) \bigg) \; \mbox dx .  
\end{align*}
Here, $\mathsf{J}_1(\mathbf \mathsf{u}) = \int_{\Gamma_N} g_N \cdot \mathbf u \; \mbox ds$ with $g_N= (0,-1)^\top$ represents the compliance, $\text{Vol}(\rho) = \int_\Omega \rho \, \mbox dx$ is the volume of the solid material phase and $\gamma>0$ is a fixed weight. The Lam\'e coefficients $\lambda$, $\mu$ interpolate between $\lambda_0$, $\mu_0$ representing very weak material in order to mimic void, and the material parameters of a solid material $\lambda_1$, $\mu_1$ as
\begin{align*}
    \lambda(\mathsf{u}) = \lambda_0 + \zeta(\sigma(\mathsf{u}))(\lambda_1 - \lambda_0), \qquad \mu(\mathsf{u}) = \mu_0 + \zeta(\sigma(\mathsf{u}))(\mu_1 - \mu_0),
\end{align*}
with the interpolation profile $\zeta: [0,1] \rightarrow [0,1]$ which we choose as $\zeta(\rho) = \rho^3$ as in the well-known SIMP method for topology optimization \cite{BendsoeSigmund2003}. In combination with the penalization of the volume of solid material in the cost function, this interpolation favors $0$-$1$ designs since intermediate density values occupy material while contributing only little to the structure's stiffness. Finally, $H^1_{\Gamma_D}(\Omega)^2 = \{ \mathbf v \in H^1(\Omega)^2: \mathbf v|_{\Gamma_D} = 0 \}$ is the space of vector-valued $H^1$ functions with vanishing trace on the Dirichlet boundary $\Gamma_D$. 

Using the same spaces as in Section \ref{sec_topo_aca}, the gradient flow equation is to find $(u, \mathbf u) \in X \times L^2(0,T; H^1_{\Gamma_D}(\Omega)^2)$ with $u(\cdot, 0) = u_0$ such that
\begin{align}\label{eq_grad_flow_topo_canti}
     \langle \partial_t u , \tq \rangle_Q +\DD_u J(u, \mathbf u)(\tq) = 0, \quad \big\langle e(u;\mathbf u), \mathbf v \big\rangle_Q = \int_{\Gamma_N \times (0,T)} g_N \cdot \mathbf v \; \mbox d s \mbox dt,
\end{align}
for all $(\tq, \mathbf v)\in Y \times L^2(0,T; H^1_{\Gamma_D}(\Omega)^2)$ where $J(u, \mathbf u) = \int_0^T \mathsf{J}(u(t),\mathbf u(t)) \; \mbox dt$ with $\mathsf{J}$ as in \eqref{eq_topo_canti_cost} and \cite{Blank2012}
\begin{align*}
    \DD_u J(u, \mathbf u)(\hat u) =& -\int_Q \lambda'(u) \hat u\,(\mathrm{div}_x (\mathbf u))^2 \; \mbox dx \mbox dt -\int_Q 2\mu'(u) \hat u\,\varepsilon_x(\mathbf u): \varepsilon_x(\mathbf u) \; \mbox dx \mbox dt \\
    & +\beta \int_Q \left[ \frac{1}{\epsilon} \omega'(u) \, \hat u +  \epsilon \nabla u \cdot \nabla \hat u \right]\; \mbox{d}x\mbox{d}t + \gamma \int_Q \sigma'(u) \hat u \; \mbox d x \mbox dt.
\end{align*}
Here, $\mathrm{div}_x(\mathbf u)$ and $\varepsilon_x(\mathbf u)$ denote the spatial divergence and spatial symmetric gradient, respectively.
Note that $D_u$ here is the total derivative with respect to $u$. Also note that, since the right hand side of the PDE constraint \eqref{eq_topo_canti_pde} coincides with the linearization of the cost function with respect to $\mathbf u$ and the bilinear form $\langle e(u, \cdot), \cdot\rangle$ is symmetric, we do not need to introduce an adjoint state $\mathbf p$ for the PDE constraint \eqref{eq_topo_canti_pde} since we would simply have $\mathbf p=-\mathbf u$; this property is called self-adjointness of the problem \eqref{eq_topo_canti}. 

\begin{figure}
\begin{tabular}{cc}
    \includegraphics[width=.5\textwidth, trim=280 0 280 0, clip]{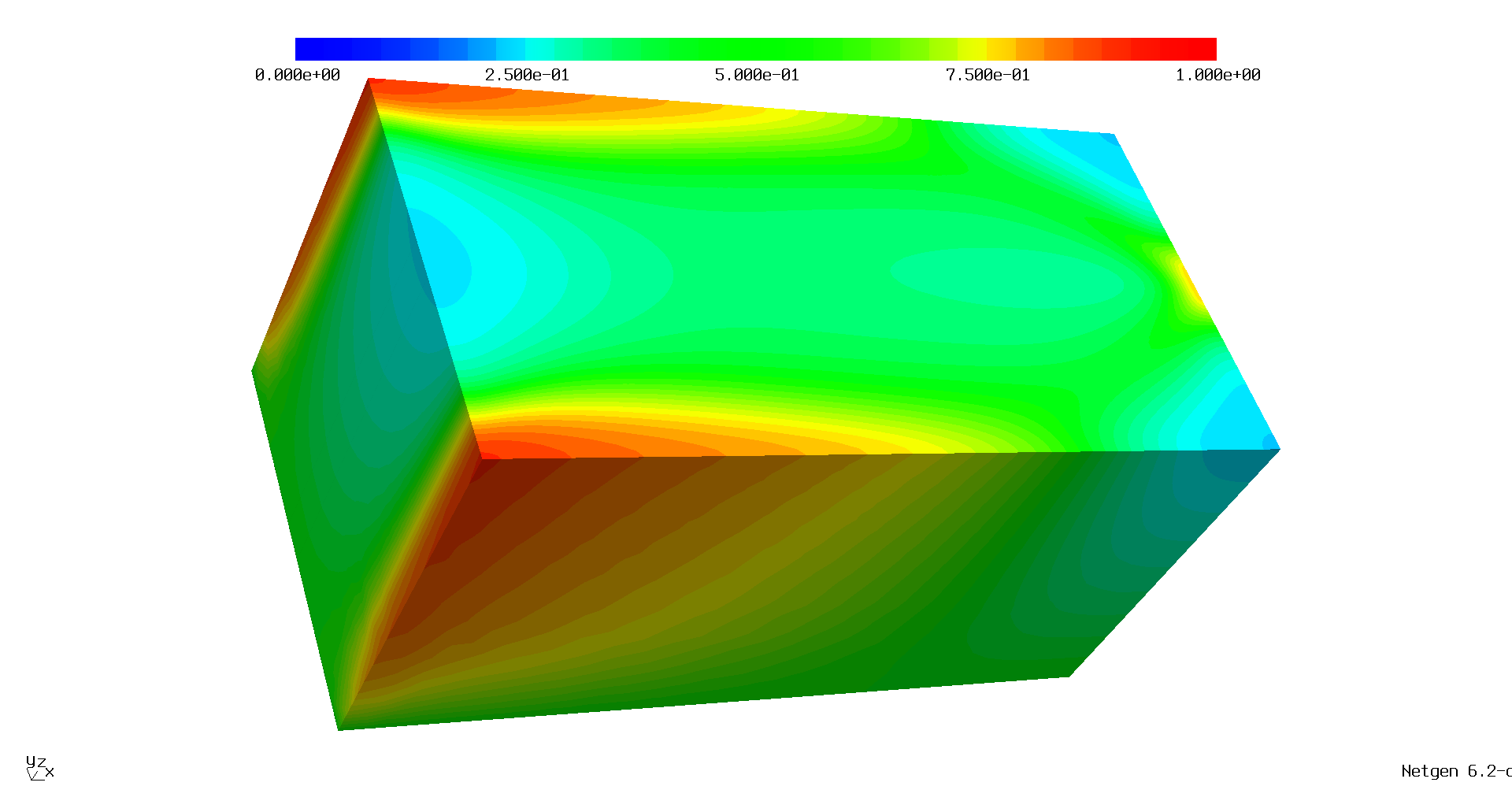} & 
    \includegraphics[width=.5\textwidth, trim=280 0 280 0, clip]{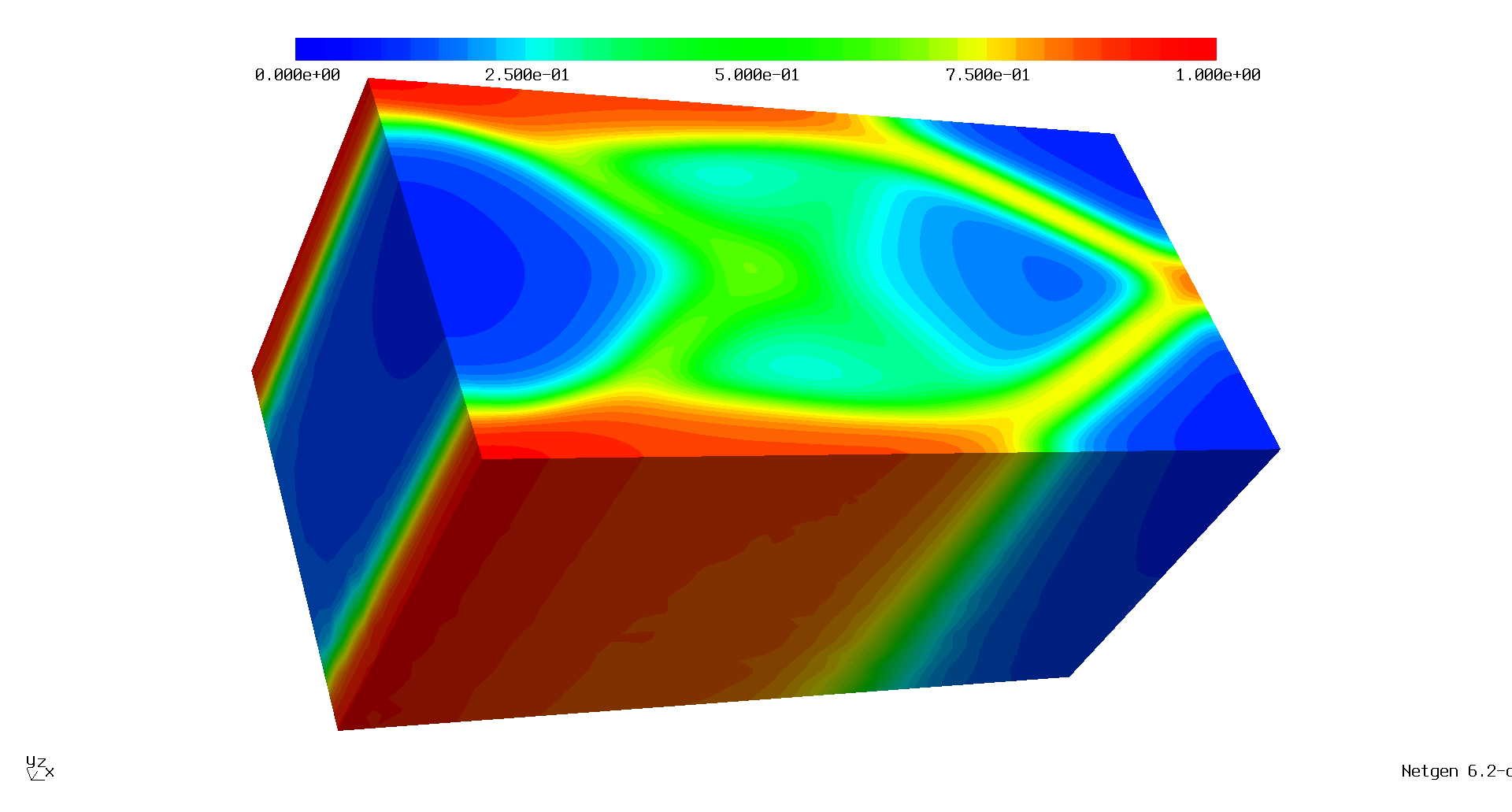} \\
    (a) & (b) \\
    \includegraphics[width=.5\textwidth, trim=280 0 280 0, clip]{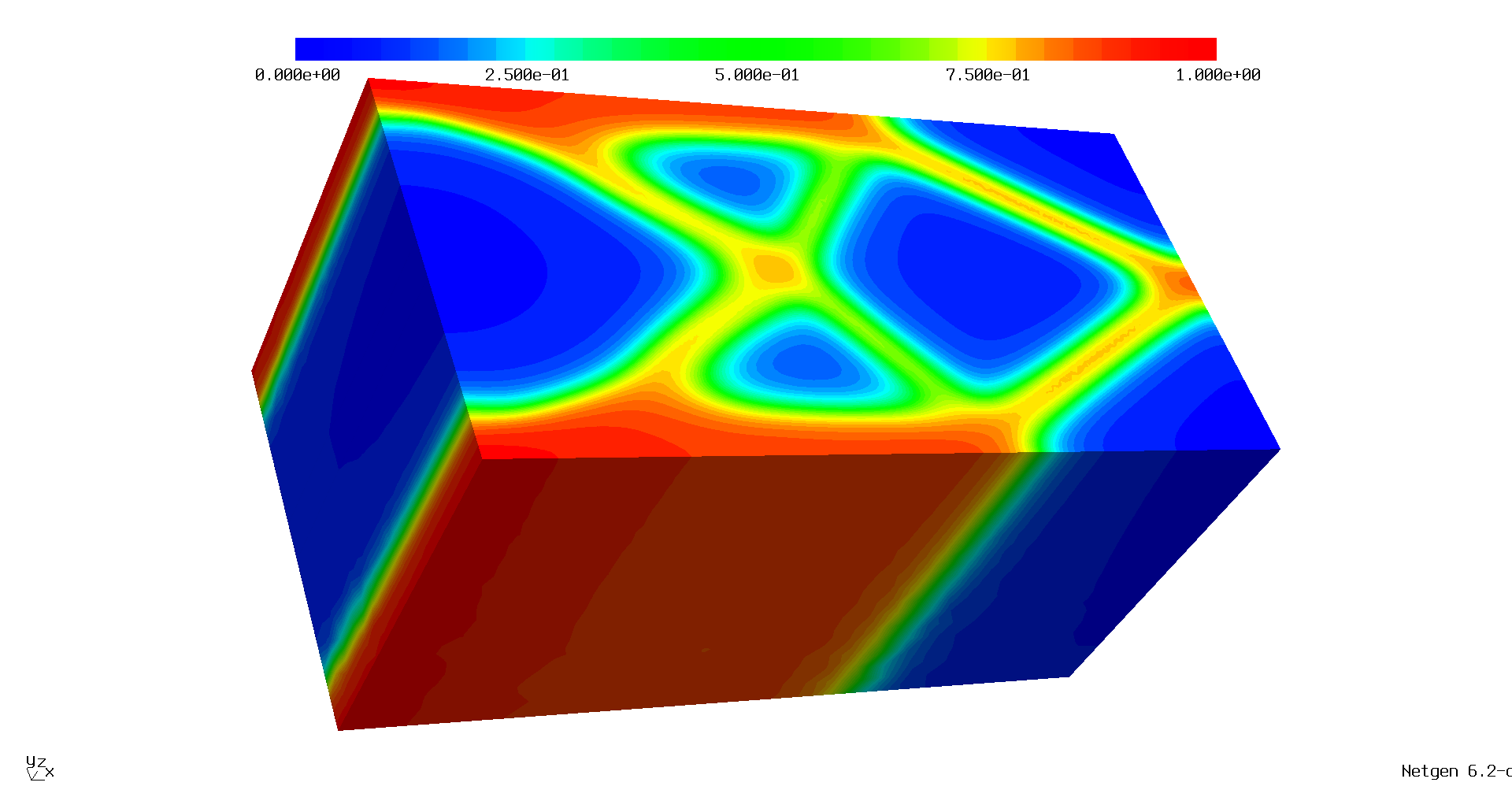} & 
    \includegraphics[width=.5\textwidth, trim=280 0 280 0, clip]{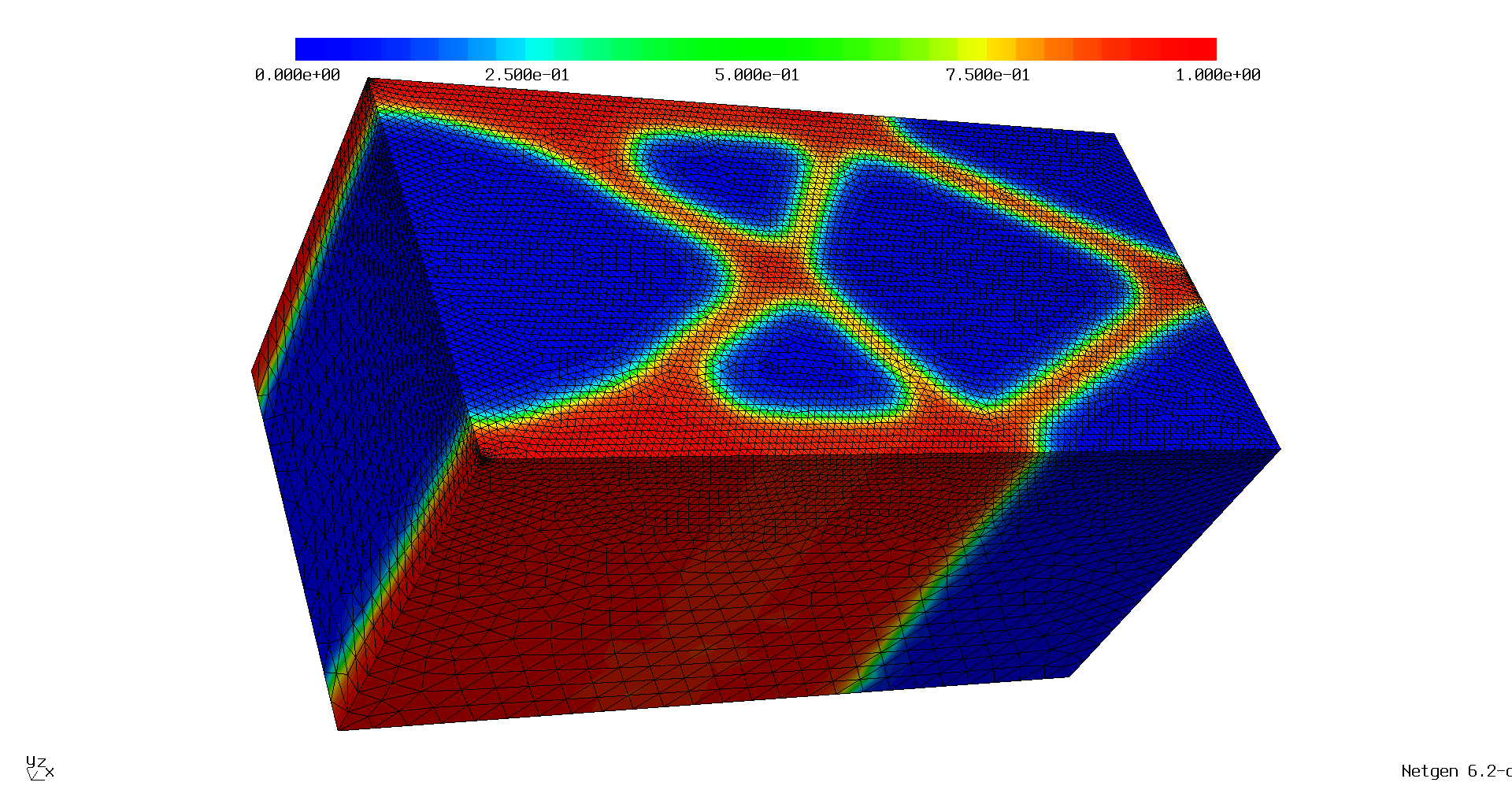} \\
    (c) & (d)
\end{tabular}
\caption{Solution $\sigma(u)$ to gradient flow equation \eqref{eq_grad_flow_topo_canti} for compliance minimization of cantilever \eqref{eq_topo_canti}: Space-time slabs corresponding (a) to time interval $(0,1)$, (b) to $(2,3)$, (c) to $(4,5)$, (d) to $(9,10)$.}
\label{fig_gradflow_topo_canti}
\end{figure}

\begin{figure}
    \begin{tabular}{cc}
        \includegraphics[width=.45\textwidth]{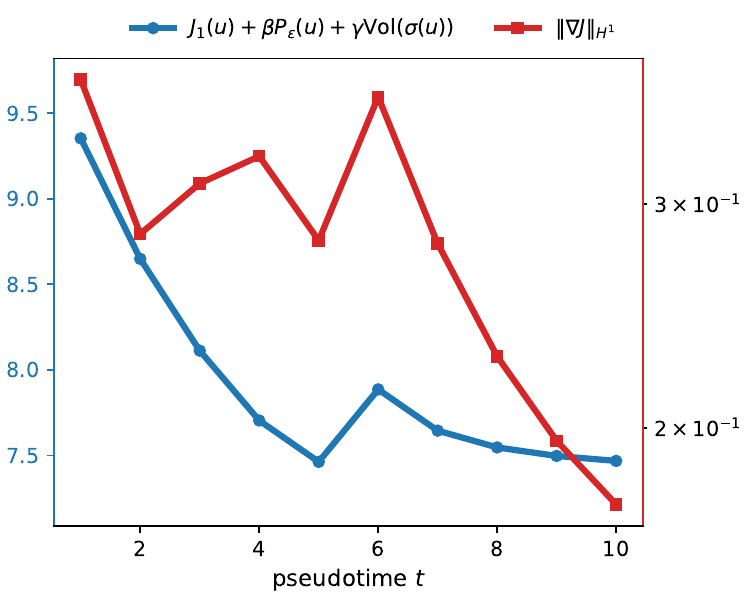}&
        \includegraphics[width=.58\textwidth]{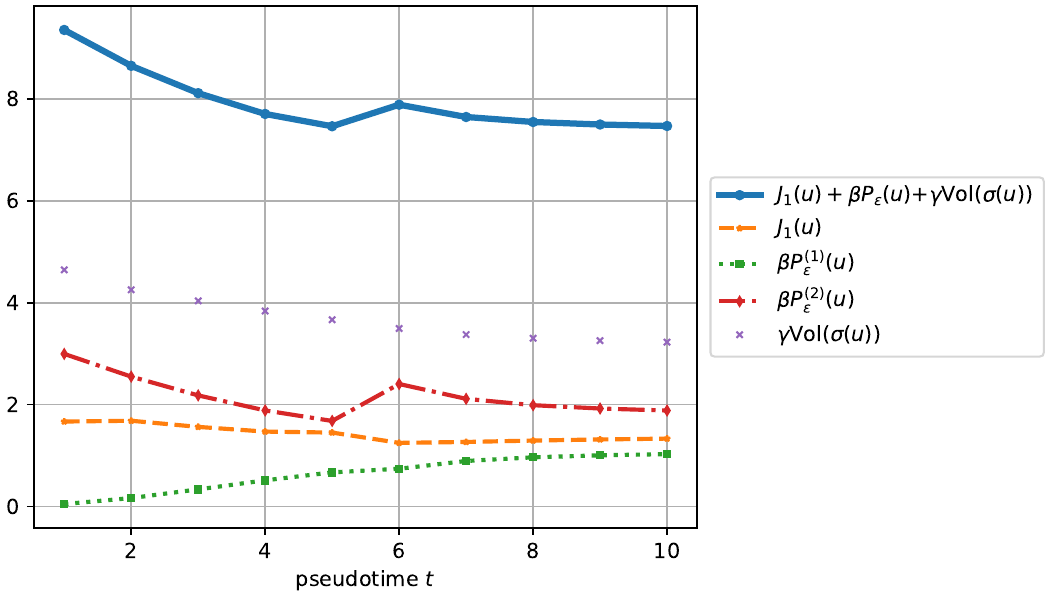}
    \end{tabular}
    \caption{Left: Evolution of total cost function $\mathsf{J}$ and its $H^1$ gradient evaluated at top surfaces of space-time slabs. Right: Evolution of total cost function $\mathsf{J}$ and its components $\mathsf{J}_1$, $\mathsf{P}_\epsilon^{(1)}(\mathsf u) = \beta \frac{\epsilon}{2} \int_\Omega |\nabla u|^2 \; \dd x$, $\mathsf{P}_\epsilon^{(2)}(\mathsf u) = \beta \frac{1}{\epsilon} \int_\Omega \omega(u) \; \dd x$ and $\gamma \text{Vol}(\sigma(u))$.}
    \label{fig_canti_graphs}
\end{figure}

We run 10 iterations of the time-slab stepping method described in Section \ref{sec_num_strategies} for \eqref{eq_grad_flow_topo_canti} on a space-time mesh of height $T=1$ using piecewise linear and continuous finite elements. More precisely, we create a mesh of $Q = \Omega \times (0,1)$ consisting of 90384 vertices whose mesh size is interpolated approximately linearly from $h_0=0.08$ at the bottom of the space-time cylinder to $h_T=0.015$ at the top. We use the double-obstacle potential $\tilde \omega(\rho) = \rho (1-\rho)$ and parameters $\beta=0.1$, $\gamma = 5$. For the Lam\'e parameters we chose $\lambda_1 =E \frac{\nu}{(1+\nu)(1-2\nu)}$, $\mu_1=E\frac{1}{2(1+\nu)}$ with Poisson ratio $\nu = 0.3333$ and Young's modulus $E=1$ for the solid material and the same $\nu$, but $E=10^{-4}$ for the very weak material. In each iteration, we solve \eqref{eq_grad_flow_topo_canti} by a damped Newton method in order to reduce the residual of \eqref{eq_grad_flow_topo_canti}. As an initial guess for Newton's method we choose $u_{h}^{(0)}=0$ in the first iteration and $u_{h}^{(k)}(x,t) = u_{h}^{(k-1)}(x,T)$ for $k>0$, i.e., we project the solution of the previous iteration at final time to all of the space-time cylinder by evaluating the piecewise linear function $u_{h}^{(k-1)}$ at coordinates $(v_x, v_y, T)$ for each vertex $(v_x, v_y, v_t)$ in the mesh. We use continuation in $\epsilon = \epsilon(t) = (1-t)\cdot 0.08 + t \cdot 0.015$ in the first time slab, $t\in (0,1)$, and the slab-wise constant values $\epsilon = \epsilon(t) = 0.015$ for $t \in (1,5)$, $\epsilon = \epsilon(t) = 0.0075$ for $t \in (5,8)$, $\epsilon = \epsilon(t) = 0.00375$ for $t \in (8,10)$ after that. Figure \ref{fig_gradflow_topo_canti} shows the first, third, fifth and tenth space-time slab corresponding to the time intervals $(0,1)$, $(2,3)$, $(4,5)$ and $(9,10)$, respectively. Moreover, Figure \ref{fig_canti_graphs} shows the evolution of the cost function $J$ and its different components at the end points of the space-time slabs as well as the evolution of the $H^1$ gradient of the derivative $D_u J(u, \mathbf u)$. As we can see, the expected cantilever structure appears with the interface thickness related to the value of $\epsilon$. We also see from the left graph in Fig. \ref{fig_canti_graphs} that the design is not yet fully stationary. An application of the full Algorithm \ref{algo_all} including adaptivity and metric optimization could resolve this issue, however, due to the high cost of the DWR error estimator, this exceeded our computational capabilities and is left for future research.

\section{Summary and Outlook} \label{sec_outlook}
In this work, we reformulated the gradient flow equation of spatially distributed optimization problems in a variational space-time setting and discussed several solution strategies for the arising time-dependent PDE systems. When the time horizon is too large to efficiently solve the $(d+1)$-dimensional system, we suggested to solve a sequence of smaller $(d+1)$-dimensional systems, called time-slab stepping. As an alternative, we also proposed to fix the time horizon, e.g. $T=1$, and to perform an outer gradient descent optimization loop to optimize the metric defining the gradient of the cost function of interest in order to reach stationarity at $T=1$; thus also resulting in a sequence of $(d+1)$-dimensional systems on a fixed time interval. In general, as we illustrated in the case of our simple model problem, it depends on the problem setting which of these two approaches converges with less total computational effort. Viewing optimization problems from a space-time perspective also opens the door to tapping the full potential of space-time methods. As a first step, we employed a posteriori error estimation by the dual weighted residual method and adaptive mesh refinement, resulting in an adaptive resolution not only in space and pseudotime (corresponding to the evolution of the optimization variable), but in combined space-pseudotime. We claim that adaptive mesh refinement is important in the context of variable-metric optimization in order to resolve the arising dynamics. We applied each of the introduced strategies separately to a simple quadratic model problem and illustrated the combination of all ingredients in the case of an academic topology optimization problem. Finally, we showed first steps towards the application to a realistic PDE-constrained topology optimization, the compliance minimization of a cantilever, via time-slab stepping.

This work can be extended in various different directions:
\begin{itemize}
    \item In order to unlock the full potential of the proposed space-time framework, it should be combined with dedicated parallelization strategies. Developing efficient parallel solvers for the arising space-time systems would allow to parallelize the seemingly intrinsically sequential optimization process; in the same spirit as done for time-stepping methods in the recent work \cite{AraujoKrzysikDeSterck2026}. 
    \item The applicability of the dual weighted residual error estimator as used in this work is limited to problems of moderate size due to the need to solve the forward (state) and backward (adjoint) problems also for a higher polynomial degree. Exploring different kinds of functional-type a posteriori error estimators would be another avenue of future work. Moreover, the variable-metric optimization may require a fine resolution in time direction, which can be obtained more efficiently by anisotropic refinement strategies.
    \item Space-pseudotime methods are not restricted to the gradient flow equation \eqref{eq_abstract_grad_flow_eqn}, but could also be applied to other evolution problems that give rise to different optimization methods, e.g., to dissipative Hamiltonian flows that, after time discretization, would result in momentum-based methods \cite{BoltenDoganayEtAl2025}.
    \item Finally, from a practical perspective, an extension to constrained optimization problems would be of high interest. Potential avenues include considering classical augmented Lagrangian methods, or modified gradient flow techniques such as the null-space gradient flow method \cite{FepponAllaireDapogny2020} or the Riemannian landing method \cite{AblinPeyre2022, GoyensFeppon2026}.
\end{itemize}

\paragraph{Acknowledgment}
The work of P.G. is partially supported by the joint DFG/FWF Collaborative Research Center CREATOR (DFG Project-ID 492661287/TRR 361; FWF Project-DOI 10.55776/F90) at TU Darmstadt, TU Graz and JKU/RICAM Linz and by the State of Upper Austria.

\bigskip
\noindent

\bibliographystyle{abbrv}
\bibliography{paper}

@article{Steinbach:2015,
  title={Space-time finite element methods for parabolic problems},
  author={Steinbach, Olaf},
  journal={Comput. Meth. Appl. Math.},
  volume={15},
  pages={551--566},
  year={2015}
}

@article{Li:2026,
  title={Stabilized gradient flow schemes of phase field model for shape and topology optimization in diffusion},
  author={Li, Jiajie and Yang, Hui and Zhu, Shengfeng},
  journal={Advances in Computational Mathematics},
  volume={52},
  number={3},
  pages={32},
  year={2026},
  publisher={Springer}
}

@article{GarckeHechtHinzeKahle:2015,
    author = {Garcke, Harald and Hecht, Claudia and Hinze, Michael and Kahle, Christian},
    title = {Numerical Approximation of Phase Field Based Shape and Topology Optimization for Fluids},
    journal = {SIAM Journal on Scientific Computing},
    volume = {37},
    number = {4},
    pages = {A1846-A1871},
    year = {2015},
    doi = {10.1137/140969269},
    URL = { https://doi.org/10.1137/140969269},
    eprint = {  https://doi.org/10.1137/140969269},
}

@article{KoetheLoescherSteinbach:2026,
  author  = {Christian K\"othe and Richard L\"oscher and Olaf Steinbach},
  title   = {Adaptive least-squares space-time finite element methods},
  journal = {Electron. Trans. Numer. Anal.},
  volume  = {65},
  year    = {2026},
  pages   = {387--413},
  doi     = {10.1553/etna_vol65s387},
}

@article{KoetheSteinbach:2026,
url = {https://doi.org/10.1515/cmam-2025-0156},
title = {Adaptive Least-Squares (Space-Time) Finite Element Methods For Convection-Diffusion Problems},
author = {Christian Köthe and Olaf Steinbach},
pages = {211--239},
volume = {26},
number = {2},
journal = {Computational Methods in Applied Mathematics},
doi = {doi:10.1515/cmam-2025-0156},
year = {2026},
lastchecked = {2026-09-14}
}

@article{BeckerRannacher:2001,
  title={An optimal control approach to a posteriori error estimation in finite element methods},
  volume={10}, 
  DOI={10.1017/S0962492901000010}, 
  journal={Acta Numerica},
  author={Becker, Roland and Rannacher, Rolf}, 
  year={2001}, 
  pages={1–102}
}

@article{Doerfler:1996,
title={A convergent adaptive algorithm for {P}oisson’s equation},
author={D{\"o}rfler, Willy},
journal={SIAM J. Numer. Anal.},
volume={33},
pages={1106--1124},
year={1996}
}

@article {JohnKnobloch:2023,
    AUTHOR = {John, Volker and Knobloch, Petr and P\'artl, Ond\v rej},
     TITLE = {A numerical assessment of finite element discretizations for
              convection-diffusion-reaction equations satisfying discrete
              maximum principles},
   JOURNAL = {Comput. Methods Appl. Math.},
  FJOURNAL = {Computational Methods in Applied Mathematics},
    VOLUME = {23},
      YEAR = {2023},
    NUMBER = {4},
     PAGES = {969--988},
      ISSN = {1609-4840,1609-9389},
   MRCLASS = {65N30},
  MRNUMBER = {4649169},
MRREVIEWER = {Abhinav\ Jha},
       DOI = {10.1515/cmam-2022-0125},
       URL = {https://doi.org/10.1515/cmam-2022-0125},
}

@article{AraujoKrzysikDeSterck2026,
	address = {Wien},
	author = {G. H. M. Araújo and O. A. Krzysik and H. De Sterck},
	copyright = {Österreichische Akademie der Wissenschaften},
	editor = {Lothar Reichel (Hg.) {Ronny Ramlau}},
	goid = {0xc1aa5572\_0x003e2ed3},
	issn = {1068-9613},
	language = {en},
	note = {Online available: https://epub.oeaw.ac.at/?arp=0x00419b29 - Last access:9.12.2026},
	pages = {32–63},
	publisher = {Verlag der Österreichischen Akademie der Wissenschaften},
	subject = {natural},
	title = {Parallel-in-iteration optimization using multigrid reduction in time},
	url = {https://epub.oeaw.ac.at/?arp=0x00419b29},
	year = {2026}
}

@inproceedings{ScieurRouletBachAspremont2017,
	author = {Scieur, Damien and Roulet, Vincent and Bach, Francis and d\textquotesingle Aspremont, Alexandre},
	booktitle = {Advances in Neural Information Processing Systems},
	editor = {Guyon, I. and Luxburg, U. Von and Bengio, S. and Wallach, H. and Fergus, R. and Vishwanathan, S. and Garnett, R.},
	pages = {},
	publisher = {Curran Associates, Inc.},
	title = {Integration Methods and Optimization Algorithms},
	url = {https://proceedings.neurips.cc/paper_files/paper/2017/file/bf62768ca46b6c3b5bea9515d1a1fc45-Paper.pdf},
	volume = {30},
	year = {2017}
}

@article{FalgoutFriedhoffKolevMaclachlan2014,
	author = {Falgout, R. D. and Friedhoff, S. and Kolev, Tz. V. and MacLachlan, S. P. and Schroder, J. B.},
	doi = {10.1137/130944230},
	eprint = { https://doi.org/10.1137/130944230 },
	journal = {SIAM Journal on Scientific Computing},
	number = {6},
	pages = {C635–C661},
	title = {Parallel Time Integration with Multigrid},
	url = { https://doi.org/10.1137/130944230},
	volume = {36},
	year = {2014}
}

@article{GanderNeumueller2016,
	author = {Gander, Martin J. and Neumüller, Martin},
	doi = {10.1137/15M1046605},
	eprint = { https://doi.org/10.1137/15M1046605 },
	journal = {SIAM Journal on Scientific Computing},
	number = {4},
	pages = {A2173–A2208},
	title = {Analysis of a New Space-Time Parallel Multigrid Algorithm for Parabolic Problems},
	url = { https://doi.org/10.1137/15M1046605},
	volume = {38},
	year = {2016}
}

@article{EhrhardtRiisRingholmSchoenlieb2025,
  author  = {Ehrhardt, Matthias J. and Riis, Erlend S. and Ringholm, Torbj{\o}rn and Sch{\"o}nlieb, Carola-Bibiane},
  title   = {A geometric integration approach to smooth optimization: foundations of the discrete gradient method},
  journal = {IMA Journal of Numerical Analysis},
  volume  = {45},
  number  = {3},
  pages   = {1269--1299},
  year    = {2025},
  doi     = {10.1093/imanum/drae037}
}

@article{HeidStammWihler2021,
  author  = {Heid, Pascal and Stamm, Benjamin and Wihler, Thomas P.},
  title   = {Gradient flow finite element discretizations with energy-based adaptivity for the {Gross--Pitaevskii} equation},
  journal = {Journal of Computational Physics},
  volume  = {436},
  pages   = {110165},
  year    = {2021},
  doi     = {10.1016/j.jcp.2021.110165}
}

@article{BellNavasPortilloRomero2025,
	author = {E. Bell-Navas and D. Portillo and I. Romero},
	doi = {10.1016/j.cma.2025.118233},
	issn = {0045-7825},
	journal = {Computer Methods in Applied Mechanics and Engineering},
	pages = {118233},
	title = {A fully variational numerical method for structural topology optimization based on a Cahn-Hilliard model},
	url = {https://www.sciencedirect.com/science/article/pii/S0045782525005055},
	volume = {445},
	year = {2025}
}

@article{KimLazarovSurowiecKeith_SAMO_2025,
  title = {A simple introduction to the {SiMPL} method for density-based topology optimization},
  volume = {68},
  ISSN = {1615-1488},
  url = {http://dx.doi.org/10.1007/s00158-025-04008-9},
  DOI = {10.1007/s00158-025-04008-9},
  number = {4},
  journal = {Structural and Multidisciplinary Optimization},
  publisher = {Springer Science and Business Media LLC},
  author = {Kim,  Dohyun and Lazarov,  Boyan S. and Surowiec,  Thomas M. and Keith,  Brendan},
  year = {2025},
  month = Apr 
}

@article{KimLazarovSurowiecKeith_SIAM_2025,
	author = {Keith, Brendan and Kim, Dohyun and Lazarov, Boyan S. and Surowiec, Thomas M.},
	doi = {10.1137/24M1708863},
	eprint = { https://doi.org/10.1137/24M1708863 },
	journal = {SIAM Journal on Optimization},
	number = {2},
	pages = {1134–1164},
	title = {Analysis of the {SiMPL} Method for Density-Based Topology Optimization},
	url = { https://doi.org/10.1137/24M1708863},
	volume = {35},
	year = {2025}
}

@article{Bluhm2021,
  title = {Internal contact modeling for finite strain topology optimization},
  volume = {67},
  ISSN = {1432-0924},
  url = {http://dx.doi.org/10.1007/s00466-021-01974-x},
  DOI = {10.1007/s00466-021-01974-x},
  number = {4},
  journal = {Computational Mechanics},
  publisher = {Springer Science and Business Media LLC},
  author = {Bluhm,  Gore Lukas and Sigmund,  Ole and Poulios,  Konstantinos},
  year = {2021},
  month = Mar,
  pages = {1099–1114}
}

@inproceedings{BourdinChambolle2006,
	address = "Dordrecht",
	author = "Bourdin, Blaise and Chambolle, Antonin",
	booktitle = "IUTAM Symposium on Topological Design Optimization of Structures, Machines and Materials",
	editor = "Bendsøe, Martin Philip and Olhoff, Niels and Sigmund, Ole",
	isbn = "978-1-4020-4752-7",
	pages = "207–215",
	publisher = "Springer Netherlands",
	title = "The Phase-Field Method in Optimal Design",
	year = "2006"
}

@article{BourdinChambolle2003,
     author = {Bourdin, Blaise and Chambolle, Antonin},
     title = {Design-dependent loads in topology optimization},
     journal = {ESAIM: Control, Optimisation and Calculus of Variations},
     pages = {19--48},
     year = {2003},
     publisher = {EDP-Sciences},
     volume = {9},
     doi = {10.1051/cocv:2002070},
     mrnumber = {1957089},
     zbl = {1066.49029},
     language = {en},
     url = {https://www.numdam.org/articles/10.1051/cocv:2002070/}
}

@book{BendsoeSigmund2003,
  author    = {Bends{\o}e, Martin P. and Sigmund, Ole},
  title     = {Topology Optimization: Theory, Methods, and Applications},
  publisher = {Springer},
  year      = {2003},
  address   = {Berlin, Heidelberg},
  isbn      = {978-3-662-05086-6},
  doi       = {10.1007/978-3-662-05086-6}
}

@article{Dangal2026,
	author = {Thir Dangal},
	doi = {10.1016/j.enganabound.2026.107043},
	issn = {0955-7997},
	journal = {Engineering Analysis with Boundary Elements},
	pages = {107043},
	title = {A sequential time-slab space–time polynomial particular solution method for solving parabolic and hyperbolic equations},
	url = {https://www.sciencedirect.com/science/article/pii/S0955799726004133},
	volume = {193},
	year = {2026}
}

@article{BoltenDoganayEtAl2025,
	author = {Bolten, M. and Doganay, O. T. and Gottschalk, H. and Klamroth, K.},
	doi = {10.1080/0305215X.2024.2304135},
	eprint = { https://doi.org/10.1080/0305215X.2024.2304135 },
	journal = {Engineering Optimization},
	number = {2},
	pages = {384–403},
	publisher = {Taylor \& Francis},
	title = {Non-convex shape optimization by dissipative {H}amiltonian flows},
	url = { https://doi.org/10.1080/0305215X.2024.2304135},
	volume = {57},
	year = {2025}
}

@misc{GoyensFeppon2026,
  title         = {The {R}iemannian Landing Method: From projected gradient flows to SQP},
  author        = {Goyens, Florentin and Feppon, Florian},
  year          = {2026},
  eprint        = {2603.24309},
  archivePrefix = {arXiv},
  note = {https://arxiv.org/abs/2603.24309}
}

@InProceedings{AblinPeyre2022,
  title     = {Fast and accurate optimization on the orthogonal manifold without retraction},
  author    = {Ablin, Pierre and Peyr{\'e}, Gabriel},
  booktitle = {Proceedings of AISTATS},
  year      = {2022}
}

@article{FepponAllaireDapogny2020,
  title     = {Null space gradient flows for constrained optimization with applications to shape optimization},
  author    = {Feppon, Florian and Allaire, Gr{\'e}goire and Dapogny, Charles},
  journal   = {ESAIM: Control, Optimisation and Calculus of Variations},
  volume    = {26},
  pages     = {90},
  year      = {2020},
  doi       = {10.1051/cocv/2020015}
}

@article{AlexandersenAppel2026,
	author = {Joe Alexandersen and Magnus Appel},
	doi = {10.1016/j.cma.2025.118605},
	issn = {0045-7825},
	journal = {Computer Methods in Applied Mechanics and Engineering},
	pages = {118605},
	title = {Large-scale topology optimisation of time-dependent thermal conduction using space-time finite elements and a parallel space-time multigrid preconditioner},
	url = {https://www.sciencedirect.com/science/article/pii/S0045782525008771},
	volume = {450},
	year = {2026}
}

@article{CesaranoDapognyGangl2024,
	author = {Cesarano, Alessio and Dapogny, Charles and Gangl, Peter},
	doi = {10.1142/S0218202524500568},
	eprint = { https://doi.org/10.1142/S0218202524500568 },
	journal = {Mathematical Models and Methods in Applied Sciences},
	number = {14},
	pages = {2647–2708},
	title = {Space-time shape optimization of rotating electric machines},
	url = { https://doi.org/10.1142/S0218202524500568},
	volume = {34},
	year = {2024}
}

@article{GanglKrenn2023,
author = {Gangl Peter and Krenn, Nepomuk},
title = {Topology optimization of a rotating electric machine by the topological derivative},
journal = {Proceedings in Applied Mathematics and Mechanics},
volume = {23},
number = {1},
pages = {e202200052},
doi = {https://doi.org/10.1002/pamm.202200052},
url = {https://onlinelibrary.wiley.com/doi/abs/10.1002/pamm.202200052},
eprint = {https://onlinelibrary.wiley.com/doi/pdf/10.1002/pamm.202200052},
year = {2023}
}

@misc{LoescherReichletSteinbach:2026,
      title={Space-time tensor-product finite element methods for parabolic problems}, 
      author={Richard Löscher and Michael Reichelt and Olaf Steinbach},
      year={2026},
      note = {arXiv:2607.19107},
      url={https://arxiv.org/abs/2607.19107}, 
}

@inbook{Blank2012,
	address = "Basel",
	author = "Blank, Luise and Garcke, Harald and Sarbu, Lavinia and Srisupattarawanit, Tarin and Styles, Vanessa and Voigt, Axel",
	booktitle = "Constrained Optimization and Optimal Control for Partial Differential Equations",
	doi = "10.1007/978-3-0348-0133-1_13",
	editor = "Leugering, Günter and Engell, Sebastian and Griewank, Andreas and Hinze, Michael and Rannacher, Rolf and Schulz, Volker and Ulbrich, Michael and Ulbrich, Stefan",
	isbn = "978-3-0348-0133-1",
	pages = "245–256",
	publisher = "Springer Basel",
	title = "Phase-field Approaches to Structural Topology Optimization",
	url = "https://doi.org/10.1007/978-3-0348-0133-1_13",
	year = "2012"
}

@book{Pazy:1983,
  author    = {Pazy, A.},
  title     = {Semigroups of Linear Operators and Applications to Partial Differential Equations},
  series    = {Applied Mathematical Sciences},
  volume    = {44},
  publisher = {Springer-Verlag},
  address   = {New York},
  year      = {1983},
  pages     = {viii, 279},
  isbn      = {0-387-90845-5},
  doi       = {10.1007/978-1-4612-5561-1}
}

\end{document}